\documentclass[10pt]{amsart}
\usepackage[utf8]{inputenc}
\usepackage{amsfonts}
\usepackage{amssymb}
\usepackage{amsmath,amsthm}
\usepackage{amscd}
\usepackage{graphics}
\usepackage{cancel}
\usepackage{pdfsync}
\usepackage[british]{babel} 
\usepackage{mathrsfs}
\usepackage{enumitem}
\setlist[itemize]{wide=0pt,before={\setlength{\emergencystretch}{1em}}}
\usepackage{stmaryrd}
\usepackage{mathrsfs}
\usepackage{wasysym}
\usepackage{latexsym}
\usepackage{mathtools}
\usepackage{afterpage}
\usepackage{threeparttable}

\usepackage{empheq,etoolbox}
\usepackage{xcolor}
\usepackage[colorlinks,linkcolor=blue,citecolor=blue,urlcolor=blue]{hyperref}

\numberwithin{equation}{section}

\newcommand{\beq}{\begin{equation}}
\newcommand{\eeq}{\end{equation}}
\newcommand{\bea}{\begin{eqnarray}}
\newcommand{\eea}{\end{eqnarray}}

\newcommand\noi{\noindent}

\newcommand{\rd}{\mathrm{d}}

\newcommand{\bk}{\begin{cases}}
\newcommand{\ek}{\end{cases}}
\newcommand{\bepm}{\begin{pmatrix} }
\newcommand{\epm}{\end{pmatrix}}

\newcommand{\cD}{\mathcal{D}}

\newtheorem{definition}{Definition}
\newtheorem{proposition}{Proposition}
\newtheorem{theorem}{Theorem}
\newtheorem{corollary}{Corollary}
\newtheorem{lemma}{Lemma}
\theoremstyle{definition}

\newtheorem{remark}{\textbf{Remark}}

\newtheorem{example}{\textbf{Example}}

\providecommand{\keywords}[1]
{\small	\textbf{\textit{Keywords:}} #1}

\usepackage{enumerate}
\usepackage{float}
\usepackage{cancel}
\usepackage{hyperref}
\usepackage{mathtools}
\usepackage{afterpage}

\allowdisplaybreaks

\newcommand{\R}{\mathbb{R}}
\newcommand{\Lie}{\mathcal{L}}
\newcommand{\Om}{\Omega}
\newcommand{\K}{\boldsymbol{K}}
\newcommand{\Kh}{\widehat{\K}}
\newcommand{\Id}{\boldsymbol{I}}
\newcommand{\HH}{\mathscr{H}}
\newcommand{\Ht}{\mathcal{H}}
\newcommand{\XX}{\mathfrak{X}}
\newcommand{\cF}{\mathcal{F}}
\newcommand{\cR}{\mathcal{R}}
\newcommand{\lR}[1]{\lambda_R(#1)}

\newcommand{\pd}[2]{\frac{\partial #1}{\partial #2}}
\newcommand{\ii}{\mathrm{i}}
\renewcommand{\rd}{d}

\begin{document}

\author{Rafael Azuaje}
\address{Department of Physics, Faculty of Nuclear Sciences and Physical Engineering,\\
Czech Technical University in Prague. Brehov\'{a} 7, 115 19 Praha 1, Czech Republic}
\email{azuajraf@cvut.cz}
\author{Piergiulio Tempesta}
\address{Departamento de F\'{\i}sica Te\'{o}rica, Facultad de Ciencias F\'{\i}sicas,
  Universidad Complutense de Madrid, 28040 -- Madrid, Spain \\ and Instituto de Ciencias
  Matem\'aticas, C/ Nicol\'as Cabrera, No 13--15, 28049 Madrid, Spain}
\email{p.tempesta@fis.ucm.es, piergiulio.tempesta@icmat.es}

\title{Cosymplectic--Haantjes manifolds and Hamiltonian Mechanics}



\date{December 1, 2026}

\begin{abstract}
We introduce the notion of cosymplectic--Haantjes manifolds as a new geometric setting for the study of time-dependent integrable Hamiltonian systems. A cosymplectic--Haantjes manifold is a cosymplectic manifold endowed with an algebra of Haantjes $(1,1)$-tensor fields compatible with the presymplectic form. The main properties of this novel class of manifolds are discussed. We prove the existence of Darboux--Haantjes coordinates, in which the role of time is played by a clock adapted to the algebra, and we show that a single first integral generating a Haantjes chain provides a family of first integrals in involution. We also develop a ``kinematics'' of cosymplectic structures: the structures describing the same dynamics with respect to different Hamiltonians are related to each other as the velocities of the points of a rigid body. Moreover, we prove that the cosymplectic--Haantjes structure associated with a given system provides separation variables, in general time-dependent, for the Hamilton--Jacobi equation of the system. The theory is illustrated by the Smorodinsky--Winternitz oscillator with a time-dependent frequency and by the dynamics of a charged particle in a time-dependent electromagnetic field, which is interpreted in this new geometric setting. Finally, we show that the proposed geometric framework allows us to generate large classes of time-dependent integrable models, starting from a known Haantjes algebra; as an example, we construct a Drach--Holt type system with time-dependent coefficients.
\end{abstract}

\maketitle

\tableofcontents

\section{Introduction}\label{sec:intro}

The purpose of this article is to introduce a novel geometric setting for the study of time-dependent Hamiltonian mechanics. To this end, we merge cosymplectic geometry with the theory of symplectic--Haantjes (or $\omega \mathscr{H}$) manifolds, which has been developed over the last decade as a natural setting for the study of integrability and separability properties of classical Hamiltonian systems. Thus, we introduce the notion of cosymplectic--Haantjes manifolds as a natural geometric framework for our time-dependent theory.

Time-dependent Hamiltonian systems have been studied extensively, from several points of view. A rich collection of exact invariants is available. It starts from the classical work of Ermakov \cite{Ermakov,LA2008} and from the invariants found by Lewis \cite{Lewis1968,LewisPR1968} and by Lewis and Riesenfeld \cite{LR1969} for the oscillator with a time-dependent frequency and for a charged particle in a time-dependent electromagnetic field. General methods for their construction, based on time-dependent canonical transformations, were developed by Leach \cite{Leach1977a} and by Struckmeier and Riedel \cite{SR2001,SR2002}, among others. On the geometric side, a well-established setting for time-dependent mechanics is provided by cosymplectic manifolds \cite{Albert,CLL,dLR}. They were introduced by Libermann \cite{Lib} as the odd-dimensional counterpart of symplectic manifolds (see \cite{LM,CDY}); their model is the extended phase space $\R\times T^*Q$. In this setting, a geometric Hamilton--Jacobi theory \cite{dLS2017}, the theory of canonical transformations \cite{AER2023} and the notion of integrability \cite{JL,Azuaje2024} have been developed. Our aim is to contribute to this line of research by introducing a further structure: an algebra of $(1,1)$-tensor fields associated with the system. From this algebra one derives first integrals in involution and separation variables for the Hamilton--Jacobi equation, as in the theory of symplectic--Haantjes manifolds for autonomous systems. Conversely, from a known algebra one generates time-dependent integrable systems.

Let us briefly recall this theory, which was first proposed in an early (2014) version of \cite{TT2022AMPA} and later developed in \cite{TT2021JGP,RTT2022CNS,KRTTPRSA2024,RTT2024AMPA,KTPRSA2026}; for related developments in Haantjes geometry see \cite{TT2016SIGMA,TT2022CMP,RTT2023JNS,TT2022CM}. In essence, a symplectic--Haantjes manifold is a triple $(M, \omega, \mathscr{H})$, where $(M, \omega)$ is a symplectic manifold endowed with an Abelian algebra $\mathscr{H}$ of $(1,1)$-tensor fields, compatible with $\omega$, whose Haantjes torsion vanishes. We shall refer to them as \textit{Haantjes operators}. Given a Hamiltonian integrable system with first integrals $H_1,\ldots,H_n$ in involution, the main idea consists in associating the system with an algebra of Haantjes operators $\K_i$, constructed as solutions of the Haantjes chain equations $\K_{i}^{T} dH= dH_i$, where $H$ is one of the Hamiltonians of the system (usually, the generator of the physical dynamics). One of the crucial results of the theory is the existence of \textit{Darboux--Haantjes} (DH) coordinates, which allow us to write the symplectic form in a canonical form and to diagonalize simultaneously all the operator fields of the Haantjes algebra associated with the given system. In turn, when the Haantjes algebra has rank $n$, these coordinates provide separation variables for the Hamilton--Jacobi (HJ) equations associated with the Hamiltonian functions of the integrable system \cite[Theorem~2]{RTT2022CNS}.

A cosymplectic structure on a manifold of dimension $2n+1$ is a pair $(\eta,\omega)$, formed by a closed $1$-form and a closed $2$-form, such that $\eta\wedge\omega^n$ is a volume form. A cosymplectic--Haantjes manifold is a cosymplectic manifold endowed with a semisimple Abelian Haantjes algebra whose operators are compatible with the presymplectic form $\omega$; no compatibility with $\eta$ is required. We will prove that these manifolds retain many of the important properties of the companion theory of $\omega \mathscr{H}$ structures. In particular, we show the existence of suitable Darboux--Haantjes coordinates, which allow us to write $\omega$ in Darboux form and, simultaneously, all the operator fields of the Haantjes algebra in diagonal form (Theorem~\ref{thm:clock}). A new feature is that the remaining coordinate of these charts is, in general, not the time $t$ defined by $\eta=dt$, but a function adapted to the algebra, which we call the adapted clock; the two can be taken to coincide exactly when the operators preserve the distribution $\ker\eta$.

For the application to mechanics we shall adopt the formulation developed by Albert \cite{Albert}, by Cantrijn, de Le\'on and Lacomba \cite{CLL} and by de Le\'on and Rodrigues \cite{dLR}. In this formulation the Hamiltonian is not added to the geometry as an external datum, but is encoded in a deformation of the structure itself: the dynamics becomes the Reeb vector field of the deformed structure. For a time-dependent Hamiltonian system the natural first integrals are the functions which are constant along the evolution vector field; in general they depend explicitly on time. Their existence, by itself, carries no information: around any point every such system admits $2n$ independent first integrals, $n$ of which are in involution, and consequently it admits, locally, cosymplectic--Haantjes structures compatible with the deformed structure. Therefore, in this setting integrability cannot be understood as an existence property. We adopt the classical point of view of Liouville and Jacobi \cite{Liouville1855}, \cite[\S148]{Whittaker}: a system is regarded as integrable when $n$ first integrals in involution, independent on the leaves of constant time, are explicitly known, so that the equations of motion can be solved by quadratures.

From this point of view, a cosymplectic--Haantjes structure can also be regarded as a tool to produce and to organize such integrals. A Haantjes algebra compatible with the deformed structure, together with a single first integral generating a Haantjes chain, provides a family of first integrals in involution (Corollary~\ref{cor:albert}) and coordinates adapted to the algebra, in which all the operators are diagonal (Theorem~\ref{thm:clock}). When the operators of the algebra annihilate the evolution vector field, the generator need not be a first integral: the Hamiltonian itself generates a chain whose potential functions are first integrals in involution (Corollary~\ref{cor:hamiltonian}). When, instead, the algebra is compatible with the original structure, the potential functions of a chain generated by the Hamiltonian are first integrals if and only if the operators map the evolution vector field into $\ker\eta$ (Proposition~\ref{prop:omega-chain}).

The description of a time-dependent system by means of a cosymplectic structure and a Hamiltonian is not unique: the same dynamics can be described with respect to different reference structures, each with its own Hamiltonian. More precisely, we develop a ``kinematics'' of cosymplectic structures, based on an analogy with classical rigid-body mechanics. In fact, we show that these structures are related to each other as the velocities of the points of a rigid body, the Poisson bivector, which is common to all of them, playing the role of the angular velocity (Section~\ref{sec:kinematics}). This freedom is the basis of the theory of separability for time-dependent Hamiltonian systems that we propose. Given a first integral, we pass to the reference structure adapted to it, with respect to which the system is autonomous and the first integral is its Hamiltonian. The dynamics then projects onto a reduced phase space of dimension $2n$, and a symplectic--Haantjes structure on this space separates the HJ equation associated with the first integral. The resulting complete integral is finally transferred to the HJ equation of the original time-dependent system, in the original $(2n+1)$-dimensional geometry (Section~\ref{sec:HJ}). The Haantjes algebras on the reduced phase space and those on the original manifold correspond to each other through a closed scheme of lift and descent (Section~\ref{sec:lift-descent}).

The role of Haantjes algebras is not limited to the analysis of a given system. The construction can be reversed: Haantjes algebras also generate time-dependent integrable systems (Section~\ref{sec:inverse}). A Haantjes algebra on a symplectic manifold, known from the autonomous theory, is lifted to the extended phase space along the evolution vector field of an arbitrary function. A Haantjes chain of the algebra then provides the first integrals in involution and the separation variables of a family of time-dependent Hamiltonian systems, which is determined explicitly and depends on two arbitrary functions (Proposition~\ref{prop:inverse}).

The theory is illustrated by two examples, in which the Haantjes algebras are not assigned a priori, but are obtained by solving the chain equations: a time-dependent Smorodinsky--Winternitz oscillator, and a charged particle in axially symmetric time-dependent electromagnetic fields. In both cases the classical objects of the subject find a natural place in the construction. For instance, the Ermakov equation expresses the existence of a reference structure with respect to which the first integrals are time-independent; this structure is related to the original one by a time-dependent dilation. The Lewis--Ermakov invariants are the potential functions of a Haantjes chain, and the Larmor frame is one of the reference structures of the charged particle. The inverse construction is applied to two cases. From the algebra of a Drach--Holt type system \cite{RTT2022CNS} we obtain a time-dependent Drach--Holt system, which admits a first integral of third degree in the momenta, depending explicitly on time. To our knowledge, this system has not been introduced before. On the other hand, it belongs to the class of systems that are reduced to autonomous ones by a time-dependent dilation and a change of time (see Subsection~\ref{subsec:adapted}). In Subsection~\ref{subsec:KC}, instead, the Haantjes algebra is compatible with the original cosymplectic structure, and its adapted clock is the energy, up to a constant factor. Time and clock then exchange their roles: a Kepler--Coulomb system whose coupling varies linearly in time is dual to a time-dependent Smorodinsky--Winternitz oscillator whose squared frequency is a linear function of the clock. This time-dependent form of the Coulomb--oscillator duality provides first integrals, expressed by means of Airy functions, and separation variables which do not depend on time. For the Kepler problem, the integrability by means of Airy functions is due to Gelfgat \cite{Berkovic1981}. As far as we know, the Kepler--Coulomb system with a linearly varying coupling and two additional terms is new, except when their coefficients are equal: that case belongs to a class of systems considered in \cite{CHL2025}.

The structure of the paper is as follows. In Section~\ref{sec:cosymp}, we present a brief review of cosymplectic geometry. In Section~\ref{sec:albert}, we recall the geometric setting of time-dependent Hamiltonian mechanics, in which the dynamics is the Reeb vector field of a deformed cosymplectic structure. In Section~\ref{sec:haantjes}, we review the basic notions of Haantjes geometry: Haantjes algebras, symplectic--Haantjes manifolds and Haantjes chains. In Section~\ref{sec:cH}, we introduce the cosymplectic--Haantjes manifolds and prove the existence of Darboux--Haantjes coordinates. Section~\ref{sec:chains} is devoted to Haantjes chains and to the first integrals in involution they provide, when the generator is a first integral or the Hamiltonian itself. In Section~\ref{sec:kinematics}, we show that the cosymplectic structures obtained from a given one by deformation are related to each other as the velocities of the points of a rigid body. In Section~\ref{sec:HJ}, we develop the theory of separation of variables for the Hamilton--Jacobi equation, by means of the reference adapted to a first integral; the corresponding scheme of lift and descent of Haantjes algebras is studied in Section~\ref{sec:lift-descent}. In Sections~\ref{sec:SW} and~\ref{sec:EM} the theory is applied to a time-dependent Smorodinsky--Winternitz oscillator and to a charged particle in axially symmetric time-dependent electromagnetic fields; examples of chains generated by the Hamiltonian are given in Subsections~\ref{subsec:SW-hamiltonian} and~\ref{subsec:magosc}. Finally, in Section~\ref{sec:inverse} we consider the inverse problem: starting from a Haantjes algebra, we generate time-dependent integrable Hamiltonian systems. We apply the construction to the algebra of a Drach--Holt type system and, by means of an algebra compatible with the original cosymplectic structure and of the duality between time and adapted clock, to a Kepler--Coulomb system with a linearly varying coupling.

\section{Cosymplectic manifolds}\label{sec:cosymp}

In this section, we review the main definitions of cosymplectic geometry, necessary in the subsequent discussion, following closely \cite{Lib,LM,CDY}.

\subsection{Definition and Reeb vector field}

Throughout the paper, manifolds, functions, vector fields and forms are $C^\infty$. We write $i_X$ for the interior product and $\Lie_X$ for the Lie derivative, and we use Cartan's formula $\Lie_X=i_X\,d+d\,i_X$. Repeated indices are summed.

\begin{definition}\label{def:cosymp}
Let $M$ be a manifold of dimension $2n+1$. A \emph{cosymplectic structure} on $M$ is a pair $(\eta,\omega)$ consisting of a $1$-form $\eta$ and a $2$-form $\omega$, both closed,
\[
d\eta=0,\qquad d\omega=0,
\]
such that $\eta\wedge\omega^n$ is a volume form. The triple $(M,\eta,\omega)$ is called a \emph{cosymplectic manifold}. A diffeomorphism $\Phi$ between cosymplectic manifolds with $\Phi^*\eta'=\eta$ and $\Phi^*\omega'=\omega$ is called a \emph{cosymplectomorphism}.
\end{definition}

\begin{lemma}\label{lem:reeb}
Let $(M,\eta,\omega)$ be a cosymplectic manifold. Then:
\medskip
\begin{itemize}
\item[(i)] $\omega$ has constant rank $2n$, hence $\ker\omega$ is a line bundle;
\item[(ii)] $\eta$ does not vanish on $\ker\omega$; therefore there exists a unique vector field $R$ such that
\[
i_R\eta=1,\qquad i_R\omega=0;
\]
\item[(iii)] $TM=\ker\omega\oplus\ker\eta$ and $\omega$ is non-degenerate on $\ker\eta$;
\item[(iv)] the map $\flat\colon TM\to T^*M$, $\flat(X)=i_X\omega+\eta(X)\,\eta$, is an isomorphism of vector bundles.
\end{itemize}
\end{lemma}

\begin{definition}
The vector field $R$ of the lemma is called the \emph{Reeb vector field} of the cosymplectic structure. The line bundle $\ker\omega$, which is spanned by $R$ and whose fibre at $x\in M$ is $\{c\,R_x:c\in\R\}$, is called the \emph{Reeb distribution} and is denoted by $\cR$. We set $\sharp:=\flat^{-1}\colon T^*M\to TM$.
\end{definition}

\begin{proposition}\label{prop:reebinv}
$\Lie_R\eta=0$ and $\Lie_R\omega=0$: the flow of $R$ consists of cosymplectomorphisms.
\end{proposition}

\begin{proof}
By Cartan's formula, $\Lie_R\eta=i_Rd\eta+d(i_R\eta)=0+d(1)=0$ and $\Lie_R\omega=i_Rd\omega+d(i_R\omega)=0$.
\end{proof}

\subsection{Characteristic foliation and Darboux theorem}

Since $d\eta=0$, the distribution $\ker\eta$ is involutive: for $X,Y\in\ker\eta$ we have $\eta([X,Y])=X\eta(Y)-Y\eta(X)-d\eta(X,Y)=0$. By the Frobenius theorem it is integrable and defines a foliation $\cF_\eta$ of codimension one, whose leaves are symplectic manifolds with the restriction of $\omega$ (Lemma~\ref{lem:reeb}(iii)). The Reeb vector field is transverse to the leaves and its flow maps leaves to leaves.

\begin{theorem}[Darboux \cite{Albert,dLR}]\label{thm:darboux}
Around any point of $M$ there exist coordinates $(t,q^i,p_i)$, $i=1,\dots,n$, such that
\[
\eta=dt,\qquad \omega=dq^i\wedge dp_i,\qquad R=\pd{}{t}.
\]
\end{theorem}

For a proof see, for instance, \cite[Theorem~2.15]{GLRR}; the expression of $R$ follows from those of $\eta$ and $\omega$, by the uniqueness in Lemma~\ref{lem:reeb}(ii). In Darboux coordinates the leaves of $\cF_\eta$ are locally the hypersurfaces $t=\mathrm{const}$.

\subsection{Poisson structure, Hamiltonian vector fields and evolution vector fields}

\begin{definition}\label{def:campi}
Let $f\in C^\infty(M)$. We define:
\begin{itemize}
\item the \emph{Hamiltonian vector field} $X_f:=\sharp(df)-R(f)\,R$;
\item the \emph{evolution vector field} $E_f:=R+X_f$.
\end{itemize}
\end{definition}

\begin{proposition}\label{prop:campi}
The Hamiltonian vector field $X_f$ is characterized by the conditions
\[
i_{X_f}\eta=0,\qquad i_{X_f}\omega=df-R(f)\,\eta,
\]
and the evolution vector field $E_f$ by the conditions $i_{E_f}\eta=1$, $i_{E_f}\omega=df-R(f)\,\eta$. In Darboux coordinates
\[
X_f=\pd{f}{p_i}\pd{}{q^i}-\pd{f}{q^i}\pd{}{p_i},\qquad
E_f=\pd{}{t}+X_f .
\]
\end{proposition}

The correction term $R(f)\,\eta$ is necessary because $i_X\omega$ always vanishes on $R$, while $df$ in general does not. The vector field $\sharp(df)$ is the gradient vector field studied in \cite{CLL}; the evolution vector field is the one which, as we shall see, describes the dynamics.

\begin{definition}
The \emph{Poisson bracket} of $f,g\in C^\infty(M)$ is $\{f,g\}:=\omega(X_f,X_g)$.
\end{definition}

By Proposition~\ref{prop:campi}, $\{f,g\}=(i_{X_f}\omega)(X_g)=X_g(f)=-X_f(g)$.

\begin{example}[Products]\label{ex:products}
If $(N,\omega_N)$ is symplectic, $M=\R\times N$ and $M=S^1\times N$ are cosymplectic with $\eta=dt$ and $\omega=\mathrm{pr}_N^*\omega_N$; the Reeb vector field is $\partial_t$. The fundamental case for mechanics is $M=\R\times T^*Q$ with $\omega=\mathrm{pr}^*\omega_Q$. Here, on $T^*Q$ with coordinates $(q^i,p_i)$, $\theta_Q=p_i\,dq^i$ is the Liouville form and
\[
\omega_Q=-d\theta_Q=dq^i\wedge dp_i
\]
is the canonical symplectic form.
\end{example}

\section{A geometric setting for time-dependent Hamiltonian mechanics}\label{sec:albert}

The geometric setting of time-dependent Hamiltonian mechanics is the phase space $T^*Q$ with the time axis added, $\R\times T^*Q$, where the Hamiltonian $H(t,q,p)$ lives. Here we briefly review the formulation developed in \cite{Albert}, \cite{CLL} and  \cite{dLR}, in which the Hamiltonian is encoded in a proper deformation of the structure itself. 

\subsection{The deformed structure}

\begin{remark}\label{rem:signs}
Hereafter we shall adopt the convention in which the Hamiltonian vector field of a function $H$ on a symplectic manifold $(N,\omega)$ is defined by $i_{X_H}\omega=dH$; with the canonical form $\omega_Q=dq^i\wedge dp_i$, Hamilton's equations are $\dot q^i=\partial H/\partial p_i$, $\dot p_i=-\partial H/\partial q^i$.
\end{remark}

\begin{definition}\label{def:system}
A quadruple $(M,\eta,\omega,H)$, where $(\eta,\omega)$ is a cosymplectic structure on $M$ and $H\in C^\infty(M)$, is called a \emph{time-dependent Hamiltonian system}, and $H$ is its \emph{Hamiltonian}. The associated \emph{deformed structure} is the pair $(\eta,\Om_H)$ with
\[
\Om_H:=\omega+dH\wedge\eta .
\]
\end{definition}

\begin{proposition}\label{prop:deformata}
Let $(M,\eta,\omega,H)$ be a time-dependent Hamiltonian system. Then:
\medskip
\begin{itemize}
\item[(i)] $\Om_H$ is closed; indeed $\Om_H=\omega+d(H\eta)$, so that $[\Om_H]=[\omega]$ in $H^2_{\mathrm{dR}}(M)$;
\item[(ii)] $\eta\wedge\Om_H^{\,n}=\eta\wedge\omega^n$;
\item[(iii)] $(\eta,\Om_H)$ is a cosymplectic structure on $M$, with the same characteristic foliation and the same volume form as $(\eta,\omega)$; moreover $\Om_H$ and $\omega$ coincide on $\ker\eta$, that is, on the leaves.
\end{itemize}
\end{proposition}

\begin{proof}
(i) $d(H\eta)=dH\wedge\eta+H\,d\eta=dH\wedge\eta$. (ii) Since $(dH\wedge\eta)\wedge(dH\wedge\eta)=0$, we have $\Om_H^{\,n}=\omega^n+n\,\omega^{n-1}\wedge dH\wedge\eta$, and the product with $\eta$ kills the second summand. (iii) It follows from (i) and (ii); the coincidence on the leaves is evident, because $dH\wedge\eta$ vanishes on pairs of vectors of $\ker\eta$.
\end{proof}

In particular, the deformed structure has the same Poisson bracket as the original structure, because the bracket depends only on the restriction of the $2$-form to the leaves (see Lemma~\ref{lem:deformed}, Section~\ref{sec:chains}).

\begin{proposition}\label{thm:reeb-evol}
\emergencystretch=1em The Reeb vector field of the deformed cosymplectic structure $(\eta,\Om_H)$ is the evolution vector field
\[
E_H=R+X_H .
\]
In Darboux coordinates for $(\eta,\omega)$ we have
\[
E_H=\pd{}{t}+\pd{H}{p_i}\pd{}{q^i}-\pd{H}{q^i}\pd{}{p_i},
\]
and the integral curves of $E_H$ are the solutions of the time-dependent Hamilton equations
\[
\dot t=1,\qquad \dot q^i=\pd{H}{p_i}(t,q,p),\qquad \dot p_i=-\pd{H}{q^i}(t,q,p).
\]
\end{proposition}

\begin{remark}\label{rem:encoded}
The pair $(\eta,\Om_H)$ determines by itself the vector field $E_H$: there is no need to know $\omega$ and $H$ separately. The dynamical system is thus encoded in a cosymplectic structure, and the decomposition $\Om_H=\omega+dH\wedge\eta$ is an additional choice.
\end{remark}

\subsection{The Poincar\'e--Cartan form}

On the model $M=\R\times T^*Q$ of Example~\ref{ex:products} the deformed form is exact. Setting
\[
\theta_H:=\theta_Q-H\,dt=p_i\,dq^i-H\,dt
\]
(the \emph{Poincar\'e--Cartan form}), we have
\[
-d\theta_H=dq^i\wedge dp_i+dH\wedge dt=\Om_H .
\]

We thus recover the classical formalism of Cartan (\cite[\S44]{Arnold}): the trajectories are the characteristics of the Poincar\'e--Cartan form. The cosymplectic formulation adds two things: it works on general manifolds, where $\Om_H$ is not exact, and it incorporates the normalization through $\eta$.

\subsection{Invariants of the flow}

We now list some useful properties of the flow associated with the evolution vector field in the geometry $(\eta,\Om_H)$.

\begin{proposition}\label{prop:invarianti}
Let $\phi_s$ be the flow of $E_H$. Then:
\medskip
\begin{itemize}
\item[(i)] $\Lie_{E_H}\eta=0$ and $\Lie_{E_H}\Om_H=0$: each $\phi_s$ is a cosymplectomorphism of $(\eta,\Om_H)$;
\item[(ii)] $\Lie_{E_H}(\eta\wedge\omega^n)=0$ (Liouville's theorem for non-autonomous systems);
\item[(iii)] $\Lie_{E_H}\omega=-d\big(R(H)\big)\wedge\eta$; in particular, in Darboux coordinates, $\phi_s$ maps each leaf $t=t_0$ to the leaf $t=t_0+s$ and the restriction $\phi_s\colon\{t=t_0\}\to\{t=t_0+s\}$ is a symplectomorphism, even though $\omega$ itself is not invariant;
\item[(iv)] $E_H(H)=R(H)$, in coordinates $\partial H/\partial t$: the energy is conserved if and only if $R(H)=0$;
\item[(v)] for every observable $f$, along the flow $\dot f=E_H(f)=R(f)+\{f,H\}$, in coordinates $\dot f=\partial_tf+\{f,H\}$.
\end{itemize}
\end{proposition}

\section{Haantjes geometry}
\label{sec:haantjes}

We recall only the notions of Haantjes geometry needed in the sequel; for proofs and further results we refer to \cite{TT2021JGP,TT2022AMPA,RTT2022CNS}.

\subsection{Nijenhuis and Haantjes torsions}
\label{subsec:2.1}
The torsions recalled below go back to the works of Nijenhuis \cite{Nij1951}, Haantjes \cite{Haa1955} and Fr\"olicher and Nijenhuis \cite{FN1956}.

Throughout this section, $\mathfrak{X}(M)$ denotes the Lie algebra of vector fields on a manifold $M$. By an \emph{operator} on $M$ we mean a tensor field $\K$ of type $(1,1)$, regarded as a $C^\infty(M)$-linear map $\K\colon\mathfrak{X}(M)\to\mathfrak{X}(M)$. Its transpose $\K^T\colon\Omega^1(M)\to\Omega^1(M)$ is defined by $(\K^T\alpha)(X)=\alpha(\K X)$, and $\Id$ denotes the identity operator.
\begin{definition} \label{def:N}
The
 \textit{Nijenhuis torsion} of $\boldsymbol{K}$ is the vector-valued $2$-form  defined by
\begin{equation} \label{eq:Ntorsion}
\tau_ {\boldsymbol{K}} (X,Y):=\boldsymbol{K}^2[X,Y] +[\boldsymbol{K}X,\boldsymbol{K}Y]-\boldsymbol{K}\Big([X,\boldsymbol{K}Y]+[\boldsymbol{K}X,Y]\Big),
\end{equation}
where $X,Y \in \mathfrak{X}(M)$ and $[ \ , \ ]$ denotes the Lie bracket of two vector fields.
\end{definition}
\begin{definition} \label{def:H}
 \noi The \textit{Haantjes torsion} of $\boldsymbol{K}$ is the vector-valued $2$-form defined by
\begin{equation} \label{eq:Haan}
\mathcal{H}_{\boldsymbol{K}}(X,Y):=\boldsymbol{K}^2\tau_{\boldsymbol{K}}(X,Y)+\tau_{\boldsymbol{K}}(\boldsymbol{K}X,\boldsymbol{K}Y)-\boldsymbol{K}\Big(\tau_{\boldsymbol{K}}(X,\boldsymbol{K}Y)+\tau_{\boldsymbol{K}}(\boldsymbol{K}X,Y)\Big).
\end{equation}
\end{definition}

\begin{definition}
A Haantjes (Nijenhuis)   operator is a (1,1)-tensor  whose  Haantjes (Nijenhuis) torsion identically vanishes.
\end{definition}

The basic example of a Haantjes operator is an operator which is diagonal in a local chart $\boldsymbol{x}=(x^1,\ldots,x^n)$:
\begin{equation}
\boldsymbol{K}(\boldsymbol{x})=\sum _{i=1}^n \lambda_{i }(\boldsymbol{x}) \frac{\partial}{\partial x^i}\otimes \rd x^i, \label{eq:Ldiagonal}
 \end{equation}
where the functions $\lambda_i$ are the eigenvalues of $\K$. The coordinate vector fields $\partial/\partial x^1,\ldots,\partial/\partial x^n$ form the \emph{natural frame} of the chart, and the Haantjes torsion of every operator of the form \eqref{eq:Ldiagonal} vanishes identically.

Two local frames $\{X_1,\ldots,X_n\}$ and $\{Y_1,\ldots,Y_n\}$ are \emph{equivalent} when each $X_i$ is a multiple $f_i\,Y_i$ of $Y_i$ by a nowhere vanishing function $f_i$.
 \begin{definition}\label{def:Iframe}
  An \emph{integrable} frame  is a reference frame equivalent to a natural frame.
\end{definition}

\begin{definition}\label{def:ss-operator}
An operator $\boldsymbol{K}$ is said to be \emph{semisimple} if around any point it admits a local reference frame formed by eigenvector fields of $\boldsymbol{K}$. The frame is not required to be integrable.
\end{definition}

In some respects, Haantjes operators have a richer algebraic structure than Nijenhuis operators: for instance, if $\K$ is a Haantjes operator, so is every polynomial in $\K$ with coefficients in $C^\infty(M)$ \cite{Bog2004}, whereas for Nijenhuis operators the coefficients must, in general, be constant (see \cite{TT2021JGP}). For examples of Haantjes operators in Riemannian geometry and in classical mechanics, see \cite{TT2021JGP,TT2022AMPA,RTT2022CNS,RTT2024AMPA}.

\begin{theorem}[Haantjes \cite{Haa1955}]\label{thm:haantjes}
Let $\K$ be a semisimple operator, with eigenvalues of locally constant multiplicities. The following are equivalent:
\medskip
\begin{itemize}
\item[(a)] $\Ht_{\K}=0$;
\item[(b)] every eigen-distribution of $\K$ is integrable, and so is every direct sum of eigen-distributions;
\item[(c)] $\K$ admits an integrable frame of eigenvectors; equivalently, around any point there exist local coordinates in which $\K$ takes the diagonal form \eqref{eq:Ldiagonal}.
\end{itemize}
\end{theorem}

\subsection{Haantjes algebras}
\label{subsec:2.2}

Haantjes algebras, introduced in \cite{TT2021JGP} (see also \cite{RTT2023JNS}), are defined as follows.
\begin{definition}\label{def:HA}
A Haantjes algebra on $M$ is a set $\mathscr{H}$ of Haantjes  operators $\boldsymbol{K}:\mathfrak{X}(M)\to \mathfrak{X}(M)$ that generate:
\begin{itemize}
\item
a free module over the ring of smooth functions on $M$:
\begin{equation}
\label{eq:Hmod}
\mathcal{H}_{\left( f\boldsymbol{K}_{1} + g\boldsymbol{K}_2 \right)}(X,Y)= \mathbf{0}
 \, , \quad\forall\, X, Y \in \mathfrak{X}(M) \, , \quad \forall\, f,g \in C^\infty(M) \,  , \quad \forall ~\boldsymbol{K}_1,\boldsymbol{K}_2 \in  \mathscr{H} ;
\end{equation}
  \item
a ring  w.r.t. the composition operation
\begin{equation}
 \label{eq:Hring}
\mathcal{H}_{(\boldsymbol{K}_1 \, \boldsymbol{K}_2)}(X,Y)=\mathbf{0} \, , \qquad
\forall\, \boldsymbol{K}_1,\boldsymbol{K}_2\in  \mathscr{H} , \quad\forall\, X, Y \in \mathfrak{X}(M)\, .
\end{equation}
\end{itemize}
If
\begin{equation}
\boldsymbol{K}_1\,\boldsymbol{K}_2=\boldsymbol{K}_2\,\boldsymbol{K}_1 \, , \quad\qquad\ \forall~\boldsymbol{K}_1,\boldsymbol{K}_2 \in  \mathscr{H} ,
\end{equation}
the  algebra $\mathscr{H}$ is said to be an Abelian  Haantjes algebra. 
\end{definition}
In essence, a Haantjes algebra is an associative $C^\infty(M)$-algebra whose elements are Haantjes operators.

\subsection{Symplectic--Haantjes manifolds}
\label{subsec:2.3}
The theory of integrable and separable autonomous Hamiltonian systems that this paper extends to the time-dependent case is formulated on symplectic manifolds equipped with an Abelian Haantjes algebra of compatible operators.

\begin{definition}\label{def:oHman}
A symplectic--Haantjes (or $\omega \mathscr{H}$) manifold  of class $m$ is a triple $( M,\omega,\mathscr{H})$ which satisfies the following properties:
\begin{itemize}
\item[(i)]
$(M,\omega)$  is a   symplectic  manifold of dimension $ 2 \, n$;
\item[(ii)]
$\mathscr{H}$ is an Abelian Haantjes algebra of rank $m$;
\item[(iii)]
$(\omega,\mathscr{H})$ are algebraically compatible, that is
\beq
\omega(X,\boldsymbol{K} Y)=\omega(\boldsymbol{K} X,Y) \, , \qquad \forall \boldsymbol{K} \in \mathscr{H} ,
\eeq
or equivalently
\begin{equation}\label{eq:compOmH}
\boldsymbol{\Omega}\, \boldsymbol{K} =\boldsymbol{K}^T\boldsymbol{\Omega} \, ,\qquad \ \forall \boldsymbol{K} \in \mathscr{H} .
\end{equation}
\end{itemize}
Here $\boldsymbol{\Omega}:=\omega^\flat$ is the vector bundle isomorphism $X\mapsto i_X\omega$, so that $\omega(X,Y)=\langle\boldsymbol{\Omega}X,Y\rangle$; its inverse $P:=\boldsymbol{\Omega}^{-1}$ is the Poisson bivector of $\omega$.
\end{definition}

\subsection{Haantjes chains}
\label{subsec:2.4}

We use Haantjes chains in the form introduced in \cite{TT2022AMPA}.

\begin{definition} \label{def:7}
 Let $\mathscr{H}$ be a Haantjes algebra on $M$ of rank $m$. We shall say that a smooth function $H$ generates a Haantjes chain $\mathscr{C}$ of closed 1-forms of length $m$ if there exists
a distinguished basis $\{\boldsymbol{K}_1, \ldots, \boldsymbol{K}_m\}$ of $\mathscr{H}$
 such that
\begin{equation} \label{eq:MHchain}
\rd (\boldsymbol{K}^T_i \,\rd H)=\boldsymbol{0} \ , \quad\qquad i=1,\ldots ,m \ ,
\end{equation}
where $\boldsymbol{K}^{T}_{i}: \mathfrak{X}^{*}(M) \to \mathfrak{X}^{*}(M)$ is the transposed operator of $\boldsymbol{K}_{i}$. The (locally) exact 1-forms 
\beq
\rd H_i=\boldsymbol{K}^T_i \,\rd H,
\eeq
which are supposed to be linearly independent, are said to be the elements of the Haantjes chain of length $m$ generated by $H$. The functions $H_i$ are called the potential functions of the chain.
\end{definition}

The existence of Haantjes chains has been characterized in \cite{TT2022AMPA}: if the $1$-forms $\boldsymbol{K}_i^T\rd H$, where $\{\boldsymbol{K}_1,\ldots,\boldsymbol{K}_m\}$ is a basis of $\mathscr{H}$, span a codistribution of rank $m$, then $H$ generates a Haantjes chain if and only if this codistribution is Frobenius-integrable. A necessary condition is its invariance under the operators $\boldsymbol{K}^T$, $\boldsymbol{K}\in\mathscr{H}$.

\section{Cosymplectic--Haantjes manifolds}\label{sec:cH}

We now endow a cosymplectic manifold, in the formulation of Section~\ref{sec:albert}, with a Haantjes algebra of operators compatible with $\omega$. The operators are assumed to be semisimple, so that there exists an integrable frame of common eigenvectors, providing coordinates in which all of them take a diagonal form. 

\subsection{Semisimple Abelian Haantjes algebras}

We shall always assume that the eigenvalues of the operators have locally constant multiplicities. Under this assumption, by Theorem~\ref{thm:haantjes}, a semisimple Haantjes operator admits an integrable frame of eigenvectors.

\begin{definition} \label{def:semisimple}
A Haantjes algebra $\HH$ is said to be \emph{semisimple} if each $\K\in\HH$ is semisimple.
\end{definition}

If a semisimple Haantjes algebra is Abelian, its operators admit an integrable frame of common eigenvectors; equivalently, there exists a local chart in which all of them take a diagonal form simultaneously. Precisely, the following result holds.

\begin{theorem}[Haantjes coordinates \cite{TT2021JGP}]\label{thm:Hcoord}
Let $\HH$ be a semisimple Abelian Haantjes algebra on a manifold $M$ of dimension $N$. Around any point there exist coordinates $(y^1,\dots,y^N)$, called \emph{Haantjes coordinates}, in which all the operators of $\HH$ are simultaneously diagonal:
\[
\K=\sum_{j=1}^{N}\ell_j\,\frac{\partial}{\partial y^j}\otimes dy^j\qquad\text{for all }\K\in\HH ,
\]
where the eigenvalues $\ell_j\in C^\infty(M)$ depend on $\K$.
Equivalently, the operators of $\HH$ admit an integrable frame of common eigenvectors.
\end{theorem}

\begin{definition}[Joint eigen-distributions]\label{def:joint}
Let $\HH$ be Abelian and semisimple. At each point $x$ the operators of $\HH$, which commute and are diagonalizable, are simultaneously diagonalizable:
\[
T_xM=\bigoplus_{a}\cD_a(x),\qquad \K|_{\cD_a}=\lambda_a\,\Id\quad\text{for all }\K\in\HH,
\]
where the eigenvalues $\lambda_a$ depend on $\K$, and for $a\neq b$ there exists $\K\in\HH$ with $\lambda_a(x)\neq\lambda_b(x)$. The $\cD_a$ are the \emph{joint eigen-distributions} of $\HH$. We assume that their number and their ranks are locally constant.
\end{definition}

Throughout, for a distribution $\cD$ we write $X\in\cD$ when $X$ is a vector field such that $X(x)\in\cD(x)$ for all $x$. The dependence of the eigenvalues on the operator is understood; when several operators $\K_1,\K_2,\dots$ are considered, the eigenvalues of $\K_i$ are denoted by $\lambda_a^{(i)}$.

In Haantjes coordinates each $\cD_a$ is spanned by some of the coordinate vector fields $\partial/\partial y^j$. Consequently each $\cD_a$, and each direct sum of joint eigen-distributions, is integrable.

\subsection{Cosymplectic--Haantjes structures}

\begin{definition} \label{def:comp}
Let $(M,\eta,\omega)$ be a cosymplectic manifold. An operator $\K$ on $M$ is said to be \emph{compatible with $\omega$} if
\begin{equation*}\label{C1}\tag{C1}
\omega(\K X,Y)=\omega(X,\K Y)\qquad\text{for all }X,Y\in\XX(M).
\end{equation*}
\end{definition}

\begin{definition} \label{def:cH}
We say that a quadruple $(M,\eta,\omega,\HH)$ is a \emph{cosymplectic--Haantjes manifold} (or an $(\eta,\omega)\HH$ manifold) of class $m$ if:
\begin{itemize}
\item[(i)] $(M,\eta,\omega)$ is a cosymplectic manifold of dimension $2n+1$;
\item[(ii)] $\HH$ is a semisimple Abelian Haantjes algebra of rank $m$ on $M$;
\item[(iii)] each $\K\in\HH$ is compatible with $\omega$, i.e.\ it satisfies \eqref{C1}.
\end{itemize}
\end{definition}

\begin{remark} \label{rem:eta}
Condition \eqref{C1} involves only the $2$-form $\omega$. No compatibility with the $1$-form $\eta$ is required. This form enters the theory in two ways: through the normalization $\eta(R)=1$ of the Reeb vector field, which fixes the parametrization of its integral curves, and through the Poisson bracket. In particular, the operators of $\HH$ are not required to preserve the distribution $\ker\eta$; the meaning of this additional condition is discussed in Remark~\ref{rem:PH}.
\end{remark}

\subsection{Algebraic consequences of compatibility}

\begin{proposition}\label{prop:first}
Let $(M,\eta,\omega)$ be a cosymplectic manifold and $\K$ an operator on $M$ satisfying \eqref{C1}. The following properties hold.
\medskip
\begin{itemize}
\item[(i)] The Reeb vector field is an eigenvector of $\K$:
\[
\K R=\lambda_R\,R,\qquad \lambda_R:=\eta(\K R)\in C^\infty(M).
\]
\item[(ii)] The $1$-form
\[
\beta_{\K}:=\K^T\eta-\lambda_R\,\eta
\]
vanishes on $R$, and the operator $\K_0:=\K-R\otimes\beta_{\K}$ satisfies \eqref{C1} and preserves $\ker\eta$. Hence
\[
\K=\K_0+R\otimes\beta_{\K},
\]
and $\K$ preserves $\ker\eta$ if and only if $\beta_{\K}=0$.
\end{itemize}
\end{proposition}

\begin{proof}
(i) For every $Y$ we have $\omega(\K R,Y)=\omega(R,\K Y)=0$, hence $\K R\in\ker\omega=\cR$, that is, $\K R$ is proportional to $R$; the coefficient is $\eta(\K R)$.

(ii) We have $\beta_{\K}(R)=\eta(\K R)-\lambda_R=0$. For any $1$-form $\beta$ the operator $R\otimes\beta$, $X\mapsto\beta(X)R$, satisfies \eqref{C1}, because $\omega(R,\cdot)=0$; hence $\K_0$ satisfies \eqref{C1}. Moreover $\eta(\K_0X)=\eta(\K X)-\beta_{\K}(X)=\lambda_R\,\eta(X)$, so that $\K_0$ preserves $\ker\eta$. Finally, for $X\in\ker\eta$ we have $\eta(\K X)=\beta_{\K}(X)$. Hence $\K$ preserves $\ker\eta$ if and only if $\beta_{\K}$ vanishes on $\ker\eta$, that is, since $\beta_{\K}(R)=0$, if and only if $\beta_{\K}=0$.
\end{proof}

\begin{corollary}\label{cor:hom}
Let $(M,\eta,\omega,\HH)$ be a cosymplectic--Haantjes manifold and, for $\K\in\HH$, let $\lR{\K}$ denote the eigenvalue $\lambda_R$ of $\K$. The map $\K\mapsto\lR{\K}$ is a homomorphism of $C^\infty(M)$-algebras $\HH\to C^\infty(M)$:
\[
\lR{f\K_1+g\K_2}=f\lR{\K_1}+g\lR{\K_2},\quad \lR{\K_1\K_2}=\lR{\K_1}\lR{\K_2}.
\]
\end{corollary}

\begin{proof}
It follows from $\K_1\K_2R=\lR{\K_1}\lR{\K_2}R$ and from linearity.
\end{proof}

\subsection{Existence of Darboux--Haantjes coordinates}

We now prove the existence of a set of privileged coordinates, in which the form $\omega$ takes the Darboux form and the operators of the Haantjes algebra are diagonal. These special coordinates will be called \emph{Darboux--Haantjes} (DH) \emph{coordinates}.

\begin{lemma}\label{prop:structure}
Let $(M,\eta,\omega,\HH)$ be a cosymplectic--Haantjes manifold of dimension $2n+1$, and let $\cD_0,\cD_1,\dots,\cD_s$ be the joint eigen-distributions of $\HH$, with $R\in\cD_0$, so that $\lambda_0=\lambda_R$.
\medskip
\begin{itemize}
\item[(i)] If $X\in\cD_a$ and $Y\in\cD_b$ with $a\neq b$, then $\omega(X,Y)=0$.
\item[(ii)] For $a\geq1$ the restriction of $\omega$ to $\cD_a$ is non-degenerate, so that $\cD_a$ has even rank $2r_a$. The restriction of $\omega$ to $\cD_0$ has kernel $\cR$, so that $\cD_0$ has rank $2r_0+1$. Moreover $r_0+r_1+\dots+r_s=n$; in particular $s\leq n$ and $m\leq s+1\leq n+1$.
\end{itemize}
\end{lemma}

\begin{proof}
By Proposition~\ref{prop:first}(i), $R$ is a common eigenvector of the operators of $\HH$, with eigenvalues $\lambda_R$. Hence it belongs to one of the joint eigen-distributions, which we have denoted by $\cD_0$; thus $\cR\subset\cD_0$ and $\lambda_0=\lambda_R$.

(i) Let $X\in\cD_a$ and $Y\in\cD_b$, with $a\neq b$. For every $\K\in\HH$, condition \eqref{C1} gives $\omega(\K X,Y)=\omega(X,\K Y)$, that is,
\[
\big(\lambda_a-\lambda_b\big)\,\omega(X,Y)=0 .
\]
By Definition~\ref{def:joint}, at each point $x$ there exists $\K\in\HH$ such that $\lambda_a\neq\lambda_b$ at $x$. Therefore $\omega(X,Y)=0$.

(ii) We argue at a fixed point $x$, where (i) holds for tangent vectors as well. Let $X\in\cD_a(x)$ be such that $\omega(X,Y)=0$ for all $Y\in\cD_a(x)$. By (i), $\omega(X,Y)=0$ also for $Y\in\cD_b(x)$, $b\neq a$; hence $\omega(X,Z)=0$ for all $Z\in T_xM$, that is, $X\in\cR(x)$. Since $i_R\omega=0$, the kernel of the restriction of $\omega$ to $\cD_a$ is therefore $\cD_a\cap\cR$. For $a\geq1$ it vanishes, because $\cR\subset\cD_0$: the restriction is non-degenerate, and $\cD_a$ has even rank, say $2r_a$, with $r_a\geq1$. For $a=0$ it is $\cR$: hence $\omega$ induces a non-degenerate skew-symmetric form on $\cD_0/\cR$, which has even rank, say $2r_0$, and $\cD_0$ has rank $2r_0+1$.

Since $TM=\cD_0\oplus\cD_1\oplus\dots\oplus\cD_s$, we have
\[
2n+1=(2r_0+1)+2r_1+\dots+2r_s ,
\]
that is, $r_0+r_1+\dots+r_s=n$. As $r_a\geq1$ for $a\geq1$, this gives $s\leq n$.

Finally, let $\boldsymbol{P}_a$ be the projector onto $\cD_a$ along the sum of the other joint eigen-distributions, $a=0,\dots,s$. Each $\K\in\HH$ acts on $\cD_a$ as the multiplication by $\lambda_a$, so that
\[
\K=\sum_{a=0}^{s}\lambda_a\,\boldsymbol{P}_a .
\]
Hence $\HH$ is contained in the module generated by the $s+1$ operators $\boldsymbol{P}_0,\dots,\boldsymbol{P}_s$, and its rank $m$ is at most $s+1$.
\end{proof}

The next lemma describes the behaviour of the joint eigen-distributions along the flow of $R$.

\begin{lemma}\label{lem:bracket}
Under the hypotheses of Lemma~\ref{prop:structure}, let $X\in\cD_a$, with $a\geq1$. Then $[R,X]\in\cD_a\oplus\cR$.
\end{lemma}

\begin{proof}
By Theorem~\ref{thm:Hcoord}, the distributions $\cD_0$ and $\cD_0\oplus\cD_a$ are integrable. Since $R,X\in\cD_0\oplus\cD_a$, also $[R,X]\in\cD_0\oplus\cD_a$. We write
\[
[R,X]=Z_0+Z_a,\qquad Z_0\in\cD_0,\quad Z_a\in\cD_a .
\]

Let $Y\in\cD_0$. Since $\Lie_R\omega=0$ (Proposition~\ref{prop:reebinv}),
\[
0=(\Lie_R\omega)(X,Y)=R\big(\omega(X,Y)\big)-\omega([R,X],Y)-\omega(X,[R,Y]) .
\]
Here $\omega(X,Y)=0$ by Lemma~\ref{prop:structure}(i). Moreover $[R,Y]\in\cD_0$, because $\cD_0$ is integrable and contains $R$ and $Y$; hence $\omega(X,[R,Y])=0$, again by Lemma~\ref{prop:structure}(i). Therefore $\omega([R,X],Y)=0$. Since $\omega(Z_a,Y)=0$ for the same reason, we conclude that $\omega(Z_0,Y)=0$ for every $Y\in\cD_0$. Thus $Z_0$ belongs to the kernel of the restriction of $\omega$ to $\cD_0$, which is $\cR$ by Lemma~\ref{prop:structure}(ii). Hence $Z_0$ is proportional to $R$, and $[R,X]=Z_a+Z_0\in\cD_a\oplus\cR$.
\end{proof}

The existence of DH coordinates for a cosymplectic--Haantjes structure is established by the following theorem.

\begin{theorem}[DH coordinates]\label{thm:clock}
Let $(M,\eta,\omega,\HH)$ be a cosymplectic--Haantjes manifold of dimension $2n+1$. Around any point there exist Darboux coordinates $(t,q^i,p_i)$ for $(\eta,\omega)$ and a function $\tau$ with $R(\tau)\neq0$ such that, in the chart $(\tau,q^i,p_i)$,
\[
\omega=dq^i\wedge dp_i,\qquad R=R(\tau)\,\frac{\partial}{\partial\tau},
\]
and each $\K\in\HH$ is diagonal:
\begin{equation}\label{eq:clock}
\K=\lambda_R\,\frac{\partial}{\partial\tau}\otimes d\tau+\sum_{i=1}^{n}\lambda_i\Big(\frac{\partial}{\partial q^i}\otimes dq^i+\frac{\partial}{\partial p_i}\otimes dp_i\Big).
\end{equation}
Here $\partial/\partial\tau$, $\partial/\partial q^i$, $\partial/\partial p_i$ are the coordinate vector fields of the chart $(\tau,q,p)$, $R(\tau):=d\tau(R)$ is the derivative of $\tau$ along $R$, the eigenvalues $\lambda_R$ and $\lambda_i$ are smooth functions, and $\lambda_i=\lambda_R$ for the $r_0$ indices $i$ such that $\partial/\partial q^i,\partial/\partial p_i\in\cD_0$.

Conversely, let $(t,q,p)$ be Darboux coordinates and $\tau$ a function with $\partial\tau/\partial t\neq0$. Then the operators of the form \eqref{eq:clock} are semisimple Haantjes operators, commute with each other and satisfy \eqref{C1}.
\end{theorem}

\begin{proof}
\emph{Step 1: adapted coordinates.} By Theorem~\ref{thm:Hcoord} there exist Haantjes coordinates around any point, and each joint eigen-distribution is spanned by some of the coordinate vector fields. Grouping the coordinates accordingly, we write them as $(x_0,x_1,\dots,x_s)$, where $x_a=(x_a^1,x_a^2,\dots)$ is the group of coordinates whose coordinate vector fields span $\cD_a$. By Lemma~\ref{prop:structure}(ii), the group $x_0$ consists of $2r_0+1$ coordinates and the group $x_a$, $a\geq1$, of $2r_a$ coordinates.

\emph{Step 2: the coordinate $\tau$.} The distribution $\cR\oplus\cD_1\oplus\dots\oplus\cD_s$ is involutive: the bracket of vector fields of $\cD_a$ and $\cD_b$ belongs to $\cD_a\oplus\cD_b$ (Theorem~\ref{thm:Hcoord}), and $[R,X]\in\cD_a\oplus\cR$ for $X\in\cD_a$ (Lemma~\ref{lem:bracket}). Hence it is integrable; its corank is $2r_0$. Therefore, around any point there exist $2r_0$ independent functions $z^1,\dots,z^{2r_0}$ which are constant on its leaves. They satisfy $R(z^j)=0$ and, being constant along $\cD_1,\dots,\cD_s$, they depend on $x_0$ only. Let $\tau$ be any function of $x_0$ alone such that $R(\tau)\neq0$, for instance a coordinate $x_0^j$ with $R(x_0^j)\neq0$. Since the differentials $dz^j$ vanish on $R$ and $d\tau$ does not, $(\tau,z^1,\dots,z^{2r_0})$ are independent functions of the $2r_0+1$ variables $x_0$, and we replace $x_0$ by $(\tau,z)$. This change of coordinates involves only the group $x_0$. Hence the new chart, formed by $\tau$, $z$ and $x_1,\dots,x_s$, is still adapted: $\cD_0$ is spanned by $\partial/\partial\tau$ and the $\partial/\partial z^j$, and $\cD_a$, $a\geq1$, by the $\partial/\partial x_a^k$. Moreover $R(z^j)=0$ and, since $R\in\cD_0$, $R(x_a^k)=0$ for $a\geq1$. Hence $R=R(\tau)\,\partial/\partial\tau$.

\emph{Step 3: the form $\omega$ splits into blocks.} In the chart $(\tau,z,x_1,\dots,x_s)$ the following properties hold.
\begin{itemize}
\item[(a)] Since $i_R\omega=0$ and $R=R(\tau)\,\partial/\partial\tau$, the form $\omega$ contains no term with $d\tau$.
\item[(b)] By Lemma~\ref{prop:structure}(i), $\omega$ contains no term with differentials of two different groups. Hence
\[
\omega=\omega^{(0)}+\omega^{(1)}+\dots+\omega^{(s)},
\]
where $\omega^{(0)}$ contains only the differentials $dz^j$ and $\omega^{(a)}$, $a\geq1$, only the differentials $dx_a^k$.
\item[(c)] The coefficients of each $\omega^{(a)}$ depend only on the variables of its own group, namely $z$ for $a=0$ and $x_a$ for $a\geq1$. Indeed, let $v,w$ be two coordinates of that group and $u$ a coordinate which does not belong to it. The coefficient of $du\wedge dv\wedge dw$ in $d\omega$ is $\partial\omega_{vw}/\partial u$, because the components $\omega_{uv}$ and $\omega_{uw}$ vanish identically by (a) and (b). Since $d\omega=0$, we get $\partial\omega_{vw}/\partial u=0$.
\item[(d)] By Lemma~\ref{prop:structure}(ii), each $\omega^{(a)}$ is non-degenerate as a form in the variables of its own group.
\end{itemize}
Therefore each $\omega^{(a)}$ is a symplectic form in the variables of its own group.

\emph{Step 4: Darboux coordinates block by block.} By the symplectic Darboux theorem, applied to each $\omega^{(a)}$, there exist coordinates $(q^i,p_i)$, $i=1,\dots,n$, such that $\omega=dq^i\wedge dp_i$, each pair $(q^i,p_i)$ consisting of functions of the variables of one group only. In the chart $(\tau,q,p)$ we still have $R=R(\tau)\,\partial/\partial\tau$, because the new coordinates $q^i,p_i$ do not depend on $\tau$, so that the coordinate vector field $\partial/\partial\tau$ is the same in the two charts. Moreover $\cD_a$, $a\geq1$, is spanned by the $r_a$ pairs $\partial/\partial q^i,\partial/\partial p_i$ of its group, and $\cD_0$ by $\partial/\partial\tau$ and the $r_0$ pairs of its group. Since each $\K\in\HH$ acts on $\cD_a$ as the multiplication by $\lambda_a$, and $\lambda_0=\lambda_R$, we obtain eq.~\eqref{eq:clock}, where $\lambda_i$ denotes the eigenvalue of $\K$ on the joint eigen-distribution containing $\partial/\partial q^i$ and $\partial/\partial p_i$.

\emph{Step 5: the Darboux chart.} Let $t$ be a local function such that $dt=\eta$. In the chart $(\tau,q,p)$,
\[
\frac{\partial t}{\partial\tau}=\eta\Big(\frac{\partial}{\partial\tau}\Big)=\frac{\eta(R)}{R(\tau)}=\frac{1}{R(\tau)}\neq0 .
\]
Hence $(t,q,p)$ is a chart, in which $\eta=dt$ and $\omega=dq^i\wedge dp_i$: it is a Darboux chart for $(\eta,\omega)$.

\emph{The converse.} Since $\partial\tau/\partial t\neq0$, $(\tau,q,p)$ is a chart, in which $\omega=dq^i\wedge dp_i$; in particular the coordinate vector field $\partial/\partial\tau$ spans $\ker\omega$. The operators \eqref{eq:clock} are diagonal in this chart. Hence they are semisimple, their Haantjes torsion vanishes (Subsection~\ref{subsec:2.1}), and they commute with each other. Finally, \eqref{C1} holds on the coordinate vector fields: both sides vanish when one of the two vectors is $\partial/\partial\tau$, and for the remaining pairs \eqref{C1} reduces to the fact that $\partial/\partial q^i$ and $\partial/\partial p_i$ have the same eigenvalue $\lambda_i$.
\end{proof}

\begin{corollary}\label{cor:clock}
In the chart of Theorem~\ref{thm:clock}, the pair $(d\tau,\omega)$ is a cosymplectic structure, with Reeb vector field $\partial/\partial\tau=R/R(\tau)$, and each $\K\in\HH$ preserves $\ker d\tau$. Moreover, on each hypersurface $\tau=\mathrm{const}$ the form $\omega$ is symplectic, and the operators of $\HH$ induce on it a symplectic--Haantjes structure in the sense of Definition~\ref{def:oHman}.
\end{corollary}

\begin{proof}
In the chart $(\tau,q,p)$ the forms $d\tau$ and $\omega=dq^i\wedge dp_i$ are closed and $d\tau\wedge\omega^n\neq0$, so that $(d\tau,\omega)$ is a cosymplectic structure; its Reeb vector field is $\partial/\partial\tau$, because $i_{\partial/\partial\tau}\omega=0$ and $d\tau(\partial/\partial\tau)=1$. Moreover $\ker d\tau$ is spanned by the vector fields $\partial/\partial q^i,\partial/\partial p_i$, which are eigenvectors of each $\K$; hence each $\K$ preserves $\ker d\tau$.

On a hypersurface $\tau=\mathrm{const}$ the functions $(q^i,p_i)$ are coordinates and the restriction of $\omega$ is $dq^i\wedge dp_i$, which is symplectic. By eq.~\eqref{eq:clock}, each $\K$ restricts to an operator which is diagonal in the chart $(q,p)$, with the same eigenvalue on $\partial/\partial q^i$ and $\partial/\partial p_i$. Hence the restricted operators are semisimple Haantjes operators, commute with each other and are compatible with the restriction of $\omega$.
\end{proof}

\begin{remark}\label{rem:clock}
We call the function $\tau$ the \emph{adapted clock}: it plays the role of a clock adapted to the Haantjes algebra. In general it is different from the time $t$ defined by $\eta=dt$. Indeed, the operators of $\HH$ respect the foliation $\tau=\mathrm{const}$, but not necessarily the foliation $\cF_\eta$. They preserve $\ker\eta$ if and only if one can choose $\tau=t$ (Proposition~\ref{prop:tau-t}). In the Darboux chart $(t,q,p)$, where $R=\partial/\partial t$, the decomposition of Proposition~\ref{prop:first}(ii) reads
\begin{gather*}
\K_0=\lambda_R\,\frac{\partial}{\partial t}\otimes dt+\sum_{i=1}^{n}\lambda_i\Big(\frac{\partial}{\partial q^i}\otimes dq^i+\frac{\partial}{\partial p_i}\otimes dp_i\Big),\\
\beta_{\K}=\frac{1}{R(\tau)}\sum_{i=1}^{n}\big(\lambda_R-\lambda_i\big)\Big(\frac{\partial\tau}{\partial q^i}\,dq^i+\frac{\partial\tau}{\partial p_i}\,dp_i\Big),
\end{gather*}
where now the coordinate vector fields are those of the chart $(t,q,p)$. When $\lambda_R$ is a simple joint eigenvalue, that is, $r_0=0$, the foliation $\tau=\mathrm{const}$ is uniquely determined: its tangent distribution is $\cD_1\oplus\dots\oplus\cD_s$.
\end{remark}

\begin{proposition}\label{prop:tau-t}
Let $(M,\eta,\omega,\HH)$ be a cosymplectic--Haantjes manifold. The following conditions are equivalent:
\medskip
\begin{itemize}
\item[(a)] each $\K\in\HH$ preserves the distribution $\ker\eta$, that is, $\beta_{\K}=0$;
\item[(b)] around any point there exist Darboux coordinates $(t,q^i,p_i)$ for $(\eta,\omega)$ in which each $\K\in\HH$ is diagonal.
\end{itemize}
\addvspace{\medskipamount}
In this case the time $t$ is an adapted clock.
\end{proposition}

\begin{proof}
If (b) holds, $\ker\eta=\ker dt$ is spanned by the vector fields $\partial/\partial q^i,\partial/\partial p_i$, which are eigenvectors of each $\K$; this gives (a).

Assume (a). By Proposition~\ref{prop:first}(ii), $\eta(\K X)=\lambda_R\,\eta(X)$ for all $X$. If $X\in\cD_a$, then $\lambda_a\,\eta(X)=\lambda_R\,\eta(X)$ for all $\K\in\HH$; for $a\geq1$ there exists $\K$ with $\lambda_a\neq\lambda_R$, hence $\eta(X)=0$. Thus $\cD_a\subset\ker\eta$ for $a\geq1$.

Let $t$ be a local function such that $dt=\eta$. It is constant along $\cD_1,\dots,\cD_s$, and $R(t)=1$. Hence in Step~2 of the proof of Theorem~\ref{thm:clock} one can choose $\tau=t$. The resulting chart $(t,q^i,p_i)$, in which each $\K\in\HH$ is diagonal, is a Darboux chart for $(\eta,\omega)$. This is (b).
\end{proof}

\begin{remark}\label{rem:PH}
Under the equivalent conditions of Proposition~\ref{prop:tau-t} the theory reduces to known structures. Let $P$ be the Poisson bivector of $(\eta,\omega)$, defined by $P(df,dg)=\{f,g\}$, whose symplectic leaves are the leaves of $\cF_\eta$. In the chart of Proposition~\ref{prop:tau-t}(b) one checks at once that $\K P=P\K^T$ for all $\K\in\HH$, so that $(M,P,\HH)$ is a Poisson--Haantjes manifold in the sense of \cite{AT}. Moreover, by Corollary~\ref{cor:clock} with $\tau=t$, the operators of $\HH$ induce a symplectic--Haantjes structure on each symplectic leaf. In this paper the preservation of $\ker\eta$ is not assumed; its consequences for Haantjes chains are discussed after Proposition~\ref{prop:omega-chain}.
\end{remark}

\begin{example}\label{ex:wave}
Let $n=1$, let $(t,q,p)$ be Darboux coordinates and $\tau=t-q$. The operator
\[
\K=\frac{\partial}{\partial t}\otimes(dt-dq)
\]
is diagonal in the chart $(\tau,q,p)$, with $\lambda_R=1$ and $\lambda_1=0$, and satisfies \eqref{C1}; together with the identity it generates a cosymplectic--Haantjes structure of class $2$. Since $\K(\partial/\partial q)=-\partial/\partial t$, it does not preserve $\ker\eta$: here $\beta_{\K}=-dq$.
\end{example}

\section{First integrals and Haantjes chains}\label{sec:chains}

In this section we study Haantjes chains on cosymplectic--Haantjes manifolds. Such chains can be generated in two ways. In the first case, the generator is a first integral of the Reeb vector field, that is, a function $I$ such that $R(I)=0$. Then the potential functions of the chain are first integrals in involution (Theorem~\ref{thm:inv}). In the second case, the generator is an arbitrary function, in particular the Hamiltonian of a time-dependent system. The same conclusion holds, provided that the operators of the chain annihilate the Reeb vector field (Theorem~\ref{thm:C2}). When the generator is a time-dependent Hamiltonian $H$, the potential functions are first integrals of the dynamics if and only if the operators map the evolution vector field $E_H$ into $\ker\eta$ (Proposition~\ref{prop:omega-chain}). The existence of Haantjes chains is governed by the criterion of \cite{TT2022AMPA} and by the necessary condition of invariance, recalled at the end of Subsection~\ref{subsec:2.4}. Neither statement involves $\omega$ or $\eta$: both hold without changes on a cosymplectic--Haantjes manifold.

\subsection{Haantjes chains generated by first integrals}

We now show that the potential functions of a Haantjes chain generated by a first integral of $R$ are themselves first integrals of $R$, in involution.

\begin{theorem}\label{thm:inv}
Let $(M,\eta,\omega)$ be a cosymplectic manifold with Reeb vector field $R$, let $\K_1,\dots,\K_m$ be commuting operators satisfying \eqref{C1}, and let $I\in C^\infty(M)$ be such that
\[
R(I)=0,\qquad \K_i^T\,dI=dI_i,\quad i=1,\dots,m,
\]
for some functions $I_i$. Then:
\medskip
\begin{itemize}
\item[(i)] $R(I_i)=0$ for all $i$;
\item[(ii)] $X_{I_i}=\K_iX_I-\eta(\K_iX_I)\,R$;
\item[(iii)] the functions $I,I_1,\dots,I_m$ are pairwise in involution with respect to the Poisson bracket of $(\eta,\omega)$.
\end{itemize}
\addvspace{\medskipamount}
Neither the preservation of $\ker\eta$ nor the vanishing of the Haantjes torsion is needed.
\end{theorem}

\begin{proof}
(i) By Proposition~\ref{prop:first}(i), the vector field $\K_iR$ is proportional to $R$; hence $dI_i(R)=dI(\K_iR)=0$.

(ii) Since $R(I)=0$ we have $i_{X_I}\omega=dI$. Hence, by \eqref{C1},
\[
dI_i(Y)=\omega(X_I,\K_iY)=\omega(\K_iX_I,Y)
\]
for every $Y$, that is, $dI_i=i_{\K_iX_I}\omega$. By (i) we also have $dI_i=i_{X_{I_i}}\omega$, so that $X_{I_i}-\K_iX_I\in\ker\omega=\cR$, that is, it is proportional to $R$; the coefficient is fixed by $\eta(X_{I_i})=0$.

(iii) By (ii) and \eqref{C1},
\[
\{I_i,I_j\}=\omega(X_{I_i},X_{I_j})=\omega(\K_iX_I,\K_jX_I)=\omega(X_I,\K_i\K_jX_I).
\]
The operator $\K_i\K_j$ satisfies \eqref{C1}, because $\K_i$ and $\K_j$ commute; therefore
\[
\omega(X_I,\K_i\K_jX_I)=\omega(\K_i\K_jX_I,X_I)=-\omega(X_I,\K_i\K_jX_I)
\]
vanishes. In the same way $\{I_i,I\}=\omega(\K_iX_I,X_I)=0$.
\end{proof}

To apply Theorem~\ref{thm:inv} to a time-dependent Hamiltonian system, we compare the reference structure $(\eta,\omega)$ with the deformed one $(\eta,\Om_H)$. For a regular Poisson structure of corank one, such as that of a cosymplectic manifold, the $2$-forms which define it are determined up to a term $\alpha\wedge\xi$, where $\alpha$ is the $1$-form defining the symplectic foliation \cite{GMP}. Since $\Om_H-\omega=dH\wedge\eta$, the structures $(\eta,\omega)$ and $(\eta,\Om_H)$ induce the same Poisson structure, as observed by Jovanovi\'c and Luki\'c \cite{JL}. We state this in the following lemma.

\begin{lemma}[{\cite[Proposition~2.1]{JL}}]\label{lem:deformed}
Let $(M,\eta,\omega,H)$ be a time-dependent Hamiltonian system. For $f\in C^\infty(M)$, let $X^H_f$ denote the Hamiltonian vector field of $f$ with respect to the deformed structure $(\eta,\Om_H)$, and let $\{\cdot,\cdot\}_H$ denote the Poisson bracket of $(\eta,\Om_H)$.\footnote{Throughout the paper, $X_f$ and $\{\cdot,\cdot\}$ refer to the reference structure $(\eta,\omega)$.} Then, for all $f,g\in C^\infty(M)$:
\medskip
\begin{itemize}
\item[(i)] $i_{X_f}\Om_H=df-E_H(f)\,\eta$; consequently $X^H_f=X_f$;
\item[(ii)] $\{f,g\}_H=\{f,g\}$.
\end{itemize}
\end{lemma}

Item (ii) is \cite[Proposition~2.1(ii)]{JL}, and item (i) is established in its proof. The two items say that the reference and the deformed structures have the same Hamiltonian vector fields and the same Poisson bracket: they differ only in their Reeb vector fields, $R$ and $E_H$.

\begin{corollary}[Time-dependent Hamiltonian systems]\label{cor:albert}
Let $(M,\eta,\omega,H)$ be a time-dependent Hamiltonian system, and let $\K_1,\dots,\K_m$ be commuting operators compatible with the deformed form,
\[
\Om_H(\K_iX,Y)=\Om_H(X,\K_iY)\qquad\text{for all }X,Y\in\XX(M).
\]
Let $I\in C^\infty(M)$ be a first integral of the dynamics, $E_H(I)=0$, such that $\K_i^T\,dI=dI_i$, $i=1,\dots,m$, for some functions $I_i$. Then:
\medskip
\begin{itemize}
\item[(i)] $I_1,\dots,I_m$ are first integrals of $E_H$;
\item[(ii)] $X_{I_i}=\K_iX_I-\eta(\K_iX_I)\,E_H$, where $X_I$ and $X_{I_i}$ are the Hamiltonian vector fields of the reference structure $(\eta,\omega)$;
\item[(iii)] the functions $I,I_1,\dots,I_m$ are pairwise in involution with respect to the Poisson bracket of $(\eta,\omega)$.
\end{itemize}
\end{corollary}

\begin{proof}
By assumption the operators $\K_i$ satisfy \eqref{C1} with $\Om_H$ in place of $\omega$, that is, with respect to the cosymplectic structure $(\eta,\Om_H)$, whose Reeb vector field is $E_H$ (Proposition~\ref{thm:reeb-evol}). We apply Theorem~\ref{thm:inv} to this structure, with the notation of Lemma~\ref{lem:deformed}. Statement (i) of the theorem gives $E_H(I_i)=0$; statement (ii) gives
\[
X^H_{I_i}=\K_iX^H_I-\eta(\K_iX^H_I)\,E_H ;
\]
and statement (iii) gives the involutivity of $I,I_1,\dots,I_m$ with respect to $\{\cdot,\cdot\}_H$. Since $X^H_f=X_f$ for every $f$ and $\{\cdot,\cdot\}_H=\{\cdot,\cdot\}$ by Lemma~\ref{lem:deformed}, the three statements of the corollary follow.
\end{proof}

\begin{remark}\label{rem:generator}
In Corollary~\ref{cor:albert} the first integrals may depend explicitly on time. Moreover, the chain is generated by a first integral rather than by the Hamiltonian. Indeed, when $R(H)\neq0$ the function $H$ is not a first integral, since $E_H(H)=R(H)$. The Hamiltonian can generate a chain when the operators are compatible with $\Om_H$ and annihilate $E_H$; this case is treated in Subsection~\ref{subsec:hamiltonian}. The chains generated by $H$ with operators compatible with the reference form $\omega$ are studied in Proposition~\ref{prop:omega-chain}.
\end{remark}

\begin{remark}\label{rem:choice}
Given a Hamiltonian $H$, Definition~\ref{def:cH} can be applied to two cosymplectic structures with the same $\eta$. The first one is the reference structure $(\eta,\omega)$, whose Reeb vector field is $R$. The second one is the deformed structure $(\eta,\Om_H)$, whose Reeb vector field is the evolution vector field $E_H$. The second choice, which is in the spirit of Section~\ref{sec:albert}, is made in Corollaries~\ref{cor:albert} and~\ref{cor:hamiltonian}; the first one in Proposition~\ref{prop:omega-chain}. The two requirements are essentially incompatible. More precisely, on the open set where $X_H\neq0$, an operator $\K$ which satisfies \eqref{C1} with respect to $\omega$ satisfies it also with respect to $\Om_H$ if and only if
\[
\beta_{\K}=0\qquad\text{and}\qquad \K^T dH=\lambda_R\,dH .
\]
Indeed, setting $\alpha:=\K^TdH-\lambda_R\,dH$ and using $\eta\circ\K=\lambda_R\,\eta+\beta_{\K}$, one finds
\begin{multline*}
(dH\wedge\eta)(\K X,Y)-(dH\wedge\eta)(X,\K Y)\\
=\eta(Y)\,\alpha(X)+\eta(X)\,\alpha(Y)-dH(X)\,\beta_{\K}(Y)-dH(Y)\,\beta_{\K}(X).
\end{multline*}
Since $\alpha(R)=0$, evaluating on $(X,R)$ with $X\in\ker\eta$ gives $\alpha=R(H)\,\beta_{\K}$. Evaluating on $X,Y\in\ker\eta$ gives $dH(X)\,\beta_{\K}(Y)+dH(Y)\,\beta_{\K}(X)=0$, which forces $\beta_{\K}=0$ wherever $dH$ does not vanish on $\ker\eta$, that is, wherever $X_H\neq0$. In particular, a chain generated by $H$ with such an operator is trivial: its potential function satisfies $dH_{\K}=\lambda_R\,dH$, hence it is locally a function of $H$.
\end{remark}

\subsection{Haantjes chains generated by the Hamiltonian}\label{subsec:hamiltonian}

In Theorem~\ref{thm:inv} the generator of the chain is a first integral of $R$. This assumption can be replaced by a condition on the operators:
\begin{equation*}\label{C2}\tag{C2}
\K R=0,
\end{equation*}
that is, $\lambda_R=0$. For a time-dependent Hamiltonian system, this allows the Hamiltonian itself to generate a Haantjes chain (Corollary~\ref{cor:hamiltonian}).

\begin{theorem}\label{thm:C2}
Let $(M,\eta,\omega,\HH)$ be a cosymplectic--Haantjes manifold with Reeb vector field $R$, let $\K_1,\dots,\K_m\in\HH$ satisfy \eqref{C2}, and let $I\in C^\infty(M)$ be such that
\[
\K_i^T\,dI=dI_i,\qquad i=1,\dots,m,
\]
for some functions $I_i$. Then:
\medskip
\begin{itemize}
\item[(i)] $R(I_i)=0$ for all $i$;
\item[(ii)] the functions $I_1,\dots,I_m$ are pairwise in involution with respect to the Poisson bracket of $(\eta,\omega)$.
\end{itemize}
\addvspace{\medskipamount}
No assumption is made on $R(I)$.
\end{theorem}

\begin{proof}
(i) By \eqref{C2}, $R(I_i)=dI(\K_iR)=0$.

(ii) We use the coordinates $(\tau,q^k,p_k)$ of Theorem~\ref{thm:clock}. By \eqref{C2}, eq.~\eqref{eq:clock} reduces to
\[
\K_i=\sum_{k=1}^{n}\lambda_k^{(i)}\Big(\pd{}{q^k}\otimes dq^k+\pd{}{p_k}\otimes dp_k\Big),
\]
so that
\[
dI_i=\sum_{k=1}^{n}\lambda_k^{(i)}\Big(\pd{I}{q^k}\,dq^k+\pd{I}{p_k}\,dp_k\Big).
\]
Let $f$ and $g$ be first integrals of $R$. In the chart $(\tau,q,p)$ they do not depend on $\tau$, and $i_{X_f}\omega=df$. Since $\omega=dq^k\wedge dp_k$ and $\partial/\partial\tau$ spans $\ker\omega$,
\[
X_f=\pd{f}{p_k}\pd{}{q^k}-\pd{f}{q^k}\pd{}{p_k}+a\,\pd{}{\tau}
\]
for some function $a$, and therefore
\[
\{f,g\}=\omega(X_f,X_g)=\pd{f}{q^k}\pd{g}{p_k}-\pd{f}{p_k}\pd{g}{q^k}.
\]
By (i) we can take $f=I_i$ and $g=I_j$, and we obtain
\[
\{I_i,I_j\}=\sum_{k=1}^{n}\lambda_k^{(i)}\lambda_k^{(j)}\Big(\pd{I}{q^k}\pd{I}{p_k}-\pd{I}{p_k}\pd{I}{q^k}\Big)=0. \qedhere
\]
\end{proof}

\begin{corollary}[Chains generated by the Hamiltonian]\label{cor:hamiltonian}
Let $(M,\eta,\omega,H)$ be a time-dependent Hamiltonian system and $\HH$ a Haantjes algebra such that $(M,\eta,\Om_H,\HH)$ is a cosymplectic--Haantjes manifold. Let $\K_1,\dots,\K_m\in\HH$ be such that
\[
\K_iE_H=0,\qquad \K_i^T\,dH=dH_i,\qquad i=1,\dots,m,
\]
for some functions $H_i$. Then the functions $H_1,\dots,H_m$ are first integrals of $E_H$, pairwise in involution with respect to the Poisson bracket of $(\eta,\omega)$.
\end{corollary}

\begin{proof}
By Proposition~\ref{thm:reeb-evol}, $E_H$ is the Reeb vector field of $(\eta,\Om_H)$, so that the operators $\K_i$ satisfy \eqref{C2} with respect to this structure. Theorem~\ref{thm:C2}, applied to $(M,\eta,\Om_H,\HH)$ with $I=H$, gives $E_H(H_i)=0$ and the involutivity with respect to $\{\cdot,\cdot\}_H$, which coincides with $\{\cdot,\cdot\}$ by Lemma~\ref{lem:deformed}(ii).
\end{proof}

\begin{remark}\label{rem:C2}
Some comments on condition \eqref{C2} and on Theorem~\ref{thm:C2} are in order.
\begin{itemize}
\item[(a)] By Corollary~\ref{cor:hom}, the operators of $\HH$ satisfying \eqref{C2} form the kernel of the homomorphism $\K\mapsto\lR{\K}$, hence an ideal of $\HH$. In the notation of the proof of Lemma~\ref{prop:structure}, they are the operators with $\lambda_0=0$, that is, combinations of the projectors $\boldsymbol{P}_1,\dots,\boldsymbol{P}_s$; therefore they span a module of rank at most $s\leq n$.
\item[(b)] Condition \eqref{C2} is independent of the preservation of $\ker\eta$. In the decomposition of Proposition~\ref{prop:first}(ii), \eqref{C2} means $\lambda_R=0$, whereas $\K$ preserves $\ker\eta$ if and only if $\beta_{\K}=0$. For instance, the identity preserves $\ker\eta$ and does not satisfy \eqref{C2}; conversely, if $\K$ is the operator of Example~\ref{ex:wave}, then $\Id-\K$ satisfies \eqref{C1} and \eqref{C2} and does not preserve $\ker\eta$. Both cases occur in Section~\ref{sec:SW}. The operators of Subsection~\ref{subsec:SW-hamiltonian} satisfy \eqref{C2} with respect to $(\eta,\Om_H)$ and do not preserve $\ker\eta$. Those of Subsection~\ref{subsec:SW-lift} satisfy \eqref{C2} with respect to $(\eta,\Om_{H-\Phi})$ and preserve it.
\item[(c)] Unlike Theorem~\ref{thm:inv}, Theorem~\ref{thm:C2} requires the operators to be semisimple. For instance, in Darboux coordinates $(t,q,p)$ with $n=1$, the operators $\K_1=\partial/\partial t\otimes dq$ and $\K_2=\partial/\partial t\otimes dp$ commute and satisfy \eqref{C1} and \eqref{C2}, but they are not semisimple, since $\K_1^2=\K_2^2=0$. The function $I=t$ satisfies $\K_1^T\,dI=dq$ and $\K_2^T\,dI=dp$, but $\{q,p\}=1$.
\end{itemize}
\end{remark}

Operators satisfying \eqref{C2} can be obtained by correcting a compatible operator along the Reeb vector field.

\begin{lemma}\label{lem:construction}
Let $(M,\eta,\omega)$ be a cosymplectic manifold with Reeb vector field $R$, let $\K$ be an operator satisfying \eqref{C1}, and let $I,F\in C^\infty(M)$ with $R(F)=0$. On the open set where $R(I)\neq0$, the operator
\[
\Kh:=\K+\frac{1}{R(I)}\,R\otimes\big(dF-\K^T\,dI\big)
\]
satisfies \eqref{C1} and \eqref{C2}, and $\Kh^T\,dI=dF$.
\end{lemma}

\begin{proof}
For any $1$-form $\beta$ the operator $R\otimes\beta$ satisfies \eqref{C1}, because $i_R\omega=0$; hence $\Kh$ satisfies \eqref{C1}. Since $\K R=\lambda_R\,R$ by Proposition~\ref{prop:first}(i) and $R(F)=0$,
\[
\Kh R=\lambda_R\,R-\frac{dI(\K R)}{R(I)}\,R=0 .
\]
Finally,
\[
\Kh^T\,dI=\K^T\,dI+\frac{dI(R)}{R(I)}\,\big(dF-\K^T\,dI\big)=dF . \qedhere
\]
\end{proof}

For a time-dependent Hamiltonian system we apply Lemma~\ref{lem:construction} to the deformed structure $(\eta,\Om_H)$, whose Reeb vector field is $E_H$, with $I=H$; recall that $E_H(H)=R(H)$. In particular, let $F$ be any first integral of $E_H$. On the open set where $R(H)\neq0$, Lemma~\ref{lem:construction} with $\K=\Id$ gives the projector onto $\ker d(H-F)$ along $E_H$,
\[
\Kh=\Id-\frac{1}{R(H)}\,E_H\otimes d(H-F),
\]
which is a semisimple Haantjes operator.\footnote{Indeed, its eigen-distributions are the line bundle spanned by $E_H$, with eigenvalue $0$, and $\ker d(H-F)$, with eigenvalue $1$; both are integrable (Theorem~\ref{thm:haantjes}).} Hence every first integral of the dynamics is, where $R(H)\neq0$, the potential function of a Haantjes chain generated by $H$. Lemma~\ref{lem:construction} is applied in Subsection~\ref{subsec:SW-hamiltonian}; a chain generated by the Hamiltonian with operators of a different kind is given in Subsection~\ref{subsec:magosc}.

We now consider the chains generated by the Hamiltonian whose operators are compatible with the reference form $\omega$, rather than with $\Om_H$. Thus the Haantjes algebra does not depend on $H$. The potential functions are in general not in involution with $H$. Nevertheless, they can be first integrals of the dynamics, in involution with each other.

\begin{proposition}\label{prop:omega-chain}
Let $(M,\eta,\omega,\HH)$ be a cosymplectic--Haantjes manifold, and let $(M,\eta,\omega,H)$ be a time-dependent Hamiltonian system. Let $\K_1,\dots,\K_m\in\HH$ be such that
\[
\K_i^T\,dH=dH_i,\qquad i=1,\dots,m,
\]
for some functions $H_i$, and let $\lambda_R^{(i)}$ be the eigenvalue of $\K_i$ on $R$. Then:
\medskip
\begin{itemize}
\item[(i)] $R(H_i)=\lambda_R^{(i)}\,R(H)$;
\item[(ii)] $E_H(H_i)=R(H)\,\eta(\K_iE_H)$;
\item[(iii)] $\{H_i,H_j\}=R(H)\big(\lambda_R^{(j)}\,\eta(\K_iE_H)-\lambda_R^{(i)}\,\eta(\K_jE_H)\big)$.
\end{itemize}
\addvspace{\medskipamount}
In particular, on the open set where $R(H)\neq0$, the functions $H_1,\dots,H_m$ are first integrals of $E_H$ if and only if
\[
\K_iE_H\in\ker\eta,\qquad i=1,\dots,m,
\]
and in this case they are pairwise in involution.
\end{proposition}

\begin{proof}
(i) By Proposition~\ref{prop:first}(i), $R(H_i)=dH(\K_iR)=\lambda_R^{(i)}R(H)$.

(ii) Since $dH=i_{X_H}\omega+R(H)\,\eta$ (Proposition~\ref{prop:campi}), condition \eqref{C1} gives, for every vector field $Z$,
\[
dH_i(Z)=dH(\K_iZ)=\omega(\K_iX_H,Z)+R(H)\,\eta(\K_iZ),
\]
that is, $dH_i=i_{\K_iX_H}\omega+R(H)\,\K_i^T\eta$. For $Z=E_H=R+X_H$ the first term is $\omega(\K_iX_H,X_H)$, which vanishes by \eqref{C1} and the skew-symmetry of $\omega$.

(iii) Let $\tau$ be an adapted clock (Theorem~\ref{thm:clock}). By eq.~\eqref{eq:clock}, $\K^T d\tau=\lambda_R\,d\tau$ for every $\K\in\HH$. The $1$-form $\eta-d\tau/R(\tau)$ vanishes on $R$; hence the vector field $Y:=\sharp\big(\eta-d\tau/R(\tau)\big)$ satisfies $\eta(Y)=0$ and $i_Y\omega=\eta-d\tau/R(\tau)$. Let $\beta_i:=\beta_{\K_i}$ and $V_i:=(\K_i-\lambda_R^{(i)}\Id)Y$. Since $\K_i^T(i_Y\omega)=i_{\K_iY}\omega$ by \eqref{C1}, we have
\[
\beta_i=\big(\K_i^T-\lambda_R^{(i)}\big)\eta=i_{V_i}\omega .
\]
By (i) and the proof of (ii),
\[
i_{X_{H_i}}\omega=dH_i-R(H_i)\,\eta=i_{\K_iX_H+R(H)V_i}\,\omega .
\]
Hence $X_{H_i}-\K_iX_H-R(H)V_i$ is proportional to $R$, and
\begin{multline*}
\{H_i,H_j\}=\omega\big(\K_iX_H+R(H)V_i,\,\K_jX_H+R(H)V_j\big)=\omega(X_H,\K_i\K_jX_H)\\
+R(H)\big(\beta_i(\K_jX_H)-\beta_j(\K_iX_H)\big)+R(H)^2\,\omega(V_i,V_j).
\end{multline*}
The first term vanishes, because $\K_i\K_j$ satisfies \eqref{C1}, as in the proof of Theorem~\ref{thm:inv}. For the same reason the last term vanishes, since
\[
\omega(V_i,V_j)=\omega\big(Y,(\K_i-\lambda_R^{(i)}\Id)(\K_j-\lambda_R^{(j)}\Id)Y\big).
\]
Since $\K_i$ and $\K_j$ commute,
\[
\K_j^T\beta_i-\K_i^T\beta_j=\lambda_R^{(j)}\,\K_i^T\eta-\lambda_R^{(i)}\,\K_j^T\eta=\lambda_R^{(j)}\beta_i-\lambda_R^{(i)}\beta_j .
\]
Moreover, $\eta(\K_iE_H)=\lambda_R^{(i)}+\beta_i(X_H)$, because $\eta(X_H)=0$. Evaluating the last identity on $X_H$, we obtain (iii).

Finally, if $R(H)\neq0$, by (ii) the function $H_i$ is a first integral of $E_H$ if and only if $\eta(\K_iE_H)=0$. If this holds for all $i$, then (iii) gives $\{H_i,H_j\}=0$.
\end{proof}

Proposition~\ref{prop:omega-chain} complements Corollary~\ref{cor:hamiltonian}. There the operators are compatible with $\Om_H$ and annihilate $E_H$; here they are compatible with $\omega$ and map $E_H$ into $\ker\eta$. By Proposition~\ref{prop:first}(ii), $\eta(\K_iE_H)=\lambda_R^{(i)}+\beta_{\K_i}(X_H)$; moreover, by items (i) and (ii), $\{H_i,H\}=E_H(H_i)-R(H_i)=R(H)\,\beta_{\K_i}(X_H)$. When the operators preserve $\ker\eta$, the potential functions are therefore in involution with $H$, and the condition reduces to $\lambda_R^{(i)}=0$: the first integrals are time-independent, while the potential functions with $\lambda_R^{(i)}\neq0$ describe the integrability of the frozen-time systems on the leaves $t=\mathrm{const}$, rather than that of the dynamics. When the operators do not preserve $\ker\eta$, the two terms can compensate each other, and by item (i) the first integrals depend explicitly on time wherever $\lambda_R^{(i)}R(H)\neq0$. Such a compensation does not occur in general: for the operator $\K$ of Example~\ref{ex:wave} and $H=p^2/2+G(t-q)$ we have $\K^T\,dH=dG(t-q)$ and $\eta(\K E_H)=1-p$, so that $G(t-q)$ is not a first integral, and $\{G(t-q),H\}=-G'(t-q)\,p$.

Items (i) and (ii) hold for any operators satisfying \eqref{C1}. Item (iii), instead, requires semisimplicity, as in Theorem~\ref{thm:C2}: for the operators of Remark~\ref{rem:C2}(c) and $H=t$, the potential functions $q$ and $p$ are first integrals of $E_t=\partial/\partial t$, but $\{q,p\}=1$.

\begin{remark}\label{rem:clock-hamiltonian}
The adapted clock provides a simple way of satisfying the condition of Proposition~\ref{prop:omega-chain}. Let $\tau$ be an adapted clock, and let the Hamiltonian be of the form
\[
H=\Psi(H_1,\dots,H_m)+f(\tau),
\]
where $H_1,\dots,H_m$ are the potential functions of a chain generated by $H$, as in Proposition~\ref{prop:omega-chain}, and $\Psi$ and $f$ are functions of $m$ variables and of one variable, respectively. Then, where $R(H)\neq0$, the functions $H_i$ are first integrals of $E_H$ if and only if they are first integrals of $E_{f(\tau)}$, that is, of the dynamics of the Hamiltonian $f(\tau)$. Indeed,
\[
E_H(H_i)=E_{f(\tau)}(H_i)+\sum_{j=1}^{m}\pd{\Psi}{H_j}\,\{H_i,H_j\} .
\]
If the functions $H_i$ are first integrals of $E_H$, they are in involution by Proposition~\ref{prop:omega-chain}, hence first integrals of $E_{f(\tau)}$. Conversely, let $E_{f(\tau)}(H_i)=0$ for all $i$. Then $R(H_i)=f'(\tau)\{\tau,H_i\}$, hence $R(H)=f'(\tau)\,E_H(\tau)$, and $f'(\tau)\neq0$. By items (ii) and (iii) of Proposition~\ref{prop:omega-chain}, $\{H_i,H_j\}=\lambda_R^{(j)}E_H(H_i)-\lambda_R^{(i)}E_H(H_j)$, and by item (i) $\sum_j(\partial\Psi/\partial H_j)\,\lambda_R^{(j)}=1-f'(\tau)R(\tau)/R(H)$. Hence the above identity becomes
\[
\frac{f'(\tau)\,R(\tau)}{R(H)}\,E_H(H_i)+\lambda_R^{(i)}\sum_{j=1}^{m}\pd{\Psi}{H_j}\,E_H(H_j)=0,\qquad i=1,\dots,m .
\]
Multiplying by $\partial\Psi/\partial H_i$ and summing over $i$, we find that the sum vanishes; hence $E_H(H_i)=0$.

The vector field $E_{f(\tau)}=R+f'(\tau)\,X_\tau$ has a simple meaning. Let $\widetilde E_F$ denote the evolution vector field of a function $F$ with respect to the cosymplectic structure $(d\tau,\omega)$ of Corollary~\ref{cor:clock}. A computation in the chart $(\tau,q,p)$ gives
\[
E_{f(\tau)}=R(\tau)\,\widetilde E_{-f'(\tau)\,t} .
\]
Thus the roles of the time function and of the adapted clock are exchanged: the first integrals are those of a time-dependent Hamiltonian system in which the clock $\tau$ is the time and the function $-f'(\tau)\,t$ is the Hamiltonian. For $\tau=t$, which is possible when the operators preserve $\ker\eta$ (Proposition~\ref{prop:tau-t}), we have $E_{f(t)}=R$: the first integrals are time-independent, and the term $f(t)$ does not affect the dynamics.

For instance, let $(t,q,p)$ be Darboux coordinates and $\tau:=t-\sum_kg_k(q^k,p_k)$, where the $g_k$ are functions of two variables. By the converse part of Theorem~\ref{thm:clock}, the operators of the form~\eqref{eq:clock} are semisimple Haantjes operators, commute with each other and satisfy \eqref{C1}. In the chart $(\tau,q,p)$ we have $t=\tau+\sum_kg_k(q^k,p_k)$. For $k=1,\dots,n$, let $H_k(\tau,q^k,p_k)$ be a first integral of the system with one degree of freedom, time $\tau$ and Hamiltonian $-f'(\tau)\,g_k(q^k,p_k)$. Then $E_{f(\tau)}(H_k)=0$, and for every $\Psi$ the function $H=\Psi(H_1,\dots,H_n)+f(\tau)$ generates a chain of operators of the form~\eqref{eq:clock}, with potential functions $H_1,\dots,H_n$. Hence, where $R(H)$ and the derivatives $\partial\Psi/\partial H_k$ do not vanish, the functions $H_k$ are $n$ first integrals of $E_H$ in involution, which in general depend explicitly on time. An example with a natural Hamiltonian, in which the clock is a function of the Hamiltonian itself, is given in Subsection~\ref{subsec:KC}.
\end{remark}

\subsection{The meaning of time}\label{subsec:time}

\begin{definition}\label{def:time-indep}
A function $f\in C^\infty(M)$ is \emph{time-independent} with respect to the cosymplectic structure $(\eta,\omega)$ if it is a first integral of the Reeb vector field, that is, $R(f)=0$.
\end{definition}

This notion depends on the Reeb distribution only: it involves neither $\eta$ nor the choice of a clock. Indeed, the condition $R(f)=0$ means that $f$ does not depend on $t$ in a Darboux chart $(t,q,p)$. Equivalently, $f$ does not depend on $\tau$ in the chart $(\tau,q,p)$ of Theorem~\ref{thm:clock}. In particular, the coordinates $q^i,p_i$ of that chart are $2n$ independent time-independent functions.

For a time-dependent Hamiltonian system $(M,\eta,\omega,H)$ there are two cosymplectic structures with the same $\eta$, hence with the same time function $t$, and Definition~\ref{def:time-indep} gives two different notions.
\begin{itemize}
\item[(1)] With respect to the reference structure $(\eta,\omega)$, a function $f$ is time-independent if $R(f)=0$: in a Darboux chart for $(\eta,\omega)$, it does not depend explicitly on $t$.
\item[(2)] With respect to the deformed structure $(\eta,\Om_H)$, whose Reeb vector field is $E_H$, a function $f$ is time-independent if
\[
E_H(f)=R(f)+\{f,H\}=0,
\]
that is, if it is a first integral of the dynamics. Such a function depends in general explicitly on $t$.
\end{itemize}
For instance, for $H=p^2/2$ on $\R\times T^*\R$ the function $f=q-t\,p$ is a first integral of $E_H=\partial/\partial t+p\,\partial/\partial q$, although $R(f)=-p$.

When the theory of Sections~\ref{sec:cH} and~\ref{sec:chains} is applied to the deformed structure, as in Corollaries~\ref{cor:albert} and~\ref{cor:hamiltonian}, every statement about time refers to the second notion. In particular, the coordinates $q^i,p_i$ of the adapted chart, in which $\Om_H=dq^i\wedge dp_i$, are $2n$ independent first integrals of the dynamics.

\section{The ``kinematics'' of cosymplectic structures}\label{sec:kinematics}

Let $(M,\eta,\omega)$ be a cosymplectic manifold. The cosymplectic structures $(\eta,\Om_G)$, where $\Om_G=\omega+dG\wedge\eta$ and $G\in C^\infty(M)$, will be called \emph{references}. Any two of them are related by
\[
\Om_G=\Om_H+d(G-H)\wedge\eta .
\]
This relation has the same form as the fundamental formula of rigid kinematics,
\[
\boldsymbol{v}_P=\boldsymbol{v}_O+\boldsymbol{w}\times(P-O),
\]
which gives the velocities of the points of a rigid body with angular velocity $\boldsymbol{w}$. In this section we show that the resemblance is not accidental. The Reeb vector field of a reference depends on the reference as the velocity of a point of a rigid body depends on the point; the Poisson bivector, which is common to all the references, plays the role of the angular velocity; and for $n=1$ the first formula is the second one, with the wedge product of $1$-forms in place of the cross product (Proposition~\ref{prop:kinematics} and Remark~\ref{rem:kinematics}).

The mechanical meaning of the references is the following. In the formulation of Section~\ref{sec:albert}, a time-dependent Hamiltonian system is encoded in the cosymplectic structure $(\eta,\Om_H)$, and its decomposition $\Om_H=\omega+dH\wedge\eta$ into a reference structure and a Hamiltonian is an additional choice (Remark~\ref{rem:encoded}). A change of reference changes the Hamiltonian which describes the system (Remark~\ref{rem:change-ref}), just as a change of frame changes the description of a motion. This kinematics of cosymplectic structures underlies the constructions of Sections~\ref{sec:HJ} and~\ref{sec:lift-descent}, where the reference is adapted to a first integral of the system.

We start with the ``composition'' of cosymplectic structures, namely a chain of successive deformations.
Precisely, let $(\eta,\omega)$ be a cosymplectic structure over a manifold $M$, with Reeb vector field $R$, and let $H\in C^{\infty}(M)$. A first deformation is given by $\Om_H:=\omega+dH\wedge\eta$. As shown in Section~\ref{sec:albert}, $(\eta,\Om_H)$ is again cosymplectic, with Reeb vector field
\beq
R_H\equiv E_H=R+X_H .
\eeq
Due to Lemma~\ref{lem:deformed}, the induced Poisson brackets coincide.
Let us now deform the structure $(\eta,\Om_H)$ by means of a function $F\in C^{\infty}(M)$. Precisely, we define
\beq
\Om_{H+F}:=\Om_H+dF\wedge\eta=\omega+(dH+dF)\wedge\eta .
\eeq
The structure $(\eta,\Om_{H+F})$ is cosymplectic, with Reeb vector field
\beq \label{eq:7.3}
E_{H+F}=R+X_{H+F}=R+X_H+X_F=E_H+X_F .
\eeq
As an immediate consequence we observe that, by deforming $(\eta,\Om_H)$ with $F=-H$, we get back the original structure $(\eta,\omega)$.
Now, let us put $G=H+F$. We have
\beq \label{eq:7.4}
\Om_G=\Om_H+d(G-H)\wedge\eta ,
\eeq
which is the fundamental relation expressing a cosymplectic structure as a deformation of a previous one.

\begin{remark}\label{rem:change-ref}
Let $G,G'\in C^\infty(M)$ be two arbitrary functions. By eq.~\eqref{eq:7.4},
\[
\Om_{G'}=\Om_G+d(G'-G)\wedge\eta .
\]
As a consequence, if we move from the ``old'' reference $(\eta,\Om_G)$ to the ``new'' reference $(\eta,\Om_{G'})$, a system described by the Hamiltonian $H_{\mathrm{old}}$ in the old geometry is described in the new one by the Hamiltonian
\[
H_{\mathrm{new}}=H_{\mathrm{old}}+G-G' .
\]
In particular, the system $(M,\eta,\omega,H)$ has Hamiltonian $H-G$ with respect to the reference $(\eta,\Om_G)$, and vanishing Hamiltonian with respect to $(\eta,\Om_H)$.
\end{remark}

\begin{proposition}\label{prop:kinematics}
Let $(M,\eta,\omega)$ be a cosymplectic manifold of dimension $2n+1$ and, for $G\in C^\infty(M)$, let $E_G$ be the Reeb vector field of $(\eta,\Om_G)$. For all $G,H\in C^\infty(M)$ the following properties hold:
\medskip
\begin{itemize}
\item[(i)] $E_G=E_H+X_{G-H}$, and the map $F\mapsto X_F$ is skew-symmetric, that is, $X_F(K)=-X_K(F)$ for all $F,K\in C^\infty(M)$; in particular, $(E_G-E_H)(G-H)=0$;
\item[(ii)] $E_G=E_H$ if and only if $\Om_G=\Om_H$, that is, if and only if $d(G-H)\wedge\eta=0$;
\item[(iii)] $\eta(E_G)=1$ and $i_{E_G}(\eta\wedge\omega^n)=\Om_G^{\,n}$.
\end{itemize}
\end{proposition}

\begin{proof}
(i) The first relation is eq.~\eqref{eq:7.3} with $F=G-H$, and $X_F(K)=\{K,F\}=-X_K(F)$.

(ii) Let $F:=G-H$. By (i), $E_G=E_H$ if and only if $X_F=0$, that is, by Proposition~\ref{prop:campi}, if and only if $dF=R(F)\,\eta$; this is equivalent to $dF\wedge\eta=0$. Moreover $\Om_G-\Om_H=dF\wedge\eta$ by eq.~\eqref{eq:7.4}.

(iii) Since $E_G$ is the Reeb vector field of $(\eta,\Om_G)$, we have $\eta(E_G)=1$ and $i_{E_G}\Om_G=0$, hence $i_{E_G}(\eta\wedge\Om_G^{\,n})=\Om_G^{\,n}$; and $\eta\wedge\Om_G^{\,n}=\eta\wedge\omega^n$ by Proposition~\ref{prop:deformata}(ii).
\end{proof}

\begin{remark}\label{rem:kinematics}
Proposition~\ref{prop:kinematics} gives a precise meaning to the analogy described at the beginning of the section.
\begin{itemize}
\item[(a)] \emph{Rigid motions.} The velocity field of a rigid body is affine, with a skew-symmetric linear part. By item (i), the same holds for the map which associates with each reference $(\eta,\Om_G)$ its Reeb vector field $E_G$; its linear part is given by the Poisson bivector, which is the same for all the references (Lemma~\ref{lem:deformed}). The relation $(E_G-E_H)(G-H)=0$ corresponds to the equiprojectivity of the velocity field, $(\boldsymbol{v}_P-\boldsymbol{v}_O)\cdot(P-O)=0$. Item (ii) corresponds to the fact that the points of a line parallel to $\boldsymbol{w}$ have the same velocity, so that $\eta$ plays the role of the axis. Finally, the relation $\eta(E_G)=1$ corresponds to the scalar invariant $\boldsymbol{w}\cdot\boldsymbol{v}_P$, which does not depend on $P$. Since this invariant does not vanish, the motion is helical: no reference has a vanishing Reeb vector field. For $n=1$, by item (iii), the map $X\mapsto i_X(\eta\wedge\omega)$ sends $E_G$ to $\Om_G$, so that eq.~\eqref{eq:7.4} is the image of the relation $E_G=E_H+X_{G-H}$. Here $d(G-H)$ corresponds to $P-O$ and $\eta$, up to the sign, to $\boldsymbol{w}$.
\item[(b)] \emph{Relative motions.} With respect to the reference $(\eta,\Om_G)$ the system $(M,\eta,\omega,H)$ has Hamiltonian $H-G$ (Remark~\ref{rem:change-ref}). The relation $E_H=E_G+X_{H-G}$ is then the composition of velocities. The first term, $E_G$, is the transport velocity: along its integral curves the Darboux coordinates $x^k,y_k$ of the reference are constant. The second term, the Hamiltonian vector field of the relative Hamiltonian $H-G$, is the relative velocity. Accordingly, $E_H(f)=E_G(f)+\{f,H-G\}$ for every $f\in C^\infty(M)$.
\end{itemize}
\end{remark}

\section{The theory of separability of the Hamilton--Jacobi equation}\label{sec:HJ}

In this section, we will discuss the role of cosymplectic--Haantjes geometry in the Hamilton--Jacobi theory. In essence, we shall prove that the existence of a Haantjes algebra $\HH$ of $(1,1)$-tensor fields compatible with the presymplectic form $\Om_H$ enables us to determine separation variables for the Hamilton--Jacobi equation associated with an integrable system, in a systematic and elegant way. A geometric Hamilton--Jacobi theory on cosymplectic manifolds has been developed in \cite{dLS2017}; here we are concerned with complete integrals and with their separability.

The idea of our construction is to introduce an auxiliary cosymplectic structure, related to a specific first integral $I$, in which this integral is time-independent. With respect to this structure the system is autonomous, with Hamiltonian $I$. Locally, $M$ becomes the product $\R\times N$ of Example~\ref{ex:products}: here $N$ is a symplectic manifold, of which each symplectic leaf of $M$ is a copy, and $I$ is a function on $N$. Under the hypotheses of Theorem~\ref{thm:reduction}(ii), the algebra $\HH$ induces a Haantjes algebra on $N$, which allows us to separate the Hamilton--Jacobi equation associated with $I$. A solution of the Hamilton--Jacobi equation for the original Hamiltonian $H$ is then the sum of two contributions: a solution of the Hamilton--Jacobi equation for $I$, and the generating function $\chi$ of the canonical transformation which relates the Darboux charts of the original and of the auxiliary structures. In short, the procedure consists of two steps. First, the Hamilton--Jacobi equation associated with $I$ is separated on $N$ (Theorem~\ref{thm:JH}). Then the resulting complete integral $S_I$ is transferred to the original system by means of Proposition~\ref{prop:HJ-transfer}, which gives $S_H=S_I+\chi$ (Corollary~\ref{cor:separation}).

\subsection{The geometry adapted to a first integral}\label{subsec:adapted}

Let $(M,\eta,\omega,H)$ be a time-dependent Hamiltonian system, with deformed structure $(\eta,\Om_H)$, and let $I_1,\ldots,I_n$ be first integrals of $E_H$ in involution. Let $I\in\{I_1,\ldots,I_n\}$. From eq.~\eqref{eq:7.4} we obtain the relation
\beq
\Om_H=\Om_{H-I}+dI\wedge\eta .
\eeq
Thus, by Remark~\ref{rem:change-ref}, the system, in the reference $(\eta,\Om_{H-I})$, is described by the Hamiltonian $I$.

\begin{lemma}\label{lem:autonomous}
In the cosymplectic reference $(\eta,\Om_{H-I})$, the functions $I_1,\ldots,I_n$ are time-independent.
\end{lemma}
\begin{proof}
Let us observe that, by eq.~\eqref{eq:7.3}, the Reeb vector field is
\beq
R_{H-I}=E_H-X_I .
\eeq
Thus we get immediately
\[
R_{H-I}(I_j)=E_{H-I}(I_j)=E_H(I_j)-X_I(I_j)=0,\qquad j=1,\ldots,n,
\]
where we used that $I_j$ is a first integral of $E_H$ and that $X_I(I_j)=\{I_j,I\}=0$.
\end{proof}
Let $(t,x^k,y_k)$ be a Darboux chart for $(\eta,\Om_{H-I})$. We have that $I=I(x,y)$. Let $(t,q^i,p_i)$ be a Darboux chart for $(\eta,\omega)$. Shrinking the domains if necessary, we assume that the two charts are defined on the same contractible open set $\mathcal{U}\subset M$.

\begin{proposition}\label{prop:PC-relation}
On $\mathcal{U}$ the following relation holds:
\beq \label{eq:7.7}
p_i\,dq^i-H\,dt=y_k\,dx^k-I\,dt+d\chi ,
\eeq
where $\chi\in C^{\infty}(\mathcal{U})$ is a function determined up to an additive constant.
\end{proposition}
\begin{proof}
It suffices to notice that, on the one hand,
\[
d\big(p_i\,dq^i-H\,dt\big)=-\big(dq^i\wedge dp_i+dH\wedge dt\big)=-\Om_H ,
\]
because $(t,q^i,p_i)$ is a Darboux chart for $(\eta,\omega)$. On the other hand,
\[
d\big(y_k\,dx^k-I\,dt\big)=-\big(dx^k\wedge dy_k+dI\wedge dt\big)=-\big(\Om_{H-I}+dI\wedge dt\big),
\]
where we took into account that $(t,x^k,y_k)$ is a Darboux chart for $(\eta,\Om_{H-I})$. Since
$\Om_H=\Om_{H-I}+dI\wedge dt$, the difference between the two Poincar\'e--Cartan forms is closed on $\mathcal{U}$ and, since $\mathcal{U}$ is contractible, by the Poincar\'e lemma there exists a function $\chi\in C^{\infty}(\mathcal{U})$, unique up to an additive constant, such that relation \eqref{eq:7.7} holds.
\end{proof}
Clearly, $\chi$ is the generating function of a time-dependent canonical transformation from $(q^i,p_i)$ to $(x^k,y_k)$, with new Hamiltonian $I$; for a geometric treatment of canonical transformations on cosymplectic manifolds see \cite{AER2023}. The idea of mapping a time-dependent Hamiltonian system into an autonomous one, whose Hamiltonian is an exact invariant of the original system, goes back to the work of Leach \cite{Leach1977a}, who used time-dependent linear canonical transformations for Hamiltonians of harmonic oscillator type. For one degree of freedom, Lewis and Leach \cite{LL1982} determined all the potentials which admit an invariant quadratic in the momentum, and transformed the corresponding systems into autonomous ones; for two degrees of freedom, invariants which are linear or quadratic in the momenta were studied by Grammaticos and Dorizzi \cite{GD1984}. For general potentials and $n$ degrees of freedom the method was developed by Struckmeier and Riedel \cite{SR2001,SR2002}, by means of canonical transformations in the extended phase space which also rescale the time. Here the time is not transformed, and the construction is formulated in terms of the cosymplectic structure $(\eta,\Om_{H-I})$, for an arbitrary first integral $I$.

The following results explain the relevance of this construction for the determination of separating coordinates. The first one is an instance of the mapping of the solutions of the Hamilton--Jacobi equation induced by a canonical transformation, which was studied in \cite{TdC2014}.
\begin{proposition}[see {\cite[Section~2]{TdC2014}}]\label{prop:HJ-transfer}
Let $(t,q^i,p_i)$, $(t,x^k,y_k)$ and $\chi$ be as in Proposition~\ref{prop:PC-relation}, and let $S_I(t,x^1,\dots,x^n;\alpha_1,\dots,\alpha_n)$ be a complete integral of
\begin{equation}\label{eq:HJ-I}
\pd{S}{t}+I\Big(x^1,\dots,x^n,\pd{S}{x^1},\dots,\pd{S}{x^n}\Big)=0 .
\end{equation}
Let $\alpha_j=\alpha_j(t,x,y)$ be the functions on $M$ defined by the equations
\begin{equation}\label{eq:alpha-def}
y_k=\pd{S_I}{x^k}(t,x;\alpha),\qquad k=1,\dots,n,
\end{equation}
and assume that $(t,q^i,\alpha_j)$ are local coordinates on $M$. Then the function
\[
S_H:=S_I+\chi ,
\]
written in the coordinates $(t,q^i,\alpha_j)$, is, for all values of the parameters $\alpha_j$, a solution of the Hamilton--Jacobi equation for the Hamiltonian $H$,
\begin{equation}\label{eq:HJ-H}
\pd{S}{t}+H\Big(t,q^1,\dots,q^n,\pd{S}{q^1},\dots,\pd{S}{q^n}\Big)=0 .
\end{equation}
\end{proposition}

Indeed, the matrix $\partial^2S_I/\partial x^k\partial\alpha_j$ is invertible, because $S_I$ is a complete integral, so that eq.~\eqref{eq:alpha-def} can be solved with respect to the parameters. For fixed values of the parameters, it defines a submanifold of $M$ on which $y_k\,dx^k-I\,dt=dS_I$, and the statement is the result of \cite[Section~2]{TdC2014}, applied to the canonical transformation of Proposition~\ref{prop:PC-relation}.

\begin{proposition}\label{prop:HJ-complete}
Let $S_I$, $\alpha_j$ and $S_H$ be as in Proposition~\ref{prop:HJ-transfer}.
\medskip
\begin{itemize}
\item[(i)] Assume that $(t,q^i,\alpha_j)$ are local coordinates on $M$. Then $S_H$ is a complete integral of eq.~\eqref{eq:HJ-H}, and
\[
\pd{S_H}{\alpha_j}=\pd{S_I}{\alpha_j},\qquad j=1,\dots,n,
\]
where the derivatives are those of the charts $(t,q^i,\alpha_j)$ and $(t,x^k,\alpha_j)$, respectively.
\item[(ii)] If $x^k=x^k(t,q)$, then $(t,q^i,\alpha_j)$ are local coordinates on $M$.
\end{itemize}
\end{proposition}

\begin{proof}
(i) By eq.~\eqref{eq:alpha-def}, the functions $(t,x^k,\alpha_j)$ are local coordinates on $M$, in which $y_k=\partial S_I/\partial x^k$. We regard $S_I$ as a function on $M$, written in these coordinates. By eq.~\eqref{eq:HJ-I},
\[
dS_I=y_k\,dx^k-I\,dt+\pd{S_I}{\alpha_j}\,d\alpha_j ,
\]
so that eq.~\eqref{eq:7.7} becomes
\begin{equation}\label{eq:PC-SH}
p_i\,dq^i-H\,dt=dS_H-\pd{S_I}{\alpha_j}\,d\alpha_j .
\end{equation}
Writing $dS_H$ in the coordinates $(t,q^i,\alpha_j)$ and comparing the coefficients of $dq^i$ and $d\alpha_j$, we obtain
\[
p_i=\pd{S_H}{q^i},\qquad \pd{S_H}{\alpha_j}=\pd{S_I}{\alpha_j}.
\]
Since both $(t,q^i,p_i)$ and $(t,q^i,\alpha_j)$ are local coordinates on $M$, the first relation implies that the matrix
\[
\pd{p_i}{\alpha_j}=\frac{\partial^2S_H}{\partial q^i\,\partial\alpha_j}
\]
is invertible, that is, $S_H$ is a complete integral.

(ii) Since $dt\wedge dx^1\wedge\dots\wedge dx^n\neq0$, the matrix $\partial x^k/\partial q^i$ is invertible, so that $(t,q^i)\mapsto(t,x^k)$ is a change of coordinates. Hence $(t,q^i,\alpha_j)$ are local coordinates on $M$, because $(t,x^k,\alpha_j)$ are.
\end{proof}

\subsection{Reduction and lift of Haantjes algebras}\label{subsec:reduction}

In this subsection $G\in C^\infty(M)$ is an arbitrary function, and $(\eta,\Om_G)$ is the corresponding reference, with Reeb vector field $E_G$; no Hamiltonian is involved until Corollary~\ref{cor:two-lifts}. All the statements are local: we work on an open set $\mathcal{U}\subseteq M$ on which $\eta=dt$, such as the one of Subsection~\ref{subsec:adapted}, and we shrink it when necessary. We fix a value $t_0$ of the time function and consider the leaf
\[
N:=\mathcal{U}\cap\{t=t_0\},\qquad \omega_N:=\omega|_N ,
\]
which is a symplectic manifold of dimension $2n$. Since $\omega$ and $\Om_G$ coincide on $\ker\eta$ (Proposition~\ref{prop:deformata}(iii)), $\omega_N$ is also the restriction of $\Om_G$. The vector field $E_G$ is transverse to the leaves, and the time function increases at unit rate along its integral curves. Hence, shrinking $\mathcal{U}$ if necessary, the integral curve of $E_G$ through each point of $\mathcal{U}$ meets $N$ at exactly one point. We denote by
\[
\pi_G\colon\mathcal{U}\to N
\]
the corresponding projection, along the integral curves of $E_G$. It restricts to the identity on $N$; its differential has kernel spanned by $E_G$, and maps every fibre of $\ker\eta$ isomorphically onto a tangent space of $N$.

\begin{lemma}\label{lem:projections}
Let $G\in C^\infty(\mathcal{U})$, and let $\pi_G\colon\mathcal{U}\to N$ be the projection onto the leaf $N=\mathcal{U}\cap\{t=t_0\}$ along the integral curves of $E_G$. The following statements hold.
\medskip
\begin{itemize}
\item[(i)] $\pi_G^*\,\omega_N=\Om_G$.
\item[(ii)] A function $f\in C^\infty(\mathcal{U})$ is a first integral of $E_G$ if and only if $f=\pi_G^*(f|_N)$.
\item[(iii)] For every $f\in C^\infty(\mathcal{U})$, the vector field $X_f$ is tangent to $N$, and restricts to the Hamiltonian vector field of $f|_N$ with respect to $\omega_N$. Consequently, the Poisson bracket of $f|_N$ and $g|_N$ on $(N,\omega_N)$ is the restriction of $\{f,g\}$.
\end{itemize}
\end{lemma}

\begin{proof}
(i) The forms $\Om_G$ and $\pi_G^*\,\omega_N$ are closed and annihilated by $E_G$; by Cartan's formula, they are invariant under the flow of $E_G$, which maps leaves to leaves. They have the same restriction to $N$, because $\pi_G$ is the identity on $N$; hence they have the same restriction to every leaf. Since both are annihilated by $E_G$, which is transverse to the leaves, they coincide.

(ii) A function is a first integral of $E_G$ if and only if it is constant along the integral curves of $E_G$, that is, if and only if it is the pull-back by $\pi_G$ of its restriction to $N$.

(iii) The vector field $X_f$ belongs to $\ker\eta$, hence it is tangent to $N$, and by Proposition~\ref{prop:campi} the restriction of $i_{X_f}\omega$ to $N$ is $d(f|_N)$.
\end{proof}

Let $\boldsymbol{L}$ be an operator on $N$. Since the tangent bundle of $\mathcal{U}$ is the direct sum of $\ker\eta$ and of the line bundle spanned by $E_G$, there exists a unique operator $\K$ on $\mathcal{U}$ such that
\[
\K E_G=0,\qquad \K(\ker\eta)\subseteq\ker\eta,\qquad d\pi_G\circ\K=\boldsymbol{L}\circ d\pi_G .
\]
We call $\K$ the \emph{lift} of $\boldsymbol{L}$ along $E_G$. If $(z^a)$ are coordinates on $N$ and $Z^a:=z^a\circ\pi_G$, then $(t,Z^a)$ is a chart on $\mathcal{U}$ in which $E_G=\partial/\partial t$, and
\begin{equation}\label{eq:lift-coord}
\boldsymbol{L}=L^a_b\,\pd{}{z^a}\otimes dz^b\qquad\Longrightarrow\qquad \K=\big(L^a_b\circ\pi_G\big)\,\pd{}{Z^a}\otimes dZ^b .
\end{equation}
In particular, the lift is invariant under the flow of $E_G$, that is, $\Lie_{E_G}\K=0$. Moreover, for every $1$-form $\alpha$ on $N$,
\begin{equation}\label{eq:lift-forms}
\K^T(\pi_G^*\,\alpha)=\pi_G^*\big(\boldsymbol{L}^T\alpha\big),
\end{equation}
because $(\pi_G^*\,\alpha)(\K X)=\alpha\big(d\pi_G(\K X)\big)=\alpha\big(\boldsymbol{L}\,d\pi_G(X)\big)$ for every vector field $X$.

\begin{theorem}[Reduction and lift]\label{thm:reduction}
Let $G\in C^\infty(\mathcal{U})$, and let $N=\mathcal{U}\cap\{t=t_0\}$, with the symplectic form $\omega_N$. The following statements hold.
\medskip
\begin{itemize}
\item[(i)] Let $(N,\omega_N,\HH_N)$ be a symplectic--Haantjes manifold, where $\HH_N$ is a semisimple Abelian Haantjes algebra of rank $m$ with basis $\{\boldsymbol{L}_1,\dots,\boldsymbol{L}_m\}$, and let $\K_1,\dots,\K_m$ be the lifts of $\boldsymbol{L}_1,\dots,\boldsymbol{L}_m$ along $E_G$. Then $\K_1,\dots,\K_m$ generate a semisimple Abelian Haantjes algebra $\HH_G$ of rank $m$ on $\mathcal{U}$, and $(\mathcal{U},\eta,\Om_G,\HH_G)$ is a cosymplectic--Haantjes manifold of class $m$. The operators of $\HH_G$ annihilate $E_G$ and preserve $\ker\eta$.
\item[(ii)] Conversely, let $(\mathcal{U},\eta,\Om_G,\HH)$ be a cosymplectic--Haantjes manifold of class $m$, and assume that $\HH$ has a basis $\{\K_1,\dots,\K_m\}$ of operators which annihilate $E_G$, preserve $\ker\eta$ and are invariant under the flow of $E_G$. Then each $\K_j$ is the lift along $E_G$ of its restriction $\boldsymbol{L}_j$ to $N$, the operators $\boldsymbol{L}_1,\dots,\boldsymbol{L}_m$ generate a semisimple Abelian Haantjes algebra $\HH_N$ of rank $m$ on $N$, and $(N,\omega_N,\HH_N)$ is a symplectic--Haantjes manifold.
\item[(iii)] In both cases, let $f,g\in C^\infty(\mathcal{U})$ be first integrals of $E_G$. Then, for $i\in\{1,\dots,m\}$,
\[
\K_i^T\,df=dg\qquad\text{if and only if}\qquad \boldsymbol{L}_i^T\,d(f|_N)=d(g|_N).
\]
\end{itemize}
\end{theorem}

\begin{proof}
(i) By Theorem~\ref{thm:Hcoord}, around any point of $N$ there exist coordinates $(z^a)$ in which all the operators of $\HH_N$ are diagonal. By eq.~\eqref{eq:lift-coord}, in the chart $(t,Z^a)$ the lifts $\K_j$ are diagonal as well, with eigenvalue $0$ on $\partial/\partial t=E_G$. Hence every combination $f^j\K_j$, with $f^j\in C^\infty(\mathcal{U})$, is diagonal in this chart: it is semisimple, its Haantjes torsion vanishes (Subsection~\ref{subsec:2.1}), and any two such combinations commute. Moreover, the lift of a product is the product of the lifts: since $\boldsymbol{L}_i\boldsymbol{L}_j=c_{ij}^k\,\boldsymbol{L}_k$ for some functions $c_{ij}^k$ on $N$, we get $\K_i\K_j=(c_{ij}^k\circ\pi_G)\,\K_k$. Finally, the operators $\K_j$ are linearly independent at each point, because the operators $\boldsymbol{L}_j$ are, and $d\pi_G$ is an isomorphism on each fibre of $\ker\eta$. Thus $\K_1,\dots,\K_m$ generate a semisimple Abelian Haantjes algebra $\HH_G$ of rank $m$, whose operators annihilate $E_G$ and take values in $\ker\eta$. By Lemma~\ref{lem:projections}(i) and by the compatibility of $\boldsymbol{L}_j$ with $\omega_N$,
\begin{align*}
\Om_G(\K_jX,Y)&=\omega_N\big(\boldsymbol{L}_j\,d\pi_G(X),d\pi_G(Y)\big)\\
&=\omega_N\big(d\pi_G(X),\boldsymbol{L}_j\,d\pi_G(Y)\big)=\Om_G(X,\K_jY).
\end{align*}
Since \eqref{C1} is linear over $C^\infty(\mathcal{U})$, it holds with respect to $\Om_G$ for every operator of $\HH_G$.

(ii) Each $\K_j$ preserves $\ker\eta$, whose restriction to $N$ is the tangent bundle of $N$; hence $\K_j$ restricts to an operator $\boldsymbol{L}_j$ on $N$. In a chart $(t,Z^a)$ as above, both $\K_j$ and the lift of $\boldsymbol{L}_j$ are combinations of the tensors $\partial/\partial Z^a\otimes dZ^b$, because they annihilate $E_G=\partial/\partial t$ and preserve $\ker\eta$, and their components do not depend on $t$, because they are invariant under the flow of $E_G$. Since the two operators coincide on $N$, they coincide on $\mathcal{U}$.

The operators of $\HH$ preserve $\ker\eta$. Hence, by Proposition~\ref{prop:tau-t}, in Theorem~\ref{thm:clock} applied to $(\mathcal{U},\eta,\Om_G,\HH)$ one can choose $\tau=t$, and by Corollary~\ref{cor:clock} the operators of $\HH$ induce a symplectic--Haantjes structure on $N$. The induced operators are the combinations of $\boldsymbol{L}_1,\dots,\boldsymbol{L}_m$ with coefficients in $C^\infty(N)$. They form an algebra $\HH_N$, because $\K_i\K_j=c_{ij}^k\,\K_k$ implies $\boldsymbol{L}_i\boldsymbol{L}_j=(c_{ij}^k|_N)\,\boldsymbol{L}_k$. Its rank is $m$: a combination of the operators $\boldsymbol{L}_j$ which vanishes at a point of $N$ gives a combination of the operators $\K_j$ which vanishes at that point, both on $\ker\eta$ and on $E_G$.

(iii) By Lemma~\ref{lem:projections}(ii), $df=\pi_G^*\,d(f|_N)$ and $dg=\pi_G^*\,d(g|_N)$. Hence, by eq.~\eqref{eq:lift-forms},
\[
\K_i^T\,df-dg=\pi_G^*\big(\boldsymbol{L}_i^T\,d(f|_N)-d(g|_N)\big),
\]
and the pull-back $\pi_G^*$ is injective on $1$-forms, because the differential of $\pi_G$ is surjective.
\end{proof}

We now apply Theorem~\ref{thm:reduction} in the setting of Subsection~\ref{subsec:adapted}, where $I_1,\ldots,I_n$ are first integrals of $E_H$ in involution and $I$ is one of them. Two references are relevant. With respect to $(\eta,\Om_H)$ the Hamiltonian vanishes (Remark~\ref{rem:change-ref}), and the evolution vector field $E_H$ is the Reeb vector field. With respect to $(\eta,\Om_{H-I})$ the system is described by the Hamiltonian $I$, which is time-independent (Lemma~\ref{lem:autonomous}). In the chart $(t,x^k,y_k)$ of Subsection~\ref{subsec:adapted} we have $E_{H-I}=\partial/\partial t$, $I=I(x,y)$ and
\[
E_H=E_{H-I}+X_I=\pd{}{t}+\pd{I}{y_k}\pd{}{x^k}-\pd{I}{x^k}\pd{}{y_k},
\]
while $\pi_{H-I}$ maps the point of coordinates $(t,x,y)$ to the point of coordinates $(t_0,x,y)$. Hence $\pi_{H-I}$ maps the integral curves of $E_H$ to integral curves of the Hamiltonian vector field of $I|_N$: the autonomous Hamiltonian system $(N,\omega_N,I|_N)$ describes the dynamics in this reference. By Lemma~\ref{lem:projections}(iii), the functions $I_j|_N$ are first integrals of it, in involution, so that the theory of symplectic--Haantjes manifolds recalled in Subsection~\ref{subsec:2.3} applies.

\begin{corollary}\label{cor:two-lifts}
Let $I_1,\ldots,I_n$ be first integrals of $E_H$ in involution, let $I$ be one of them, and let $(N,\omega_N,\HH_N)$ be a symplectic--Haantjes manifold, where $\HH_N$ is a semisimple Abelian Haantjes algebra of rank $m$ with basis $\{\boldsymbol{L}_1,\dots,\boldsymbol{L}_m\}$.
\medskip
\begin{itemize}
\item[(i)] The lifts $\K_1,\dots,\K_m$ of $\boldsymbol{L}_1,\dots,\boldsymbol{L}_m$ along $E_H$ generate a Haantjes algebra $\HH_H$ such that $(\mathcal{U},\eta,\Om_H,\HH_H)$ is a cosymplectic--Haantjes manifold of class $m$. Its operators annihilate $E_H$ and preserve $\ker\eta$.
\item[(ii)] The lifts $\K_1',\dots,\K_m'$ of $\boldsymbol{L}_1,\dots,\boldsymbol{L}_m$ along $E_{H-I}$ generate a Haantjes algebra $\HH_{H-I}$ such that $(\mathcal{U},\eta,\Om_{H-I},\HH_{H-I})$ is a cosymplectic--Haantjes manifold of class $m$. Its operators annihilate $E_{H-I}$ and preserve $\ker\eta$.
\item[(iii)] For $i\in\{1,\dots,m\}$ and $j\in\{1,\dots,n\}$, the following conditions are equivalent:
\[
\boldsymbol{L}_i^T\,d(I|_N)=d(I_j|_N),\qquad \K_i^T\,dI=dI_j,\qquad (\K_i')^T\,dI=dI_j .
\]
\end{itemize}
\end{corollary}

\begin{proof}
Statements (i) and (ii) are Theorem~\ref{thm:reduction}(i) with $G=H$ and with $G=H-I$, respectively. The functions $I$ and $I_j$ are first integrals of $E_H$ by assumption, and of $E_{H-I}$ by Lemma~\ref{lem:autonomous}; hence (iii) follows from Theorem~\ref{thm:reduction}(iii), applied with $G=H$ and with $G=H-I$.
\end{proof}

Corollary~\ref{cor:two-lifts} provides a procedure to construct a cosymplectic--Haantjes structure for an integrable time-dependent Hamiltonian system, in three steps. First, one passes to the reference adapted to a first integral $I$, in which the system is autonomous. Then one constructs a symplectic--Haantjes structure on $N$ for which $I|_N$ generates a Haantjes chain; this can be done by means of the theory of \cite{TT2022AMPA} and of the general procedure of \cite[Section~4.2]{RTT2022CNS}. Finally, one lifts the Haantjes algebra along $E_H$. The resulting algebra is compatible with the deformed form $\Om_H$ in the sense of Definition~\ref{def:cH}, its operators annihilate the evolution vector field, and $I$ generates a Haantjes chain with the same potential functions, as in Corollary~\ref{cor:albert}. Lifting along $E_{H-I}$ instead, one obtains an algebra which is compatible with $\Om_{H-I}$ and gives the same chain. The two algebras coincide on $N$ but, in general, not on $\mathcal{U}$.

\subsection{Separation of variables}\label{subsec:separation}

We first recall a result of the theory of symplectic--Haantjes manifolds.

\begin{theorem}[Jacobi--Haantjes {\cite[Theorem~2]{RTT2022CNS}}]\label{thm:JH}
Let $(N,\omega_N,\HH_N)$ be a symplectic--Haantjes manifold of dimension $2n$, where $\HH_N$ is a semisimple Abelian Haantjes algebra of rank $n$, and let $h_1,\dots,h_n$ be the potential functions of a Haantjes chain generated by a function $h\in C^\infty(N)$. Then the Hamilton--Jacobi equations associated with $h_1,\dots,h_n$ are separable in every set of Darboux--Haantjes coordinates $(x^k,y_k)$ on $N$ \cite{TT2022AMPA}, that is, of Darboux coordinates in which all the operators of $\HH_N$ are diagonal.
\end{theorem}

Combined with Propositions~\ref{prop:HJ-transfer} and~\ref{prop:HJ-complete}, it gives the result announced at the beginning of the section. In the setting of Subsections~\ref{subsec:adapted} and~\ref{subsec:reduction}, we label the first integrals so that $I=I_1$.

\begin{corollary}\label{cor:separation}
Let $(N,\omega_N,\HH_N)$ be as in Theorem~\ref{thm:JH}, and assume that $I|_N$ generates a Haantjes chain with potential functions $I_1|_N,\dots,I_n|_N$. Let $(x^k,y_k)$ be Darboux--Haantjes coordinates on $N$, pulled back to $\mathcal{U}$ by $\pi_{H-I}$, and let $W=\sum_kW_k(x^k;\alpha_1,\dots,\alpha_n)$ be the corresponding separated complete integral of the equations $I_j(x,\partial W/\partial x)=\alpha_j$, $j=1,\dots,n$. Then $(t,x^k,y_k)$ are DH coordinates, with adapted clock $t$, for the cosymplectic--Haantjes manifold $(\mathcal{U},\eta,\Om_{H-I},\HH_{H-I})$ of Corollary~\ref{cor:two-lifts}(ii). Moreover, wherever $(t,q^i,I_j)$ are local coordinates, the function
\[
S_H=\sum_{k=1}^{n}W_k(x^k;\alpha_1,\dots,\alpha_n)-\alpha_1\,t+\chi ,
\]
with $\chi$ as in Proposition~\ref{prop:PC-relation}, is a complete integral of the Hamilton--Jacobi equation~\eqref{eq:HJ-H} for $H$.
\end{corollary}

\begin{proof}
By Lemma~\ref{lem:projections}(i), $\Om_{H-I}=dx^k\wedge dy_k$, and by eq.~\eqref{eq:lift-coord} the operators of $\HH_{H-I}$ are diagonal in the chart $(t,x^k,y_k)$; this gives the first claim. By Lemmas~\ref{lem:autonomous} and~\ref{lem:projections}(ii), $I_j=I_j(x,y)$. Hence $S_I:=W-\alpha_1\,t$ is a complete integral of eq.~\eqref{eq:HJ-I}, and the functions $\alpha_j$ defined by eq.~\eqref{eq:alpha-def} are the first integrals $I_j$. The second claim now follows from Propositions~\ref{prop:HJ-transfer} and~\ref{prop:HJ-complete}(i), since $S_H=S_I+\chi$.
\end{proof}

\begin{remark}\label{rem:separation}
Two comments on Corollary~\ref{cor:separation} are in order.
\begin{itemize}
\item[(a)] The construction requires the chart $(t,x^k,y_k)$ and the function $\chi$. Since $E_{H-I}=\partial/\partial t$ in this chart, $x^k$ and $y_k$ are $2n$ independent first integrals of $E_{H-I}$: determining them amounts to integrating the time-dependent Hamiltonian system $(M,\eta,\omega,H-I)$; then $\chi$ is obtained from eq.~\eqref{eq:7.7} by a quadrature.
\item[(b)] The separated variables are the functions $x^k$, which in general depend on $t$, on the $q^i$ and on the $p_i$. Hence Corollary~\ref{cor:separation} does not state that eq.~\eqref{eq:HJ-H} is separable in the coordinates $q^i$: the equation which separates is eq.~\eqref{eq:HJ-I}, to which eq.~\eqref{eq:HJ-H} is mapped by the canonical transformation of Proposition~\ref{prop:PC-relation}.
\end{itemize}
\end{remark}

The next result extends Corollary~\ref{cor:separation} to a wider class of references, defined by a function $\Phi$ of the time and of the first integrals. For $\Phi=I_1$ one recovers the reference of Subsection~\ref{subsec:adapted} and the second claim of the corollary.

\begin{proposition}\label{prop:general-reference}
Let $I_1,\dots,I_n$ be first integrals of $E_H$ in involution, with $dI_1\wedge\dots\wedge dI_n\neq0$, and let
\[
\Phi:=\phi(t,I_1,\dots,I_n),
\]
where $\phi$ is a smooth function of $n+1$ variables and $t$ is a local function such that $dt=\eta$.
\medskip
\begin{itemize}
\item[(i)] With respect to the reference $(\eta,\Om_{H-\Phi})$ the functions $I_1,\dots,I_n$ are time-independent, and the system has Hamiltonian $\Phi$.
\item[(ii)] Let $(t,x^k,y_k)$ be a Darboux chart for $(\eta,\Om_{H-\Phi})$ and $(t,q^i,p_i)$ a Darboux chart for $(\eta,\omega)$, defined on the same contractible open set. Then $I_j=I_j(x,y)$, and there exists a function $\chi$ such that
\begin{equation}\label{eq:PC-general}
p_i\,dq^i-H\,dt=y_k\,dx^k-\Phi\,dt+d\chi .
\end{equation}
\item[(iii)] Let $W(x^1,\dots,x^n;\alpha_1,\dots,\alpha_n)$ be a complete integral of the $n$ equations $I_j(x,\partial W/\partial x)=\alpha_j$. Then, wherever $(t,q^i,I_j)$ are local coordinates, the function
\[
S_H=W(x;\alpha)-\int_{t_0}^{t}\phi(s,\alpha_1,\dots,\alpha_n)\,ds+\chi
\]
is a complete integral of the Hamilton--Jacobi equation~\eqref{eq:HJ-H} for $H$.
\end{itemize}
\end{proposition}

\begin{proof}
(i) Since $X_t=0$, we have $X_\Phi=(\partial\phi/\partial I_k)\,X_{I_k}$. Hence, by eq.~\eqref{eq:7.3},
\[
E_{H-\Phi}(I_j)=E_H(I_j)-X_\Phi(I_j)=-\pd{\phi}{I_k}\,\{I_j,I_k\}=0 .
\]
The second statement follows from Remark~\ref{rem:change-ref}.

(ii) In the chart $(t,x,y)$ we have $E_{H-\Phi}=\partial/\partial t$, so that $I_j=I_j(x,y)$ by (i). Since $\Om_H=\Om_{H-\Phi}+d\Phi\wedge\eta$ by eq.~\eqref{eq:7.4}, eq.~\eqref{eq:PC-general} follows as in the proof of Proposition~\ref{prop:PC-relation}.

(iii) The equations $y_k=\partial W/\partial x^k$ define $n$ functions $\alpha_j$ on $M$, which coincide with the first integrals $I_j$, and $(t,x^k,\alpha_j)$ are local coordinates. In these coordinates the function $S_\Phi:=W-\int_{t_0}^{t}\phi(s,\alpha)\,ds$ satisfies
\[
dS_\Phi=y_k\,dx^k-\Phi\,dt+\pd{S_\Phi}{\alpha_j}\,d\alpha_j ,
\]
so that eq.~\eqref{eq:PC-general} becomes $p_i\,dq^i-H\,dt=dS_H-(\partial S_\Phi/\partial\alpha_j)\,d\alpha_j$. Writing $dS_H$ in the coordinates $(t,q^i,\alpha_j)$, we obtain $p_i=\partial S_H/\partial q^i$ and $\partial S_H/\partial t=-H$, that is, eq.~\eqref{eq:HJ-H}. As in the proof of Proposition~\ref{prop:HJ-complete}(i), $S_H$ is complete because the matrix $\partial p_i/\partial\alpha_j$ is invertible.
\end{proof}

\section{Lift and descent in the reference adapted to a first integral}\label{sec:lift-descent}

By Corollary~\ref{cor:two-lifts}, a symplectic--Haantjes structure on the reduced phase space $N$ has two lifts: the one along $E_H$, compatible with $\Om_H$, and the one along $E_{H-I}$, compatible with $\Om_{H-I}$. In this section we show that the second one gives rise to a closed scheme of lift and descent, which relates the time-dependent system to an autonomous one. Let $I_1,\dots,I_n$ be independent first integrals of $E_H$ in involution, and let $I=I_1$. The scheme consists of three steps.
\begin{itemize}
\item[(a)] \emph{Reduction.} In the reference $(\eta,\Om_{H-I_1})$ adapted to $I_1$, the projection along $E_{H-I_1}$ maps the system to the autonomous Hamiltonian system $(N,\omega_N,I_1|_N)$, with the first integrals $I_i|_N$ in involution (Subsection~\ref{subsec:reduction}).
\item[(b)] \emph{Lift.} A symplectic--Haantjes structure on $N$, for which the reduced Hamiltonian $I_1|_N$ generates a Haantjes chain with potential functions $I_i|_N$, is lifted along $E_{H-I_1}$. The lifted operators are compatible with the Poisson bivector of $(\eta,\omega)$ and satisfy $\K_i^T\,dI_1=dI_i$, $\K_iE_H=X_{I_i}$ (Corollary~\ref{cor:two-lifts} and Proposition~\ref{prop:lift-original}).
\item[(c)] \emph{Descent.} Conversely, a Haantjes algebra on $M$ with these properties is the lift of a structure of this kind on $N$ (Theorem~\ref{thm:descent}).
\end{itemize}
The scheme is closed: lift and descent are inverse to each other, and the descent requires no further assumption. Indeed, the conditions in (b) involve only the reference structure $(\eta,\omega)$ and the evolution vector field. They imply that the functions $I_i$ are first integrals in involution and that the algebra is compatible with $\Om_{H-I_1}$. Moreover, they imply that its operators are invariant under the flow of $E_{H-I_1}$, as required in Theorem~\ref{thm:reduction}(ii) (Lemma~\ref{lem:auto-inv}). Finally, the structures in (b) always exist locally (Proposition~\ref{prop:local-existence}).

Let $P$ be the Poisson bivector of $(\eta,\omega)$, as in Remark~\ref{rem:PH}. An operator $\K$ is said to be \emph{compatible with $P$} if $\K P=P\K^T$. Since $P\,df=X_f$ for every function $f$, and the Hamiltonian vector fields span $\ker\eta$, this means that $\K$ preserves $\ker\eta$ and that
\begin{equation}\label{eq:PH}
\omega(\K X,Y)=\omega(X,\K Y)\qquad\text{for all }X,Y\in\ker\eta .
\end{equation}

\begin{proposition}[Lift]\label{prop:lift-original}
In the setting of Corollary~\ref{cor:two-lifts}, let $\HH_{H-I}$ be the Haantjes algebra generated by the lifts $\K_1',\dots,\K_m'$ of $\boldsymbol{L}_1,\dots,\boldsymbol{L}_m$ along $E_{H-I}$.
\medskip
\begin{itemize}
\item[(i)] If $\boldsymbol{L}_i^T\,d(I|_N)=d(I_j|_N)$, then $\K_i'E_H=X_{I_j}$.
\item[(ii)] Each $\K\in\HH_{H-I}$ is compatible with $P$.
\end{itemize}
\end{proposition}

\begin{proof}
(i) By Corollary~\ref{cor:two-lifts}(iii), $(\K_i')^T\,dI=dI_j$. The operator $\K_i'$ is compatible with $\Om_{H-I}$, and $I$ is a first integral of $E_{H-I}$ (Lemma~\ref{lem:autonomous}). Hence Corollary~\ref{cor:albert}(ii), applied to the Hamiltonian $H-I$, gives
\[
X_{I_j}=\K_i'X_I-\eta(\K_i'X_I)\,E_{H-I}=\K_i'X_I ,
\]
because $\K_i'$ preserves $\ker\eta$. Since $E_H=E_{H-I}+X_I$ by eq.~\eqref{eq:7.3}, and $\K_i'E_{H-I}=0$, we obtain $\K_i'E_H=\K_i'X_I=X_{I_j}$.

(ii) The operator $\K$ preserves $\ker\eta$ and is compatible with $\Om_{H-I}$, which coincides with $\omega$ on $\ker\eta$ (Proposition~\ref{prop:deformata}(iii)); hence it satisfies eq.~\eqref{eq:PH}.
\end{proof}

We now turn to the converse. We first observe that, for chains of maximal length, the invariance under the flow required in Theorem~\ref{thm:reduction}(ii) is not an independent assumption.

\begin{lemma}\label{lem:auto-inv}
Let $G\in C^\infty(M)$, and let $(\mathcal{U},\eta,\Om_G,\HH)$ be a cosymplectic--Haantjes manifold whose operators preserve $\ker\eta$. Let $\K_1,\dots,\K_n\in\HH$ be operators which annihilate $E_G$, and let $f,f_1,\dots,f_n\in C^\infty(\mathcal{U})$ be such that
\[
E_G(f)=0,\qquad \K_i^T\,df=df_i,\quad i=1,\dots,n,\qquad df_1\wedge\dots\wedge df_n\neq0 .
\]
Then $\K_1,\dots,\K_n$ are invariant under the flow of $E_G$.
\end{lemma}

\begin{proof}
By Proposition~\ref{prop:tau-t}, applied to $(\mathcal{U},\eta,\Om_G,\HH)$, around any point there exist Darboux coordinates $(t,q^k,p_k)$ for $(\eta,\Om_G)$ in which the operators of $\HH$ are diagonal. In this chart $E_G=\partial/\partial t$ and $f=f(q,p)$. Since $\K_iE_G=0$,
\[
\K_i=\sum_{k=1}^{n}\lambda_k^{(i)}\Big(\pd{}{q^k}\otimes dq^k+\pd{}{p_k}\otimes dp_k\Big),\qquad
df_i=\sum_{k=1}^{n}\lambda_k^{(i)}\,\theta_k ,
\]
where $\theta_k:=(\partial f/\partial q^k)\,dq^k+(\partial f/\partial p_k)\,dp_k$, with no sum over $k$; in particular, the functions $f_i$ do not depend on $t$. The $1$-forms $df_1,\dots,df_n$ are linearly independent at each point and are combinations of $\theta_1,\dots,\theta_n$; hence no $\theta_k$ vanishes. Comparing the coefficients, we get
\[
\lambda_k^{(i)}\,\pd{f}{q^k}=\pd{f_i}{q^k},\qquad \lambda_k^{(i)}\,\pd{f}{p_k}=\pd{f_i}{p_k}\qquad(\text{no sum over }k),
\]
where at each point one of the two derivatives of $f$ does not vanish. Therefore the eigenvalues $\lambda_k^{(i)}$ do not depend on $t$, that is, $\Lie_{E_G}\K_i=0$.
\end{proof}

Lemma~\ref{lem:auto-inv} applies to both references of Corollary~\ref{cor:two-lifts}.

\begin{theorem}[Descent]\label{thm:descent}
Let $(M,\eta,\omega,H)$ be a time-dependent Hamiltonian system, and let $\HH$ be a semisimple Abelian Haantjes algebra of rank $n$ on $M$, whose operators are compatible with $P$. Assume that $\HH$ has a basis $\{\K_1,\dots,\K_n\}$ such that
\begin{equation}\label{eq:descent-hyp}
\K_i^T\,dI_1=dI_i,\qquad \K_iE_H=X_{I_i},\qquad i=1,\dots,n,
\end{equation}
for some functions $I_1,\dots,I_n$ with $dI_1\wedge\dots\wedge dI_n\neq0$. Then:
\medskip
\begin{itemize}
\item[(i)] $I_1,\dots,I_n$ are first integrals of $E_H$, pairwise in involution;
\item[(ii)] $(M,\eta,\Om_{H-I_1},\HH)$ is a cosymplectic--Haantjes manifold of class $n$, whose operators annihilate $E_{H-I_1}$ and preserve $\ker\eta$;
\item[(iii)] the operators $\K_i$ are invariant under the flow of $E_{H-I_1}$. Hence, on an open set $\mathcal{U}$ as in Subsection~\ref{subsec:reduction}, they are the lifts along $E_{H-I_1}$ of the operators $\boldsymbol{L}_i$ of a symplectic--Haantjes structure of class $n$ on $N$, for which $\boldsymbol{L}_i^T\,d(I_1|_N)=d(I_i|_N)$.
\end{itemize}
\end{theorem}

\begin{proof}
(i) The operators $\K_i$ preserve $\ker\eta$ and map $E_H$ to $X_{I_i}\in\ker\eta$; hence $\eta(\K_iX)=0$ for all $X$. For $Y\in\ker\eta$, eq.~\eqref{eq:PH} and Proposition~\ref{prop:campi} give
\[
\omega(\K_iX_{I_1},Y)=\omega(X_{I_1},\K_iY)=dI_1(\K_iY)=dI_i(Y)=\omega(X_{I_i},Y).
\]
Since $\K_iX_{I_1}$ and $X_{I_i}$ belong to $\ker\eta$, on which $\omega$ is non-degenerate, we obtain $\K_iX_{I_1}=X_{I_i}$. The operators $\K_i\K_j$ satisfy eq.~\eqref{eq:PH}, because $\K_i$ and $\K_j$ commute; hence, as in the proof of Theorem~\ref{thm:inv}(iii),
\[
\{I_i,I_j\}=\omega(\K_iX_{I_1},\K_jX_{I_1})=\omega(X_{I_1},\K_i\K_jX_{I_1})=0 .
\]
Finally, $E_H(I_i)=dI_1(\K_iE_H)=dI_1(X_{I_i})=\{I_1,I_i\}=0$.

(ii) By (i) and by eq.~\eqref{eq:7.3}, $\K_iE_{H-I_1}=\K_iE_H-\K_iX_{I_1}=0$. Hence every $\K\in\HH$ annihilates $E_{H-I_1}$ and takes values in $\ker\eta$. Let $X=X_0+\eta(X)\,E_{H-I_1}$ and $Y=Y_0+\eta(Y)\,E_{H-I_1}$, with $X_0,Y_0\in\ker\eta$. Since $E_{H-I_1}$ spans the kernel of $\Om_{H-I_1}$, which coincides with $\omega$ on $\ker\eta$ (Proposition~\ref{prop:deformata}(iii)), eq.~\eqref{eq:PH} gives
\[
\Om_{H-I_1}(\K X,Y)=\omega(\K X_0,Y_0)=\omega(X_0,\K Y_0)=\Om_{H-I_1}(X,\K Y).
\]

(iii) By (i), $I_1$ is a first integral of $E_{H-I_1}=E_H-X_{I_1}$. Hence, by (ii), Lemma~\ref{lem:auto-inv} applies with $G=H-I_1$, $f=I_1$ and $f_i=I_i$. The remaining claims follow from Theorem~\ref{thm:reduction}(ii) and (iii), because the functions $I_i$ are first integrals of $E_{H-I_1}$ (Lemma~\ref{lem:autonomous}).
\end{proof}

Note that, since $\K_1^T\,dI_1=dI_1$, the proof of Lemma~\ref{lem:auto-inv} gives $\lambda_k^{(1)}=1$ for all $k$, that is, $\K_1=\Id-E_{H-I_1}\otimes\eta$: the first operator of the basis is the lift of the identity.

\begin{remark}\label{rem:descent-general}
The scheme extends to the references of Proposition~\ref{prop:general-reference}. Let $\Phi=\phi(t,I_1,\dots,I_n)$, and replace the second condition in eq.~\eqref{eq:descent-hyp} by
\[
\K_iE_H=\K_iX_\Phi,\qquad i=1,\dots,n .
\]
Then the statements of Theorem~\ref{thm:descent} hold with $\Om_{H-\Phi}$ and $E_{H-\Phi}$ in place of $\Om_{H-I_1}$ and $E_{H-I_1}$. The proof is the same: in (i) one has $E_H(I_i)=dI_1(\K_iX_\Phi)=X_\Phi(I_i)=0$, because the functions $I_j$ are in involution, and in (ii) $\K_iE_{H-\Phi}=\K_iE_H-\K_iX_\Phi=0$. Conversely, the lifts along $E_{H-\Phi}$ of the operators of a symplectic--Haantjes structure on $N$ are compatible with $P$ and satisfy this condition, because they annihilate $E_{H-\Phi}=E_H-X_\Phi$. For $\Phi=f(t)\,I_1$ the condition reads $\K_iE_H=f\,X_{I_i}$, and for $f=1$ it is the one of eq.~\eqref{eq:descent-hyp}.
\end{remark}

Such structures on $N$ always exist locally, and hence so do the Haantjes algebras of Theorem~\ref{thm:descent}.

\begin{proposition}\label{prop:local-existence}
Let $I_1,\dots,I_n$ be first integrals of $E_H$ in involution, with $dI_1\wedge\dots\wedge dI_n\neq0$. Around any point of $N$ there exists a semisimple Abelian Haantjes algebra $\HH_N$ of rank $n$, compatible with $\omega_N$, with a basis $\{\boldsymbol{L}_1,\dots,\boldsymbol{L}_n\}$ such that
\[
\boldsymbol{L}_1=\Id,\qquad \boldsymbol{L}_i^T\,d(I_1|_N)=d(I_i|_N),\quad i=1,\dots,n .
\]
\end{proposition}

\begin{proof}
Let $h_i:=I_i|_N$. By Lemma~\ref{lem:projections}(iii), these functions are in involution on $(N,\omega_N)$. Their differentials are linearly independent, because the $1$-forms $dI_i$ annihilate $E_H$, which is transverse to $N$. By the Carath\'eodory--Jacobi--Lie theorem \cite[Theorem~13.4.1]{LM}, around any point of $N$ there exist functions $g^1,\dots,g^n$ such that $\omega_N=dg^i\wedge dh_i$. Let
\begin{gather*}
\theta^1:=g^1,\qquad J_1:=h_1-h_2-\dots-h_n,\\
\theta^a:=g^1+g^a,\qquad J_a:=h_a\qquad(a=2,\dots,n).
\end{gather*}
Then $\omega_N=d\theta^k\wedge dJ_k$ and $h_1=J_1+\dots+J_n$. Let $\boldsymbol{L}_1:=\Id$ and
\[
\boldsymbol{L}_a:=\pd{}{\theta^a}\otimes d\theta^a+\pd{}{J_a}\otimes dJ_a\qquad(\text{no sum over }a),\qquad a=2,\dots,n.
\]
The combinations of these operators are diagonal in the chart $(\theta^k,J_k)$, with the same eigenvalue on $\partial/\partial\theta^k$ and $\partial/\partial J_k$. Hence they form a semisimple Abelian Haantjes algebra of rank $n$, compatible with $\omega_N$. Moreover $\boldsymbol{L}_a^T\,dh_1=dJ_a=dh_a$ for $a\geq2$.
\end{proof}

Finally, let the system be autonomous, $R(H)=0$, and let $I_1=H$. Then $\Om_{H-I_1}=\omega$ and $E_{H-I_1}=R$: the lifted structure is compatible with $\omega$, its operators annihilate $R$, and eq.~\eqref{eq:descent-hyp} reads $\K_i^T\,dH=dI_i$, $\K_iX_H=X_{I_i}$. On the product $\R\times N$ of Example~\ref{ex:products} these are the operators of a symplectic--Haantjes structure on $N$, extended trivially along $R$.

\section{A time-dependent Smorodinsky--Winternitz oscillator}\label{sec:SW}

In this section we apply the theory to a system whose Haantjes algebras are obtained from the chain equations, and are used to separate the Hamilton--Jacobi equation. We proceed in four steps. First, we determine a reference in which the first integrals are time-independent. Second, we solve the chain equations on the reduced phase space. Third, we lift the resulting Haantjes algebras. Finally, we separate the Hamilton--Jacobi equation by means of Proposition~\ref{prop:general-reference}.

\subsection{The system and its Ermakov reference}\label{subsec:SW-reference}

\begin{definition}\label{def:SW-oscillator}
Let $Q:=\{(q^1,q^2)\in\R^2:q^1>0,\ q^2>0\}$ and $M=\R\times T^*Q$, with coordinates $(t,q^i,p_i)$ and the cosymplectic structure $\eta=dt$, $\omega=dq^i\wedge dp_i$. The \emph{time-dependent Smorodinsky--Winternitz oscillator} is the Hamiltonian system $(M,\eta,\omega,H)$ with Hamiltonian
\begin{equation}\label{eq:SW-H}
H=\frac12\big(p_1^2+p_2^2\big)+\frac12\,\mu(t)^2\big((q^1)^2+(q^2)^2\big)+\frac{k_1}{(q^1)^2}+\frac{k_2}{(q^2)^2},
\end{equation}
where $\mu(t)$ is a smooth function and $k_1,k_2\geq0$ are constants.
\end{definition}

For $k_1=k_2=0$ it is the planar oscillator with a time-dependent frequency; for a constant $\mu$ it is the Smorodinsky--Winternitz system \cite{FMSUW1965,WSUF1967}, whose symplectic--Haantjes structures have been determined in \cite[Section~8.1]{RTT2022CNS}. The $n$-dimensional version of the system~\eqref{eq:SW-H} has been studied in \cite{BCHLS2013} as a Lie--Hamilton system.

We look for a reference related to $(\eta,\omega)$ by a time-dependent dilation. Let $\rho(t)$ be a positive function, and let
\begin{equation}\label{eq:SW-uv}
u^i:=\frac{q^i}{\rho},\qquad v_i:=\rho\,p_i-\dot\rho\,q^i .
\end{equation}
At each fixed time the map $(q^i,p_i)\mapsto(u^i,v_i)$ is canonical, and
\begin{gather*}
E_H(u^i)=\frac{v_i}{\rho^2},\qquad E_H(v_i)=-\frac{1}{\rho^2}\Big(c\,u^i-\frac{2k_i}{(u^i)^3}\Big)\qquad(\text{no sum over }i),\\
c:=\rho^3\big(\ddot\rho+\mu^2\rho\big).
\end{gather*}
Hence, up to the factor $\rho^{-2}$, in the variables $(u,v)$ the equations of motion are those of a Hamiltonian which is autonomous if and only if $c$ is constant. We take $c=1$, that is, we assume that $\rho$ is a solution of the Ermakov equation \cite{Ermakov}
\begin{equation}\label{eq:SW-ermakov}
\ddot\rho+\mu(t)^2\rho=\frac{1}{\rho^3},
\end{equation}
and we set
\begin{equation}\label{eq:SW-h}
\begin{gathered}
h:=\frac12\big(v_1^2+v_2^2\big)+\frac12\big((u^1)^2+(u^2)^2\big)+\frac{k_1}{(u^1)^2}+\frac{k_2}{(u^2)^2},\\
\Phi:=\frac{h}{\rho^2},\qquad \sigma(t):=\int_0^t\frac{ds}{\rho(s)^2}.
\end{gathered}
\end{equation}

\begin{proposition}\label{prop:SW-reference}
Let $\rho$ be a positive solution of the Ermakov equation~\eqref{eq:SW-ermakov}, and let $u^i$, $v_i$, $h$ and $\Phi$ be the functions defined by eqs.~\eqref{eq:SW-uv} and~\eqref{eq:SW-h}. The following statements hold.
\medskip
\begin{itemize}
\item[(i)] $(t,u^i,v_i)$ is a global Darboux chart for the reference $(\eta,\Om_{H-\Phi})$:
\[
E_{H-\Phi}=\pd{}{t},\qquad \Om_{H-\Phi}=du^1\wedge dv_1+du^2\wedge dv_2 .
\]
\item[(ii)] In this chart, $E_H=\partial/\partial t+\rho^{-2}X_h$. Hence a function $f=f(u,v)$ is a first integral of $E_H$ if and only if $\{f,h\}=0$.
\item[(iii)] $p_i\,dq^i-H\,dt=v_i\,du^i-\Phi\,dt+d\chi$, with $\chi=\dfrac{\dot\rho}{2\rho}\big((q^1)^2+(q^2)^2\big)$.
\end{itemize}
\end{proposition}

\begin{proof}
(ii) With $c=1$, the above expressions of $E_H(u^i)$ and $E_H(v_i)$ are the components of $\rho^{-2}X_h$ in the canonical coordinates $(u,v)$; hence $E_H(f)=\rho^{-2}\{f,h\}$ for $f=f(u,v)$.

(i) Since $\rho$ depends on $t$ only, $X_\Phi=\rho^{-2}X_h$, and by eq.~\eqref{eq:7.3} and (ii) we get $E_{H-\Phi}=E_H-X_\Phi=\partial/\partial t$. The forms $\Om_{H-\Phi}$ and $du^i\wedge dv_i$ are annihilated by $E_{H-\Phi}$, which is transverse to the leaves $t=\mathrm{const}$, and both restrict to $dq^i\wedge dp_i$ on the leaves; hence they coincide. By Remark~\ref{rem:change-ref}, with respect to this reference the system has Hamiltonian $\Phi$.

(iii) By eq.~\eqref{eq:SW-uv},
\[
v_i\,du^i+d\chi=p_i\,dq^i+\Big(-\frac{\dot\rho}{\rho}\,p_iq^i+\frac{\dot\rho^2+\rho\,\ddot\rho}{2\rho^2}\,|q|^2\Big)\,dt,\qquad |q|^2:=(q^1)^2+(q^2)^2,
\]
and the claim follows from eqs.~\eqref{eq:SW-ermakov} and~\eqref{eq:SW-h}.
\end{proof}

We take $N:=\{t=0\}$ as the reduced phase space, with the restrictions of $u^i$ and $v_i$ as coordinates, so that $\omega_N=du^i\wedge dv_i$. The projection $\pi_{H-\Phi}$ of Subsection~\ref{subsec:reduction} maps the point of coordinates $(t,u,v)$ to the point of $N$ with the same $(u,v)$. By Proposition~\ref{prop:SW-reference}(ii), it maps the integral curves of $E_H$ onto those of the Hamiltonian vector field of $h$, parametrized by the \emph{Ermakov phase} $\sigma$. We call \emph{reduced Smorodinsky--Winternitz system} the autonomous Hamiltonian system
\begin{equation}\label{eq:SW-reduced}
(N,\omega_N,h),\qquad \omega_N=du^i\wedge dv_i,\qquad h=\frac12\,|v|^2+\frac12\,|u|^2+\frac{k_1}{(u^1)^2}+\frac{k_2}{(u^2)^2};
\end{equation}
it is the Smorodinsky--Winternitz system of unit frequency.

\subsection{The chain equations on the reduced phase space}\label{subsec:SW-chains}

Following the procedure of \cite[Section~4.2]{RTT2022CNS}, we look for the operators $\boldsymbol{L}$ on $N$, compatible with $\omega_N$, such that $d(\boldsymbol{L}^T\,dh)=0$. We restrict ourselves to the operators which are projectable onto the configuration space \cite[Section~7]{RTT2022CNS}, that is, which map vertical vector fields to vertical vector fields and induce a tensor field $A=A^i_j(u)\,\partial/\partial u^i\otimes du^j$ on $Q$. Let
\begin{gather*}
F_i:=\frac12\,v_i^2+\frac12\,(u^i)^2+\frac{k_i}{(u^i)^2}\qquad(\text{no sum over }i),\qquad p_\theta:=u^1v_2-u^2v_1,\\
J:=\frac12\,p_\theta^2+\Big(\frac{k_1}{(u^1)^2}+\frac{k_2}{(u^2)^2}\Big)\big((u^1)^2+(u^2)^2\big),
\end{gather*}
so that $h=F_1+F_2$.

\begin{proposition}\label{prop:SW-chains}
For the reduced Smorodinsky--Winternitz system~\eqref{eq:SW-reduced} the following statements hold.
\medskip
\begin{itemize}
\item[(i)] For $(k_1,k_2)\neq(0,0)$, the projectable operators $\boldsymbol{L}$ on $N$ which are compatible with $\omega_N$ and satisfy $d(\boldsymbol{L}^T\,dh)=0$ are the combinations, with constant coefficients, of the operators
\begin{align*}
\boldsymbol{L}_i&:=\pd{}{u^i}\otimes du^i+\pd{}{v_i}\otimes dv_i\qquad(\text{no sum over }i),\qquad i=1,2,\\
\boldsymbol{L}_3&:=X_{p_\theta}\otimes\big(u^1\,du^2-u^2\,du^1\big)+\Big(u^1\,\pd{}{v_2}-u^2\,\pd{}{v_1}\Big)\otimes dp_\theta ,
\end{align*}
where $X_{p_\theta}=u^1\,\partial/\partial u^2-u^2\,\partial/\partial u^1+v_1\,\partial/\partial v_2-v_2\,\partial/\partial v_1$. Moreover
\[
\boldsymbol{L}_i^T\,dh=dF_i,\quad i=1,2,\qquad \boldsymbol{L}_3^T\,dh=dJ .
\]
\item[(ii)] The operators $\boldsymbol{L}_1$ and $\boldsymbol{L}_2$ generate a semisimple Abelian Haantjes algebra $\HH_N$ of rank $2$, compatible with $\omega_N$, with Darboux--Haantjes coordinates $(u^i,v_i)$.
\item[(iii)] Let $(r,\theta)$ be the polar coordinates defined by $u^1=r\cos\theta$, $u^2=r\sin\theta$, and let $p_r:=(u^1v_1+u^2v_2)/r$. Then $\omega_N=dr\wedge dp_r+d\theta\wedge dp_\theta$ and
\[
\boldsymbol{L}_3=r^2\Big(\pd{}{\theta}\otimes d\theta+\pd{}{p_\theta}\otimes dp_\theta\Big).
\]
Hence the identity $\boldsymbol{L}_1+\boldsymbol{L}_2$ and $\boldsymbol{L}_3$ generate a semisimple Abelian Haantjes algebra $\HH'_N$ of rank $2$, compatible with $\omega_N$, with Darboux--Haantjes coordinates $(r,\theta,p_r,p_\theta)$: the eigenvalues of $\boldsymbol{L}_3$ are $0$ and $r^2$.
\end{itemize}
\addvspace{\medskipamount}
In both cases the Hamiltonian $h$ of the system~\eqref{eq:SW-reduced} generates a Haantjes chain: its potential functions are $F_1,F_2$ for $\HH_N$, and $h,J$ for $\HH'_N$.
\end{proposition}

\begin{proof}
(i) Let $V(u)$ be the potential of $h$. An operator of the class under consideration is compatible with $\omega_N$ if and only if
\[
\boldsymbol{L}=A^i_j\Big(\pd{}{u^i}\otimes du^j+\pd{}{v_j}\otimes dv_i\Big)+C_{ij}\,\pd{}{v_i}\otimes du^j,\qquad C_{ij}=-C_{ji},
\]
and then $\boldsymbol{L}^T\,dh=\big(A^i_j\,\partial_iV+C_{ij}v_i\big)\,du^j+A^j_i\,v_i\,dv_j$. This $1$-form is the differential of a function if and only if $A$ is symmetric, $C_{ij}v_i=\tfrac12\,\partial_jA^{ik}v_iv_k$ and the $1$-form $A^i_j\,\partial_iV\,du^j$ is closed. Since $C$ is skew-symmetric, the second condition requires $\partial_jA^{ik}v_iv_jv_k=0$, that is, $A$ is a Killing tensor of the Euclidean plane, and it determines $C$ in terms of $A$. The Killing tensors of the plane are the combinations with constant coefficients of the symmetric products of the vector fields $\partial/\partial u^1$, $\partial/\partial u^2$ and $u^1\,\partial/\partial u^2-u^2\,\partial/\partial u^1$. A direct computation shows that, for $(k_1,k_2)\neq(0,0)$, the third condition selects the combinations of
\[
\pd{}{u^1}\otimes du^1,\qquad \pd{}{u^2}\otimes du^2,\qquad \big(|u|^2\,\delta^i_j-u^iu^j\big)\,\pd{}{u^i}\otimes du^j ,
\]
which correspond to $\boldsymbol{L}_1$, $\boldsymbol{L}_2$ and $\boldsymbol{L}_3$. The relations $\boldsymbol{L}_i^T\,dh=dF_i$ hold because $F_i$ depends on $u^i$ and $v_i$ only; for $\boldsymbol{L}_3$ see (iii).

(ii) Every combination of $\boldsymbol{L}_1$ and $\boldsymbol{L}_2$ is diagonal in the chart $(u^i,v_i)$, with the same eigenvalue on $\partial/\partial u^i$ and $\partial/\partial v_i$, and $\boldsymbol{L}_i\boldsymbol{L}_j=\delta_{ij}\boldsymbol{L}_j$.

(iii) The first claim is the canonical lift of the change to polar coordinates. Since $X_{p_\theta}=\partial/\partial\theta$, $u^1\,du^2-u^2\,du^1=r^2\,d\theta$ and $u^1\,\partial/\partial v_2-u^2\,\partial/\partial v_1=r^2\,\partial/\partial p_\theta$, the two expressions of $\boldsymbol{L}_3$ coincide. Hence every combination of the identity and of $\boldsymbol{L}_3$ is diagonal in the Darboux chart $(r,\theta,p_r,p_\theta)$, with the same eigenvalue on the two vector fields of each canonical pair, and $\boldsymbol{L}_3^2=r^2\boldsymbol{L}_3$. Finally, in this chart
\[
h=\frac12\,p_r^2+\frac12\,r^2+\frac{J}{r^2},\qquad J=\frac12\,p_\theta^2+\frac{k_1}{\cos^2\theta}+\frac{k_2}{\sin^2\theta},
\]
so that $\boldsymbol{L}_3^T\,dh=dJ$.
\end{proof}

\begin{remark}\label{rem:SW-chains}
Up to a constant factor, $\boldsymbol{L}_2$ and $\boldsymbol{L}_3$ are the operators of the two symplectic--Haantjes structures of \cite[Section~8.1]{RTT2022CNS}, the second one in the polar case. The algebras $\HH_N$ and $\HH'_N$ have the same identity, but their operators do not commute with each other: the system is multiseparable. The operator $\boldsymbol{L}_3$ is not a projector, and its eigen-distributions determine the polar coordinates. For $k_1=k_2=0$ the chain equations have a further solution, which corresponds to the Killing tensor $\partial/\partial u^1\otimes du^2+\partial/\partial u^2\otimes du^1$.
\end{remark}

\subsection{The cosymplectic--Haantjes structures}\label{subsec:SW-lift}

Let $\K_1,\K_2,\K_3$ be the lifts of $\boldsymbol{L}_1,\boldsymbol{L}_2,\boldsymbol{L}_3$ along $E_{H-\Phi}$. By eq.~\eqref{eq:lift-coord} and Proposition~\ref{prop:SW-reference}(i), they are given by the same expressions, where now the coordinate vector fields and the differentials are those of the chart $(t,u^i,v_i)$ of $M$. We denote by $I$, $F_i$ and $J$ the first integrals of $E_H$ defined by the functions $h$, $F_i$ and $J$ of $(u,v)$; in the original variables,
\begin{align*}
F_i&=\frac12\big(\rho\,p_i-\dot\rho\,q^i\big)^2+\frac{(q^i)^2}{2\rho^2}+\frac{k_i\,\rho^2}{(q^i)^2}\qquad(\text{no sum over }i),\qquad I=F_1+F_2,\\
J&=\frac12\big(q^1p_2-q^2p_1\big)^2+\Big(\frac{k_1}{(q^1)^2}+\frac{k_2}{(q^2)^2}\Big)\big((q^1)^2+(q^2)^2\big).
\end{align*}

\begin{proposition}\label{prop:SW-lift}
Let $\K_1,\K_2,\K_3$ be the lifts of $\boldsymbol{L}_1,\boldsymbol{L}_2,\boldsymbol{L}_3$ along $E_{H-\Phi}$. The following statements hold.
\medskip
\begin{itemize}
\item[(i)] The operators $\K_1,\K_2$ generate a Haantjes algebra $\HH$, and the operators $\K_1+\K_2,\K_3$ a Haantjes algebra $\HH'$, such that $(M,\eta,\Om_{H-\Phi},\HH)$ and $(M,\eta,\Om_{H-\Phi},\HH')$ are cosymplectic--Haantjes manifolds of class $2$. Their operators annihilate $E_{H-\Phi}$ and preserve $\ker\eta$.
\item[(ii)] The charts $(t,u^i,v_i)$ and $(t,r,\theta,p_r,p_\theta)$ are DH coordinates for $\HH$ and for $\HH'$, respectively, with adapted clock $t$. In the original variables,
\[
r=\frac{|q|}{\rho(t)},\qquad \theta=\arctan\frac{q^2}{q^1},\qquad p_\theta=q^1p_2-q^2p_1 .
\]
\item[(iii)] The first integral $I$ generates the Haantjes chains
\[
\K_i^T\,dI=dF_i,\quad i=1,2,\qquad (\K_1+\K_2)^T\,dI=dI,\quad \K_3^T\,dI=dJ .
\]
\end{itemize}
\end{proposition}

\begin{proof}
By Proposition~\ref{prop:SW-reference}(ii), the functions $I$, $F_i$ and $J$ are first integrals of $E_H$, and they are first integrals of $E_{H-\Phi}=\partial/\partial t$ as well. Hence the statements follow from Proposition~\ref{prop:SW-chains} and from Theorem~\ref{thm:reduction}(i) and (iii), with $G=H-\Phi$.
\end{proof}

Since the operators annihilate $E_{H-\Phi}=E_H-\rho^{-2}X_I$, they satisfy $(\K_1+\K_2)E_H=\rho^{-2}X_I$ and $\K_3E_H=\rho^{-2}X_J$. Thus the algebra $\HH'$ is an example of Theorem~\ref{thm:descent}, in the form of Remark~\ref{rem:descent-general} with $\Phi=I/\rho^2$.

\begin{remark}\label{rem:SW-integrals}
The first integral $J$ depends neither on $t$ nor on $\rho$: it is time-independent with respect to both structures $(\eta,\omega)$ and $(\eta,\Om_H)$. The first integrals $F_1$ and $F_2$ depend explicitly on time; for $k_1=k_2=0$ they are the Lewis--Ermakov invariants \cite{Lewis1968} of the two oscillators, and for arbitrary $k_1,k_2$ they belong to the class of invariants determined in \cite{LL1982}. The three first integrals $F_1,F_2,J$ are independent, so that the system is superintegrable.
\end{remark}

\subsection{Separation of variables}\label{subsec:SW-HJ}

By Theorem~\ref{thm:JH}, the Hamilton--Jacobi equations associated with the potential functions of the two chains are separable in the Darboux--Haantjes coordinates of $\HH_N$ and of $\HH'_N$, respectively. Since $\Phi=I/\rho^2$, the separated complete integrals are transferred to the original system by Proposition~\ref{prop:general-reference}.

\begin{proposition}\label{prop:SW-HJ}
The functions
\begin{align*}
S&=\frac{\dot\rho}{2\rho}\,|q|^2-\alpha_1\,\sigma(t)+\int^{|q|/\rho}\!\!\sqrt{2\alpha_1-s^2-\frac{2\alpha_2}{s^2}}\;ds\\
&\quad+\int^{\theta}\!\!\sqrt{2\alpha_2-\frac{2k_1}{\cos^2s}-\frac{2k_2}{\sin^2s}}\;ds,\\
S'&=\frac{\dot\rho}{2\rho}\,|q|^2-(a_1+a_2)\,\sigma(t)+\sum_{i=1}^{2}\int^{q^i/\rho}\!\!\sqrt{2a_i-s^2-\frac{2k_i}{s^2}}\;ds,
\end{align*}
where $\theta=\arctan(q^2/q^1)$, are complete integrals of the Hamilton--Jacobi equation~\eqref{eq:HJ-H} for the Hamiltonian~\eqref{eq:SW-H}, on the open sets where the radicands are positive. The parameters are the values of the first integrals: $\alpha_1=I$, $\alpha_2=J$ and $a_i=F_i$.
\end{proposition}

\begin{proof}
In the chart $(r,\theta,p_r,p_\theta)$ of Proposition~\ref{prop:SW-chains}(iii), the equations $h=\alpha_1$, $J=\alpha_2$ have the separated complete integral $W=W_r(r)+W_\theta(\theta)$, with
\[
\frac12\,(W_\theta')^2+\frac{k_1}{\cos^2\theta}+\frac{k_2}{\sin^2\theta}=\alpha_2,\qquad
\frac12\,(W_r')^2+\frac12\,r^2+\frac{\alpha_2}{r^2}=\alpha_1 .
\]
We apply Proposition~\ref{prop:general-reference}(iii) with $I_1=I$, $I_2=J$ and $\phi=I_1/\rho^2$, so that $\int_0^t\phi\,ds=\alpha_1\,\sigma(t)$, and with $\chi$ as in Proposition~\ref{prop:SW-reference}(iii). Since $r$ and $\theta$ are functions of $(t,q)$, the functions $(t,q^i,\alpha_j)$ are local coordinates, as in Proposition~\ref{prop:HJ-complete}(ii). This gives $S$. For $S'$ we use the chart $(u^i,v_i)$, with $I_1=F_1$, $I_2=F_2$ and $\phi=(I_1+I_2)/\rho^2$.
\end{proof}

Thus the Hamilton--Jacobi equation of the time-dependent system is solved by separation of variables in two systems of time-dependent coordinates: the polar coordinates $(|q|/\rho,\theta)$ and the Cartesian coordinates $q^i/\rho$. In both cases the solution contains the additive term $\chi$, which is the generating function of the dilation~\eqref{eq:SW-uv}.

\subsection{The Haantjes chain generated by the Hamiltonian}\label{subsec:SW-hamiltonian}

The algebras of Proposition~\ref{prop:SW-lift} are compatible with $\Om_{H-\Phi}$, and their chains are generated by a first integral. We now show that the Hamiltonian itself generates a Haantjes chain, as in Corollary~\ref{cor:hamiltonian}, with operators which are compatible with $\Om_H$. Let
\begin{gather*}
\alpha_i:=dq^i-p_i\,dt,\qquad \gamma_i:=dp_i+\Big(\mu^2q^i-\frac{2k_i}{(q^i)^3}\Big)\,dt,\\
\K^H_i:=\pd{}{q^i}\otimes\alpha_i+\pd{}{p_i}\otimes\gamma_i\qquad(\text{no sum over }i),\qquad i=1,2.
\end{gather*}
The $1$-forms $\alpha_i$ and $\gamma_i$ vanish on $E_H$, and on $\ker\eta$ the operator $\K^H_i$ is the projector onto the distribution spanned by $\partial/\partial q^i$ and $\partial/\partial p_i$. Since the Hamiltonian~\eqref{eq:SW-H} is the sum of two functions $H_i$ of $(t,q^i,p_i)$, the projection $\pi_H$ along the integral curves of $E_H$ maps this distribution onto the plane $(u^i,v_i)$ of $N$. Hence $\K^H_1$ and $\K^H_2$ are the lifts of $\boldsymbol{L}_1$ and $\boldsymbol{L}_2$ along $E_H$. By Theorem~\ref{thm:reduction}(i) with $G=H$, they are compatible with $\Om_H$ and satisfy $\K^H_iE_H=0$. Moreover $(\K^H_i)^T\,dt=0$, $(\K^H_i)^T\,dF_j=\delta_{ij}\,dF_j$ by eq.~\eqref{eq:lift-forms}, and
\begin{gather*}
(\K^H_i)^T\,dH=dH_i-R(H_i)\,dt,\\
H_i:=\frac12\,p_i^2+\frac12\,\mu^2(q^i)^2+\frac{k_i}{(q^i)^2}\qquad(\text{no sum over }i).
\end{gather*}
The differential of this $1$-form is $2\mu\dot\mu\,q^i\,dt\wedge dq^i$ (no sum over $i$); thus, if the frequency is not constant, the Hamiltonian does not generate a Haantjes chain with these operators. Let
\[
\mathcal{V}:=\{R(H)\neq0\},\qquad R(H)=\mu\dot\mu\,|q|^2 .
\]
On this open set, Lemma~\ref{lem:construction}, applied to the structure $(\eta,\Om_H)$ with $\K=\K^H_i$, $I=H$ and $F=F_i$, gives the operators
\[
\Kh_i=\K^H_i+\frac{1}{R(H)}\,E_H\otimes\big(dF_i-(\K^H_i)^T\,dH\big),\qquad i=1,2.
\]
They are compatible with $\Om_H$ and satisfy
\[
\Kh_iE_H=0,\qquad \Kh_i^T\,dH=dF_i .
\]
The operators $\Kh_i$ do not preserve $\ker\eta$: indeed
\[
\Kh_i^T\,dt=\frac{1}{R(H)}\,\big(dF_i-(\K^H_i)^T\,dH\big),
\]
which does not vanish identically.

To diagonalize these operators, let $x^i:=u^i\circ\pi_H$ and $y_i:=v_i\circ\pi_H$, and let
\[
\tau:=H-F_1-F_2 .
\]
The functions $x^i,y_i$ are first integrals of $E_H$, and in the chart $(t,x^i,y_i)$ we have $E_H=\partial/\partial t$, $\Om_H=dx^i\wedge dy_i$ (Lemma~\ref{lem:projections}(i)) and $\K^H_i=\partial/\partial x^i\otimes dx^i+\partial/\partial y_i\otimes dy_i$ (eq.~\eqref{eq:lift-coord}). Since $d\tau(E_H)=R(H)\neq0$ on $\mathcal{V}$, the functions $(\tau,x^i,y_i)$ are local coordinates on $\mathcal{V}$, in which $\Om_H=dx^i\wedge dy_i$, $E_H=R(H)\,\partial/\partial\tau$ and
\[
\Kh_i=\pd{}{x^i}\otimes dx^i+\pd{}{y_i}\otimes dy_i\qquad(\text{no sum over }i),
\]
where now the coordinate vector fields are those of the chart $(\tau,x,y)$. Indeed $\Kh_i^T\,dx^j=\delta_{ij}\,dx^j$, $\Kh_i^T\,dy_j=\delta_{ij}\,dy_j$ and
\[
\Kh_i^T\,d\tau=\big((\K^H_i)^T\,dH-dF_i\big)+\big(dF_i-(\K^H_i)^T\,dH\big)=0 .
\]
Thus $(\tau,x,y)$ are DH coordinates for this structure (Theorem~\ref{thm:clock}), with an adapted clock $\tau$ which is different from the time $t$. The operators $\Kh_1$ and $\Kh_2$ satisfy $\Kh_i\Kh_j=\delta_{ij}\Kh_j$. They generate a semisimple Abelian Haantjes algebra $\widehat{\HH}$ of rank $2$, which makes $\mathcal{V}$, with the structure $(\eta,\Om_H)$, a cosymplectic--Haantjes manifold. By Corollary~\ref{cor:hamiltonian}, the Hamiltonian generates a Haantjes chain whose potential functions $F_1$ and $F_2$ are first integrals in involution. Note that the adapted clock $\tau=H-I$ is the function which defines the reference adapted to the first integral $I=F_1+F_2$. Since $\Kh_i^T\,d\tau=0$, with the algebra $\widehat{\HH}$ the first integral $I$ generates the same chain as the Hamiltonian.

\section{A charged particle in axially symmetric time-dependent fields}\label{sec:EM}

Our second example is the motion of a charged particle in a time-dependent electromagnetic field. The equations of motion and, for uniform fields, their first integrals are classical. The coupling to the field through a $2$-form goes back to Souriau \cite{Souriau}. The exact invariants for a uniform time-dependent magnetic field were studied by Lewis \cite{Lewis1968,LewisPR1968}, Lewis and Riesenfeld \cite{LR1969}, and Malkin, Man'ko and Trifonov \cite{MMT1970}. What is new is their geometric interpretation. We consider the superposition of three fields: a uniform time-dependent magnetic field, with the electric field induced by it; a uniform time-dependent electric field parallel to it; and a static radial field. Here the references of Section~\ref{sec:kinematics} have a direct physical meaning. The radial field is chosen in such a way that the separation of the transverse motion in Cartesian coordinates is lost: only the Haantjes algebra adapted to the axial symmetry survives. After recalling the cosymplectic formulation of the Lorentz dynamics, we follow the same four steps as in Section~\ref{sec:SW}. In the last subsection we give a second example of a chain generated by the Hamiltonian.

\subsection{Cosymplectic formulation of the Lorentz dynamics}\label{subsec:em}

Let $M=\R_t\times T^*\R^3$, with coordinates $(t,q^i,p_i)$, where $\boldsymbol{p}=m\boldsymbol{v}$ is the \emph{kinetic} momentum of a particle of mass $m$ and charge $e$. Let $\boldsymbol{E}(t,\boldsymbol{q})$ and $\boldsymbol{B}(t,\boldsymbol{q})$ be the electric and the magnetic field, and consider the Faraday $2$-form, pulled back to $M$,
\[
F=\tfrac12 B_{ij}\,dq^i\wedge dq^j+E_i\,dq^i\wedge dt,\qquad B_{ij}=\epsilon_{ijk}B^k .
\]

\begin{lemma}\label{lem:maxwell}
$dF=0$ if and only if the homogeneous Maxwell equations hold:
\[
\nabla\cdot\boldsymbol{B}=0,\qquad \partial_t\boldsymbol{B}+\nabla\times\boldsymbol{E}=0 .
\]
\end{lemma}

\begin{proposition}\label{prop:lorentz}
Assume that the homogeneous Maxwell equations hold, and set
\[
\eta=dt,\qquad \omega=\omega_0-eF,\qquad H=\frac{|\boldsymbol{p}|^2}{2m},
\]
where $\omega_0=dq^i\wedge dp_i$. Then:
\medskip
\begin{itemize}
\item[(i)] $(M,\eta,\omega)$ is a cosymplectic manifold, and $\eta\wedge\omega^3=\eta\wedge\omega_0^3$;
\item[(ii)] its Reeb vector field is
\[
R=\pd{}{t}+eE_i\,\pd{}{p_i};
\]
\item[(iii)] with $\boldsymbol{v}=\boldsymbol{p}/m$, the Hamiltonian vector field of $H$ is
\[
X_H=v^i\,\pd{}{q^i}+e\,(\boldsymbol{v}\times\boldsymbol{B})_i\,\pd{}{p_i},
\]
and $R(H)=e\,\boldsymbol{E}\cdot\boldsymbol{v}$;
\item[(iv)] the evolution vector field is
\[
E_H=\pd{}{t}+v^i\,\pd{}{q^i}+e\,(\boldsymbol{E}+\boldsymbol{v}\times\boldsymbol{B})_i\,\pd{}{p_i},
\]
so that its integral curves are the solutions of the Lorentz equation $m\ddot{\boldsymbol{q}}=e\,(\boldsymbol{E}+\dot{\boldsymbol{q}}\times\boldsymbol{B})$.
\end{itemize}
\end{proposition}

Lemma~\ref{lem:maxwell} and Proposition~\ref{prop:lorentz} follow from a direct computation. Notice that the Hamiltonian is the free kinetic energy alone, and that no potential has been introduced. Potentials enter through the canonical description. Let $(\varphi,\boldsymbol{A})$ be potentials for the fields, $\boldsymbol{E}=-\nabla\varphi-\partial_t\boldsymbol{A}$ and $\boldsymbol{B}=\nabla\times\boldsymbol{A}$, and let $\mathcal{P}_i:=p_i+eA_i$ be the canonical momenta. Then
\begin{align*}
\omega_{\mathrm{can}}&:=dq^i\wedge d\mathcal{P}_i=\omega_0-\tfrac{e}{2}B_{ij}\,dq^i\wedge dq^j+e\,\partial_tA_i\,dq^i\wedge dt,\\
H_{\mathrm{can}}&:=\frac{|\boldsymbol{\mathcal{P}}-e\boldsymbol{A}|^2}{2m}+e\varphi,
\end{align*}
so that $\omega_{\mathrm{can}}-\omega=-e\,d\varphi\wedge dt$ and
\[
\omega_{\mathrm{can}}+dH_{\mathrm{can}}\wedge dt=\omega+dH\wedge dt=\Om_H .
\]
The deformed form $\Om_H$ is gauge invariant, whereas its decomposition into a reference structure and a Hamiltonian depends on the gauge. In the temporal gauge, $\varphi=0$, we have $\omega_{\mathrm{can}}=\omega$ and $H_{\mathrm{can}}=H$: thus the reference structure $(\eta,\omega_0-eF)$, which is defined without potentials, is the canonical structure of the temporal gauge.

\subsection{The fields and the Hamiltonian}\label{subsec:EM-fields}

In the setting of Subsection~\ref{subsec:em}, let $q_\perp:=(q^1,q^2)$ and $|q_\perp|^2:=(q^1)^2+(q^2)^2$, and let us restrict $M$ to $\R\times T^*Q$, where $Q:=\{\boldsymbol{q}\in\R^3:q_\perp\neq0\}$. We consider the fields
\begin{equation}\label{eq:EM-fields}
\boldsymbol{B}=B(t)\,\boldsymbol{e}_3,\qquad
\boldsymbol{E}=\frac{\dot B(t)}{2}\,\big(q^2,-q^1,0\big)+E_3(t)\,\boldsymbol{e}_3+\frac{2\kappa}{e}\,\frac{(q^1,q^2,0)}{|q_\perp|^4},
\end{equation}
where $B(t)$ and $E_3(t)$ are smooth functions and $\kappa\geq0$ is a constant. The first term of $\boldsymbol{E}$ is the axially symmetric field induced by $\boldsymbol{B}$, the second one is a uniform field parallel to $\boldsymbol{B}$, and the third one is a static radial field with potential $\kappa/(e\,|q_\perp|^2)$. The homogeneous Maxwell equations are satisfied, so that Proposition~\ref{prop:lorentz} applies. The radial field is a model term: it is not a vacuum field, since it requires a charge density proportional to $|q_\perp|^{-4}$. For $\kappa=0$ and $E_3=0$ the system is a particular case of the one studied in \cite{LewisPR1968,LR1969,MMT1970}: in \cite{LewisPR1968,LR1969} the electric field also contains the contribution of a uniform, time-dependent charge distribution.

We choose the potentials
\begin{gather*}
A=\frac{B(t)}{2}\,\big(q^1\,dq^2-q^2\,dq^1\big)-\mathcal{E}_3(t)\,dq^3,\qquad \varphi=\frac{\kappa}{e\,|q_\perp|^2},\\
\mathcal{E}_3(t):=\int_0^tE_3(s)\,ds .
\end{gather*}
With the Larmor frequency $\nu(t):=eB(t)/2m$, the canonical momenta are
\[
\mathcal{P}_1=p_1-m\nu\,q^2,\qquad \mathcal{P}_2=p_2+m\nu\,q^1,\qquad \mathcal{P}_3=p_3-e\,\mathcal{E}_3(t).
\]
By the discussion of Subsection~\ref{subsec:em}, $\omega_{\mathrm{can}}=dq^i\wedge d\mathcal{P}_i$ and $\omega_{\mathrm{can}}+dH_{\mathrm{can}}\wedge dt=\Om_H$, with
\begin{equation}\label{eq:EM-H}
\begin{gathered}
H_{\mathrm{can}}=\frac{\mathcal{P}_1^2+\mathcal{P}_2^2}{2m}+\frac{m\nu^2}{2}\,|q_\perp|^2-\nu\,L_3+\frac{\kappa}{|q_\perp|^2}+\frac{\big(\mathcal{P}_3+e\,\mathcal{E}_3\big)^2}{2m},\\
L_3:=q^1\mathcal{P}_2-q^2\mathcal{P}_1 .
\end{gathered}
\end{equation}
Thus $(M,\eta,\omega_{\mathrm{can}},H_{\mathrm{can}})$ is a time-dependent Hamiltonian system with the same deformed structure as $(M,\eta,\omega,H)$, hence with the same evolution vector field $E_H$. The two descriptions are related by a change of reference (Remark~\ref{rem:change-ref}). We call $(M,\eta,\omega_{\mathrm{can}},H_{\mathrm{can}})$ the \emph{axially symmetric Lorentz system}.

\begin{remark}\label{rem:larmor-frame}
In the terminology of Section~\ref{sec:kinematics}, the term $-\nu L_3$ of $H_{\mathrm{can}}$ is a relative Hamiltonian. Indeed, the reference $(\eta,\omega_{\mathrm{can}}-d(\nu L_3)\wedge\eta)$ is the \emph{Larmor frame}. Its Reeb vector field is $\partial/\partial t-\nu X_{L_3}$, where $\partial/\partial t$ is the coordinate vector field of the chart $(t,q^i,\mathcal{P}_i)$. The integral curves of this Reeb vector field are the points at rest in a frame rotating about the $q^3$-axis with angular velocity $-\nu(t)$. With respect to it the system has Hamiltonian $H_{\mathrm{can}}+\nu L_3$: this is Larmor's theorem. In the same way, the last term of $H_{\mathrm{can}}$ reduces to $\mathcal{P}_3^2/2m$ in a frame which is accelerated along the $q^3$-axis.
\end{remark}

\subsection{The Ermakov reference}\label{subsec:EM-reference}

The functions $L_3$ and $\mathcal{P}_3$ are first integrals of $E_H$, since they do not depend on $t$ and are in involution with $H_{\mathrm{can}}$. To find a third one we proceed as in Subsection~\ref{subsec:SW-reference}, with a dilation of the transverse plane. Let $\rho(t)>0$ be a solution of the Ermakov equation
\begin{equation}\label{eq:EM-ermakov}
\ddot\rho+\nu(t)^2\rho=\frac{1}{m^2\rho^3},
\end{equation}
and let, for $a=1,2$,
\begin{equation}\label{eq:EM-uv}
\begin{gathered}
u^a:=\frac{q^a}{\rho},\qquad v_a:=\rho\,\mathcal{P}_a-m\dot\rho\,q^a,\\
\sigma(t):=\int_0^t\frac{ds}{m\rho(s)^2},\qquad \vartheta(t):=\int_0^t\nu(s)\,ds .
\end{gathered}
\end{equation}
We call $\sigma$ the \emph{Ermakov phase} and $\vartheta$ the \emph{Larmor angle}. Since $L_3=u^1v_2-u^2v_1$, we set
\begin{equation}\label{eq:EM-Phi}
\begin{gathered}
h:=\frac12\big(v_1^2+v_2^2\big)+\frac12\,|u|^2+\frac{m\kappa}{|u|^2},\qquad |u|^2:=(u^1)^2+(u^2)^2,\\
\Phi:=\frac{h}{m\rho^2}-\nu\,L_3+\frac{\big(\mathcal{P}_3+e\,\mathcal{E}_3\big)^2}{2m}.
\end{gathered}
\end{equation}

\begin{proposition}\label{prop:EM-reference}
Given a positive solution $\rho$ of the Ermakov equation~\eqref{eq:EM-ermakov}, let $u^a$, $v_a$, $h$ and $\Phi$ be as in eqs.~\eqref{eq:EM-uv} and~\eqref{eq:EM-Phi}. The following statements hold.
\medskip
\begin{itemize}
\item[(i)] $\mathcal{P}_i\,dq^i-H_{\mathrm{can}}\,dt=v_a\,du^a+\mathcal{P}_3\,dq^3-\Phi\,dt+d\chi$, with $\chi=\dfrac{m\dot\rho}{2\rho}\,|q_\perp|^2$.
\item[(ii)] $(t,u^a,q^3,v_a,\mathcal{P}_3)$ is a global Darboux chart for the reference $(\eta,\Om_{H-\Phi})$:
\[
E_{H-\Phi}=\pd{}{t},\qquad \Om_{H-\Phi}=du^1\wedge dv_1+du^2\wedge dv_2+dq^3\wedge d\mathcal{P}_3 .
\]
\item[(iii)] The functions $I_\perp:=h(u,v)$, $L_3$ and $\mathcal{P}_3$ are first integrals of $E_H$ in involution, and
\[
\Phi=\phi(t,I_\perp,L_3,\mathcal{P}_3),\qquad \phi(t,I_1,I_2,I_3):=\frac{I_1}{m\rho^2}-\nu\,I_2+\frac{\big(I_3+e\,\mathcal{E}_3\big)^2}{2m}.
\]
\end{itemize}
\end{proposition}

\begin{proof}
(i) As in the proof of Proposition~\ref{prop:SW-reference}(iii),
\[
v_a\,du^a+d\chi=\mathcal{P}_a\,dq^a+\Big(-\frac{\dot\rho}{\rho}\,\mathcal{P}_aq^a+\frac{m\,(\dot\rho^2+\rho\,\ddot\rho)}{2\rho^2}\,|q_\perp|^2\Big)\,dt ,
\]
and the claim follows from eqs.~\eqref{eq:EM-ermakov}, \eqref{eq:EM-H} and~\eqref{eq:EM-Phi}.

(ii) Taking the differential of (i) we get $\Om_H-d\Phi\wedge\eta=du^a\wedge dv_a+dq^3\wedge d\mathcal{P}_3$, and the left-hand side is $\Om_{H-\Phi}$ by eq.~\eqref{eq:7.4}. Hence the chart is a Darboux chart for $(\eta,\Om_{H-\Phi})$, in which the Reeb vector field is $\partial/\partial t$. Recall that, by Remark~\ref{rem:change-ref}, the system has Hamiltonian $\Phi$ with respect to this reference.

(iii) The functions $h$, $L_3$ and $\mathcal{P}_3$ are pairwise in involution, because $h$ is invariant under the rotations of the plane $(u^1,u^2)$, and they do not depend on $t$ in the chart of (ii). Since $E_H=\partial/\partial t+X_\Phi$ in this chart, by eq.~\eqref{eq:7.3}, and $\Phi$ is a function of $t$ and of these three functions, we obtain $E_H(I_j)=X_\Phi(I_j)=0$.
\end{proof}

Unlike in Section~\ref{sec:SW}, the Hamiltonian $\Phi$ is not proportional to a single first integral: its three terms carry different functions of time. The second one accounts for the Larmor rotation and the third one for the axial electric field; by Proposition~\ref{prop:general-reference}, neither requires a change of coordinates. We take $N:=\{t=0\}$ as the reduced phase space, with coordinates $(u^a,q^3,v_a,\mathcal{P}_3)$ and $\omega_N=du^a\wedge dv_a+dq^3\wedge d\mathcal{P}_3$.

\subsection{Chain equations and Haantjes algebras}\label{subsec:EM-chains}

On $N$ we consider the autonomous Hamiltonian system
\begin{equation}\label{eq:EM-reduced}
(N,\omega_N,g),\qquad \omega_N=du^a\wedge dv_a+dq^3\wedge d\mathcal{P}_3,\qquad g:=h+\frac12\,\mathcal{P}_3^2 .
\end{equation}
Its transverse part $h$ is the Hamiltonian of the system~\eqref{eq:SW-reduced} with $k_1=k_2=0$ and with the additional term $m\kappa/|u|^2$. Let $(r,\theta)$ be the polar coordinates of the plane $(u^1,u^2)$, with conjugate momenta $p_r:=(u^1v_1+u^2v_2)/r$ and $p_\theta:=u^1v_2-u^2v_1=L_3$, so that
\[
\omega_N=dr\wedge dp_r+d\theta\wedge dp_\theta+dq^3\wedge d\mathcal{P}_3,\qquad
h=\frac12\,p_r^2+\frac12\,r^2+\frac{1}{r^2}\Big(\frac12\,p_\theta^2+m\kappa\Big),
\]
and let
\begin{gather*}
\boldsymbol{P}_\perp:=\sum_{a=1}^{2}\Big(\pd{}{u^a}\otimes du^a+\pd{}{v_a}\otimes dv_a\Big),\qquad
\boldsymbol{P}_3:=\pd{}{q^3}\otimes dq^3+\pd{}{\mathcal{P}_3}\otimes d\mathcal{P}_3,\\
\boldsymbol{L}_\theta:=r^2\Big(\pd{}{\theta}\otimes d\theta+\pd{}{p_\theta}\otimes dp_\theta\Big).
\end{gather*}
In the coordinates $(u^a,v_a)$ the operator $\boldsymbol{L}_\theta$ has the expression of $\boldsymbol{L}_3$ in Proposition~\ref{prop:SW-chains}(i).

\begin{proposition}\label{prop:EM-chains}
For the Hamiltonian system~\eqref{eq:EM-reduced} the following statements hold.
\medskip
\begin{itemize}
\item[(i)] The projectable operators $\boldsymbol{L}$ on the transverse phase space, with coordinates $(u^a,v_a)$, which are compatible with $du^a\wedge dv_a$ and satisfy $d(\boldsymbol{L}^T\,dh)=0$ are, for $\kappa\neq0$, the combinations with constant coefficients of the identity and of $\boldsymbol{L}_\theta$. For $\kappa=0$ they are the combinations of the operators $\boldsymbol{L}_1$, $\boldsymbol{L}_2$, $\boldsymbol{L}_3$ of Proposition~\ref{prop:SW-chains} and of the operator of Remark~\ref{rem:SW-chains}.
\item[(ii)] The operators $\boldsymbol{P}_\perp$, $\boldsymbol{L}_\theta$ and $\boldsymbol{P}_3$ generate a semisimple Abelian Haantjes algebra $\HH_N$ of rank $3$, compatible with $\omega_N$, with Darboux--Haantjes coordinates $(r,\theta,q^3,p_r,p_\theta,\mathcal{P}_3)$. On the open set where $p_\theta\,\mathcal{P}_3\neq0$ the function $g$ generates a Haantjes chain:
\[
\boldsymbol{P}_\perp^T\,dg=dh,\qquad \boldsymbol{L}_\theta^T\,dg=d\big(\tfrac12\,p_\theta^2\big),\qquad \boldsymbol{P}_3^T\,dg=d\big(\tfrac12\,\mathcal{P}_3^2\big).
\]
\end{itemize}
\end{proposition}

\begin{proof}
(i) As in the proof of Proposition~\ref{prop:SW-chains}(i), these operators correspond to the Killing tensors $A$ of the Euclidean plane such that the $1$-form $A^i_j\,\partial_iV\,du^j$ is closed, where now $V=\tfrac12|u|^2+m\kappa/|u|^2$; a direct computation gives the stated result.

(ii) In the Darboux chart $(r,\theta,q^3,p_r,p_\theta,\mathcal{P}_3)$ the three operators are diagonal, with the same eigenvalue on the two vector fields of each canonical pair, and $\boldsymbol{L}_\theta^2=r^2\boldsymbol{L}_\theta$, $\boldsymbol{L}_\theta\boldsymbol{P}_\perp=\boldsymbol{L}_\theta$, $\boldsymbol{L}_\theta\boldsymbol{P}_3=0$. The chain relations follow from the expression of $h$ in polar coordinates.
\end{proof}

Thus for $\kappa\neq0$ the chain equations leave only the operator $\boldsymbol{L}_\theta$, whose eigenvalues are $0$ and $r^2$, and the Darboux--Haantjes coordinates are the cylindrical ones.

\subsection{The cosymplectic--Haantjes structure and the first integrals}\label{subsec:EM-lift}

Let $\K_\perp$, $\K_\theta$ and $\K_3$ be the lifts of $\boldsymbol{P}_\perp$, $\boldsymbol{L}_\theta$ and $\boldsymbol{P}_3$ along $E_{H-\Phi}$; by eq.~\eqref{eq:lift-coord} they are given by the same expressions, in the chart $(t,u^a,q^3,v_a,\mathcal{P}_3)$ of $M$.

\begin{proposition}\label{prop:EM-lift}
For the lifts $\K_\perp$, $\K_\theta$, $\K_3$ of the operators $\boldsymbol{P}_\perp$, $\boldsymbol{L}_\theta$, $\boldsymbol{P}_3$ along $E_{H-\Phi}$, the following statements hold.
\medskip
\begin{itemize}
\item[(i)] These operators generate a Haantjes algebra $\HH$ such that $(M,\eta,\Om_{H-\Phi},\HH)$ is a cosymplectic--Haantjes manifold of class $3$. Its operators annihilate $E_{H-\Phi}$ and preserve $\ker\eta$.
\item[(ii)] The chart $(t,r,\theta,q^3,p_r,p_\theta,\mathcal{P}_3)$ gives DH coordinates, with adapted clock $t$. In the original variables,
\[
r=\frac{|q_\perp|}{\rho(t)},\qquad \theta=\arg\big(q^1+\ii\,q^2\big),\qquad p_\theta=L_3=q^1p_2-q^2p_1+m\nu\,|q_\perp|^2 .
\]
\item[(iii)] The first integral $I:=I_\perp+\tfrac12\,\mathcal{P}_3^2$ generates the Haantjes chain
\[
\K_\perp^T\,dI=dI_\perp,\qquad \K_\theta^T\,dI=d\big(\tfrac12\,L_3^2\big),\qquad \K_3^T\,dI=d\big(\tfrac12\,\mathcal{P}_3^2\big),
\]
where
\[
I_\perp=\frac12\sum_{a=1}^{2}\big(\rho\,\mathcal{P}_a-m\dot\rho\,q^a\big)^2+\frac{|q_\perp|^2}{2\rho^2}+\frac{m\kappa\,\rho^2}{|q_\perp|^2}.
\]
\end{itemize}
\end{proposition}

\begin{proof}
The functions $I_\perp$, $L_3$ and $\mathcal{P}_3$ are first integrals of $E_H$ and of $E_{H-\Phi}$ (Proposition~\ref{prop:EM-reference}); hence the statements follow from Proposition~\ref{prop:EM-chains}(ii) and from Theorem~\ref{thm:reduction}(i) and (iii), with $G=H-\Phi$.
\end{proof}

\begin{remark}\label{rem:EM-physics}
\begin{itemize}
\item[(a)] The first integral $L_3$ is the canonical angular momentum, and $\mathcal{P}_3=p_3-e\,\mathcal{E}_3(t)$ is the axial momentum, corrected by the impulse of the electric field. The first integral $I_\perp$ depends explicitly on time through $\rho$; for $\kappa=0$ it is the sum of the Lewis--Ermakov invariants of the two oscillators which describe the transverse motion in the Larmor frame.
\item[(b)] Let $\kappa=0$. The first integrals $I_\pm:=\tfrac12(I_\perp\pm L_3)$ have a direct physical meaning. If the field is constant and $eB>0$, then eq.~\eqref{eq:EM-ermakov} has the constant solution $\rho=(m\nu)^{-1/2}$, and
\[
I_-=\frac{p_1^2+p_2^2}{2eB},\qquad I_+=\frac{eB}{2}\,\Big|\,q^1+\ii\,q^2-\frac{\ii\,(p_1+\ii\,p_2)}{eB}\Big|^2 .
\]
Thus $I_-$ is, up to the factor $m/e$, the magnetic moment of the gyration, and $I_+$ is proportional to the squared distance of the guiding centre from the $q^3$-axis. For a time-dependent field $I_\pm$ are exact first integrals which extend these two quantities. When the field varies slowly, $I_-$ reduces, to leading order, to the adiabatic invariant $(p_1^2+p_2^2)/(2eB(t))$. On $N$ they are the potential functions of a chain generated by $h$ for a further Haantjes algebra. This algebra is generated by the projectors onto the planes $(u_\pm,v_\pm)$, where $u_\pm:=(u^1\pm v_2)/\sqrt2$ and $v_\pm:=(v_1\mp u^2)/\sqrt2$; these operators are not projectable.
\item[(c)] For $\kappa=0$ the transverse part $h$ of the system~\eqref{eq:EM-reduced} is the Hamiltonian of the isotropic oscillator, and by Proposition~\ref{prop:EM-chains}(i) the chain equations have further solutions. The operators $\boldsymbol{L}_1$, $\boldsymbol{L}_2$ give the Lewis--Ermakov invariants of the two oscillators. These invariants are not in involution with $L_3$. They become first integrals of $E_H$ when the variables $u^a,v_a$ are replaced by the corresponding ones in the Larmor frame (Remark~\ref{rem:larmor-frame}). This amounts to choosing the reference $(\eta,\Om_{H-\Phi-\nu L_3})$, in which the system has Hamiltonian $\Phi+\nu L_3$. For $\kappa\neq0$ none of the structures of (b) and (c) survives.
\end{itemize}
\end{remark}

\subsection{Separation of variables}\label{subsec:EM-HJ}

\begin{proposition}\label{prop:EM-HJ}
The function
\begin{align*}
S&=\frac{m\dot\rho}{2\rho}\,|q_\perp|^2-\alpha_1\,\sigma(t)+\alpha_2\,\big(\theta+\vartheta(t)\big)+\alpha_3\,q^3-\frac{1}{2m}\int_0^t\big(\alpha_3+e\,\mathcal{E}_3(s)\big)^2\,ds\\
&\quad+\int^{|q_\perp|/\rho}\!\!\sqrt{2\alpha_1-s^2-\frac{\alpha_2^2+2m\kappa}{s^2}}\;ds,
\end{align*}
where $\theta=\arg(q^1+\ii\,q^2)$, is a complete integral of the Hamilton--Jacobi equation
\[
\pd{S}{t}+H_{\mathrm{can}}\Big(t,q^1,q^2,q^3,\pd{S}{q^1},\pd{S}{q^2},\pd{S}{q^3}\Big)=0
\]
on the open set where the radicand is positive. The parameters are the values of the first integrals: $\alpha_1=I_\perp$, $\alpha_2=L_3$, $\alpha_3=\mathcal{P}_3$.
\end{proposition}

\begin{proof}
By Theorem~\ref{thm:JH} and Proposition~\ref{prop:EM-chains}(ii), the equations $h=\alpha_1$, $p_\theta=\alpha_2$, $\mathcal{P}_3=\alpha_3$ are separable in the cylindrical coordinates: they have the complete integral $W=W_r(r)+\alpha_2\,\theta+\alpha_3\,q^3$, with
\[
\frac12\,(W_r')^2+\frac12\,r^2+\frac{\alpha_2^2+2m\kappa}{2r^2}=\alpha_1 .
\]
We apply Proposition~\ref{prop:general-reference}(iii) to the system $(M,\eta,\omega_{\mathrm{can}},H_{\mathrm{can}})$, with $I_1=I_\perp$, $I_2=L_3$, $I_3=\mathcal{P}_3$, with $\phi$ and $\chi$ as in Proposition~\ref{prop:EM-reference}, and with $t_0=0$, so that
\[
\int_0^t\phi(s,\alpha)\,ds=\alpha_1\,\sigma(t)-\alpha_2\,\vartheta(t)+\frac{1}{2m}\int_0^t\big(\alpha_3+e\,\mathcal{E}_3(s)\big)^2\,ds .
\]
Since $r$, $\theta$ and $q^3$ are functions of $(t,q)$, the functions $(t,q^i,\alpha_j)$ are local coordinates, as in Proposition~\ref{prop:HJ-complete}(ii).
\end{proof}

Thus the Hamilton--Jacobi equation of the Lorentz problem is solved by separation of variables in the coordinates $(|q_\perp|/\rho,\theta+\vartheta,q^3)$: the first one is the radius measured in the unit $\rho(t)$, and the second one is the polar angle in the Larmor frame.

\subsection{A magnetic oscillator}\label{subsec:magosc}

We conclude with a second example of the situation described in Corollary~\ref{cor:hamiltonian}, after the one of Subsection~\ref{subsec:SW-hamiltonian}: the Hamiltonian generates a Haantjes chain with operators which annihilate $E_H$. Here the operators are not obtained from Lemma~\ref{lem:construction}, and are defined also where $R(H)=0$.

\begin{definition}\label{def:magosc}
Let $M=\R\times\R^{4}$, with coordinates $(t,q^i,p_i)$, $i=1,2$, and the cosymplectic structure $\eta=dt$, $\omega=dq^i\wedge dp_i$. The \emph{magnetic oscillator} is the Hamiltonian system $(M,\eta,\omega,H)$ with Hamiltonian
\begin{equation}\label{eq:magosc-H}
\begin{aligned}
H&=\frac12\big(p_1+\nu(t)\,q^2\big)^2+\frac12\big(p_2-\nu(t)\,q^1\big)^2+\frac12\,\mu(t)^2\,r^2\\
&=\frac12\big(p_1^2+p_2^2\big)+\frac12\big(\mu^2+\nu^2\big)\,r^2-\nu\,L ,
\end{aligned}
\end{equation}
where $\mu(t)$ and $\nu(t)$ are smooth functions, $r^2=(q^1)^2+(q^2)^2$ and $L=q^1p_2-q^2p_1$.
\end{definition}

The system describes a planar isotropic oscillator of frequency $\mu(t)$ in a uniform time-dependent magnetic field with Larmor frequency $\nu(t)$. For $\mu=0$ the Hamiltonian~\eqref{eq:magosc-H} is the transverse part of the Hamiltonian~\eqref{eq:EM-H}, with $m=1$, $\kappa=0$ and with $p_i$ in place of the canonical momenta $\mathcal{P}_i$. We assume that
\[
\mu(t)^2+\nu(t)^2=\varpi^2,\qquad |\nu(t)|<\varpi ,
\]
where $\varpi>0$ is a constant, and we set
\begin{gather*}
H_{\mathrm{osc}}:=\frac12\big(p_1^2+p_2^2\big)+\frac{\varpi^2}{2}\,r^2,\qquad J_\pm:=\frac12\Big(\frac{H_{\mathrm{osc}}}{\varpi}\pm L\Big),\\
u_\pm:=\frac{\sqrt\varpi\,q^1\pm p_2/\sqrt\varpi}{\sqrt2},\qquad
v_\pm:=\frac{p_1/\sqrt\varpi\mp\sqrt\varpi\,q^2}{\sqrt2}.
\end{gather*}
The functions $u_\pm,v_\pm$ satisfy $\omega=du_+\wedge dv_++du_-\wedge dv_-$ and $J_\pm=\tfrac12(u_\pm^2+v_\pm^2)$. With $\varpi_\pm(t):=\varpi\mp\nu(t)>0$, we have
\begin{gather*}
H=\varpi_+J_++\varpi_-J_-,\qquad R(H)=-\dot\nu\,L,\\
E_H=\pd{}{t}+\varpi_+X_++\varpi_-X_-,\qquad X_\pm:=v_\pm\,\pd{}{u_\pm}-u_\pm\,\pd{}{v_\pm},
\end{gather*}
in the chart $(t,u_+,v_+,u_-,v_-)$. In particular $J_+$ and $J_-$ are first integrals of $E_H$ in involution. The $1$-forms
\[
\alpha_\pm:=du_\pm-\varpi_\pm v_\pm\,dt,\qquad \gamma_\pm:=dv_\pm+\varpi_\pm u_\pm\,dt
\]
vanish on $E_H$ and satisfy $\Om_H=\alpha_+\wedge\gamma_++\alpha_-\wedge\gamma_-$. We consider the operators
\[
\K_\pm:=\frac{1}{\varpi_\pm(t)}\Big(\pd{}{u_\pm}\otimes\alpha_\pm+\pd{}{v_\pm}\otimes\gamma_\pm\Big),
\]
which are defined on the whole of $M$. They satisfy $\K_\pm E_H=0$ and are compatible with $\Om_H$, because $\Om_H(\K_\pm X,Y)=(\alpha_\pm\wedge\gamma_\pm)(X,Y)/\varpi_\pm=\Om_H(X,\K_\pm Y)$ for all $X,Y$. Moreover, since $dH=\varpi_+\,dJ_++\varpi_-\,dJ_-+R(H)\,dt$,
\[
\K_\pm^T\,dH=u_\pm\,\alpha_\pm+v_\pm\,\gamma_\pm=dJ_\pm .
\]
Let $\Theta_\pm(t):=\int_0^{t}\varpi_\pm(s)\,ds$. The functions $Q_\pm+\ii\,P_\pm:=e^{\ii\Theta_\pm}\,(u_\pm+\ii\,v_\pm)$ are first integrals of $E_H$, and in the chart $(t,Q_+,Q_-,P_+,P_-)$
\begin{gather*}
E_H=\pd{}{t},\qquad \Om_H=dQ_+\wedge dP_++dQ_-\wedge dP_-,\\
\K_\pm=\frac{1}{\varpi_\pm(t)}\Big(\pd{}{Q_\pm}\otimes dQ_\pm+\pd{}{P_\pm}\otimes dP_\pm\Big).
\end{gather*}
Hence, as in the converse part of Theorem~\ref{thm:clock} with $\tau=t$, the operators $\K_+$ and $\K_-$ generate a semisimple Abelian Haantjes algebra $\HH$ of rank $2$, which makes $(M,\eta,\Om_H,\HH)$ a cosymplectic--Haantjes manifold. By Corollary~\ref{cor:hamiltonian}, the Hamiltonian generates a Haantjes chain whose potential functions $J_+$ and $J_-$ are first integrals in involution, independent where $J_+>0$ and $J_->0$; with respect to the basis $\K_+\pm\K_-$ of $\HH$, the potential functions are $H_{\mathrm{osc}}/\varpi$ and $L$.

In contrast with the operators of Subsection~\ref{subsec:SW-hamiltonian}, the operators $\K_\pm$ preserve $\ker\eta$, so that the adapted clock is the physical time (Proposition~\ref{prop:tau-t}), and their non-zero eigenvalues $1/\varpi_\pm(t)$ depend on time.

\section{The inverse problem: systems generated by a Haantjes algebra}\label{sec:inverse}

In Sections~\ref{sec:SW} and~\ref{sec:EM} the Haantjes algebras have been obtained from a given Hamiltonian. The construction can be reversed: starting from a known Haantjes algebra, one generates time-dependent integrable Hamiltonian systems. We consider two constructions. In the first one, the algebra is defined on the reduced phase space and is lifted along the evolution vector field of an arbitrary function; the Haantjes chains which are involved are those of the algebra, and do not involve the Hamiltonian (Subsections~\ref{subsec:inverse-general} and~\ref{subsec:DH}). In the second one, the algebra is compatible with the reference form $\omega$, its adapted clock is a function of the Hamiltonian, and the Hamiltonian itself generates the chain, as in Proposition~\ref{prop:omega-chain} (Subsection~\ref{subsec:KC}).

\subsection{Algebras lifted from the reduced phase space}\label{subsec:inverse-general}

We work in the setting of Subsection~\ref{subsec:reduction}: $\mathcal{U}$ is an open set on which $\eta=dt$, $N$ is the leaf $t=t_0$, and $\pi_G$ is the projection onto $N$ along the integral curves of $E_G$.

\begin{proposition}[Systems generated by a Haantjes algebra]\label{prop:inverse}
Let $\HH_N$ be a semisimple Abelian Haantjes algebra of rank $n$ on $N$, with basis $\{\boldsymbol{L}_1,\dots,\boldsymbol{L}_n\}$, such that $(N,\omega_N,\HH_N)$ is a symplectic--Haantjes manifold, and let $h_1,\dots,h_n\in C^\infty(N)$, with $dh_1\wedge\dots\wedge dh_n\neq0$, be the potential functions of a Haantjes chain: $\boldsymbol{L}_i^T\,dh_1=dh_i$. Let $G\in C^\infty(\mathcal{U})$ be an arbitrary function, let $\K_i$ be the lift of $\boldsymbol{L}_i$ along $E_G$, and let $I_i:=h_i\circ\pi_G$.
\medskip
\begin{itemize}
\item[(i)] The operators $\K_i$ generate a Haantjes algebra $\HH_G$, and $(\mathcal{U},\eta,\Om_G,\HH_G)$ is a cosymplectic--Haantjes manifold of class $n$. Moreover $\K_i^T\,dI_1=dI_i$, the functions $I_i$ are in involution, and $R(I_i)=\{G,I_i\}$.
\item[(ii)] The functions $I_1,\dots,I_n$ are first integrals of a time-dependent Hamiltonian system $(\mathcal{U},\eta,\omega,H)$ if and only if, locally,
\[
H=G+\phi(t,I_1,\dots,I_n)
\]
for some function $\phi$ of $n+1$ variables. In this case $\K_iE_H=\K_iX_\Phi$, where $\Phi:=\phi(t,I_1,\dots,I_n)$, as in Remark~\ref{rem:descent-general}.
\item[(iii)] The Hamilton--Jacobi equation for each of these Hamiltonians is solved by separation of variables, as in Proposition~\ref{prop:general-reference}(iii), in the DH coordinates of $\HH_N$, pulled back to $\mathcal{U}$ by $\pi_G$.
\end{itemize}
\end{proposition}

\begin{proof}
(i) The first claim is Theorem~\ref{thm:reduction}(i). By Lemma~\ref{lem:projections}(ii) the functions $I_i$ are first integrals of $E_G$; hence $\K_i^T\,dI_1=dI_i$ by Theorem~\ref{thm:reduction}(iii), and the functions $I_i$ are in involution by Theorem~\ref{thm:inv}, applied to $(\eta,\Om_G)$, and by Lemma~\ref{lem:deformed}(ii). Finally, $R(I_i)=E_G(I_i)-X_G(I_i)=\{G,I_i\}$.

(ii) By eq.~\eqref{eq:7.3}, $E_H(I_i)=E_G(I_i)+X_{H-G}(I_i)=-X_{I_i}(H-G)$. The vector fields $X_{I_i}$ are linearly independent, and tangent to the common level sets of the functions $t,I_1,\dots,I_n$, which have dimension $n$. Hence $E_H(I_i)=0$ for all $i$ if and only if $H-G$ is locally a function of $t,I_1,\dots,I_n$. In this case $\K_iE_H=\K_i(E_G+X_\Phi)=\K_iX_\Phi$.

(iii) Let $(x^k,y_k)$ be DH coordinates on $N$, pulled back to $\mathcal{U}$ by $\pi_G$. As in the proof of Corollary~\ref{cor:separation}, $(t,x^k,y_k)$ is a Darboux chart for $(\eta,\Om_G)$, that is, for $(\eta,\Om_{H-\Phi})$, and $I_j=h_j(x,y)$. By Theorem~\ref{thm:JH}, the equations $h_j(x,\partial W/\partial x)=\alpha_j$ have a separated complete integral, and Proposition~\ref{prop:general-reference}(iii) applies.
\end{proof}

Thus a symplectic--Haantjes manifold and a Haantjes chain of its algebra generate a family of time-dependent integrable Hamiltonian systems, which depends on two arbitrary functions. The function $G$ prescribes how the algebra is transported in time: the first integrals depend explicitly on time unless they are in involution with $G$, and for $G=0$ one obtains the Hamiltonians $\phi(t,I_1,\dots,I_n)$, as in Subsection~\ref{subsec:magosc}. The function $\phi$ is the Hamiltonian of the system with respect to the reference $(\eta,\Om_G)$. Conversely, by Lemma~\ref{lem:autonomous}, Proposition~\ref{prop:local-existence} and Corollary~\ref{cor:two-lifts}(ii), every time-dependent Hamiltonian system with $n$ independent first integrals in involution is locally of this form, with $G=H-I_1$ and $\phi=I_1$.

\subsection{A time-dependent Drach--Holt system}\label{subsec:DH}

We apply Proposition~\ref{prop:inverse} to the Haantjes algebra of the Drach--Holt type system studied in \cite[Section~5]{RTT2022CNS}. Let $Q:=\{(q^1,q^2)\in\R^2:q^2>0\}$ and $M=\R\times T^*Q$, with $\eta=dt$ and $\omega=dq^i\wedge dp_i$. Let $\rho(t)$ be an \emph{arbitrary} positive function, let $u^i,v_i$ be the functions~\eqref{eq:SW-uv}, and let $N:=\{t=0\}$, with the restrictions of $u^i$ and $v_i$ as coordinates.

Let $k_1>0$ and $c:=\sqrt{2k_1}$. The functions
\begin{align*}
x_1&:=-6\big(v_1+3c\,(u^2)^{2/3}\big),& y_1&:=\frac{u^1}{12}-\frac{(u^2)^{1/3}\,v_2}{24\,c},\\
x_2&:=-6\big(v_1-3c\,(u^2)^{2/3}\big),& y_2&:=\frac{u^1}{12}+\frac{(u^2)^{1/3}\,v_2}{24\,c}
\end{align*}
are canonical coordinates on $N$. The operator
\[
\boldsymbol{L}:=-x_2\Big(\pd{}{x_1}\otimes dx_1+\pd{}{y_1}\otimes dy_1\Big)-x_1\Big(\pd{}{x_2}\otimes dx_2+\pd{}{y_2}\otimes dy_2\Big)
\]
is the Haantjes operator of \cite[eq.~(53)]{RTT2022CNS}, which is not projectable onto the configuration space. Together with the identity, it generates a semisimple Abelian Haantjes algebra $\HH_N$ of rank $2$, compatible with $\omega_N$, with DH coordinates $(x_k,y_k)$. The relation $\boldsymbol{L}^T\,dh_1=dh_2$ holds if and only if $x_1h_1+h_2$ is a function of $(x_1,y_1)$ and $x_2h_1+h_2$ is a function of $(x_2,y_2)$. The choice
\begin{gather*}
x_1h_1+h_2=\frac{x_1^3}{216}-P(y_1),\qquad x_2h_1+h_2=\frac{x_2^3}{216}+P(y_2),\\
P(y):=5184\,c^3y^2+216\,c\,k_2\,y+18\,c\,k_3,
\end{gather*}
with $k_2,k_3\in\R$, gives the \emph{Drach--Holt type system} $(N,\omega_N,h_1)$, with Hamiltonian
\begin{equation}\label{eq:DH-h1}
h_1=\frac12\,|v|^2+\frac{k_1\big(4(u^1)^2+3(u^2)^2\big)+k_2\,u^1+k_3}{(u^2)^{2/3}},
\end{equation}
and its first integral $h_2$ of third degree in the momenta \cite[eqs.~(51)--(52)]{RTT2022CNS}.

As in the proof of Proposition~\ref{prop:SW-reference}(iii), whose computation does not use the Ermakov equation,
\[
p_i\,dq^i-G\,dt=v_i\,du^i+d\Big(\frac{\dot\rho}{2\rho}\,|q|^2\Big),\qquad G:=\frac{\dot\rho}{\rho}\,p_iq^i-\frac{\dot\rho^2+\rho\,\ddot\rho}{2\rho^2}\,|q|^2 .
\]
Hence $(t,u^i,v_i)$ is a Darboux chart for the reference $(\eta,\Om_G)$, and $\pi_G$ maps the point of coordinates $(t,u,v)$ to the point of $N$ with the same $(u,v)$. Thus the lift $\K$ of $\boldsymbol{L}$ along $E_G$ is given by the same expression, and $\K^T\,dI_1=dI_2$, where the first integrals $I_j:=h_j\circ\pi_G$ are obtained from $h_j$ by the substitution $u=q/\rho$, $v=\rho\,p-\dot\rho\,q$ (Proposition~\ref{prop:inverse}(i)). By Proposition~\ref{prop:inverse}(ii), the choice $\phi=I_1/\rho^2$ gives a natural Hamiltonian, which defines the following system.

\begin{definition}\label{def:DH}
Let $M=\R\times T^*Q$, with $Q=\{(q^1,q^2)\in\R^2:q^2>0\}$ and the cosymplectic structure $\eta=dt$, $\omega=dq^i\wedge dp_i$. The \emph{time-dependent Drach--Holt system} is the Hamiltonian system $(M,\eta,\omega,H)$ with Hamiltonian
\begin{equation}\label{eq:DH-H}
\begin{gathered}
H=\frac12\,|p|^2-\frac{\ddot\rho}{2\rho}\,|q|^2+\frac{\kappa_1(t)\big(4(q^1)^2+3(q^2)^2\big)+\kappa_2(t)\,q^1+\kappa_3(t)}{(q^2)^{2/3}},\\
\kappa_1:=k_1\,\rho^{-10/3},\qquad \kappa_2:=k_2\,\rho^{-7/3},\qquad \kappa_3:=k_3\,\rho^{-4/3},
\end{gathered}
\end{equation}
where $\rho(t)$ is a smooth positive function and $k_1>0$, $k_2,k_3\in\R$ are constants.
\end{definition}

It is a Drach--Holt type system with time-dependent coefficients, in the field of the central force $(\ddot\rho/\rho)\,q$, which vanishes for $\rho=\alpha t+\beta$. For every $\rho$ it is integrable: its first integrals $I_1$ and $I_2$, of second and of third degree in the momenta, depend explicitly on time. By Proposition~\ref{prop:inverse}(iii), its Hamilton--Jacobi equation separates in the variables
\[
x_{1,2}=-6\Big(\rho\,p_1-\dot\rho\,q^1\pm3c\,\Big(\frac{q^2}{\rho}\Big)^{2/3}\Big),
\]
which depend on time, on the coordinates and on the momenta, as anticipated in Remark~\ref{rem:separation}(b).
We note that, in the variables $u^i,v_i$ and with the new time $\int\rho^{-2}\,dt$, the equations of motion of the time-dependent Drach--Holt system~\eqref{eq:DH-H} are those of the Drach--Holt type system~\eqref{eq:DH-h1}; here the first integral $I_2$ and the separation variables are obtained from the Haantjes algebra.

\subsection{Time--energy duality: a Kepler--Coulomb system with a variable coupling}\label{subsec:KC}

We now apply Proposition~\ref{prop:omega-chain} and Remark~\ref{rem:clock-hamiltonian} to a natural Hamiltonian, with an algebra which is compatible with the reference form and whose adapted clock is a function of the Hamiltonian. Let $Q:=\{(q^1,q^2)\in\R^2:q^2>0\}$ and $M=\R\times T^*Q$, with $\eta=dt$ and $\omega=dq^i\wedge dp_i$, and let $r:=|q|$. We consider the Hamiltonian system $(M,\eta,\omega,H)$ with Hamiltonian
\begin{equation}\label{eq:KC-H}
H=\frac12\,|p|^2-\frac{\gamma_0+\varepsilon\,t}{r}+\frac{1}{2r}\Big(\frac{k_1}{r+q^1}+\frac{k_2}{r-q^1}\Big),
\end{equation}
where $\gamma_0$, $\varepsilon\neq0$ and $k_1,k_2\geq0$ are constants. It describes a Kepler--Coulomb system whose coupling varies linearly in time, with two additional terms which are homogeneous of degree $-2$. To our knowledge, the system~\eqref{eq:KC-H} is new; only its particular case $k_1=k_2$, in which the additional terms reduce to $k_1/(q^2)^2$, belongs to a class considered before, namely the Kepler--Coulomb systems with a time-dependent coupling studied in \cite{CHL2025} as nonlinear Lie--Hamilton systems. For $k_1=k_2=0$ it is the Kepler problem of Remark~\ref{rem:KC}(a). For $\varepsilon=0$ it is one of the superintegrable systems of the Euclidean plane found in \cite{WSUF1967}, and it is related to the Smorodinsky--Winternitz system by coupling constant metamorphosis \cite{PW2010}.

Let $x^1,x^2>0$ be the parabolic coordinates on $Q$, and let $y_1,y_2$ be their conjugate momenta:
\begin{gather*}
q^1=\frac12\big((x^1)^2-(x^2)^2\big),\qquad q^2=x^1x^2,\\
y_1:=x^1p_1+x^2p_2,\qquad y_2:=-x^2p_1+x^1p_2 .
\end{gather*}
Then $(t,x^i,y_i)$ is a Darboux chart, in which
\begin{equation}\label{eq:KC-id}
|x|^2\,H=\frac12\,|y|^2+\frac{k_1}{(x^1)^2}+\frac{k_2}{(x^2)^2}-2\,(\gamma_0+\varepsilon\,t).
\end{equation}
Let $\tau:=-H/2\varepsilon$. Since $R(\tau)=|x|^{-2}\neq0$, by Theorem~\ref{thm:clock} the operators which have the form~\eqref{eq:clock} in the chart $(\tau,x^i,y_i)$ make $M$ a cosymplectic--Haantjes manifold of class $3$, with adapted clock $\tau$ and time-independent DH coordinates $x^i,y_i$. By eq.~\eqref{eq:KC-id}, in this chart
\begin{equation}\label{eq:KC-dual}
H_{\mathrm{SW}}:=\frac12\,|y|^2+2\varepsilon\tau\,|x|^2+\frac{k_1}{(x^1)^2}+\frac{k_2}{(x^2)^2}=2\,(\gamma_0+\varepsilon\,t).
\end{equation}
The function $H_{\mathrm{SW}}$ is the Hamiltonian~\eqref{eq:SW-H} of the time-dependent Smorodinsky--Winternitz oscillator, with $\tau$ in place of the time, $(x^i,y_i)$ in place of $(q^i,p_i)$, and $4\varepsilon\tau$ in place of $\mu(t)^2$. The latter function may be negative; since Subsections~\ref{subsec:SW-reference}--\ref{subsec:SW-HJ} involve $\mu$ only through $\mu^2$, their results hold without changes. Let
\[
\rho(\tau):=\Big(\frac{\pi}{|4\varepsilon|^{1/3}}\,\big(\mathrm{Ai}(s)^2+\mathrm{Bi}(s)^2\big)\Big)^{1/2},\qquad s:=-(4\varepsilon)^{1/3}\,\tau ,
\]
where $\mathrm{Ai}$ and $\mathrm{Bi}$ are the Airy functions. It is a positive solution of the Ermakov equation $\rho''+4\varepsilon\tau\,\rho=\rho^{-3}$, defined for all $\tau$.

\begin{proposition}\label{prop:KC}
Let $\widetilde E_F$ denote the evolution vector field of a function $F$ with respect to the cosymplectic structure $(d\tau,\omega)$.
\medskip
\begin{itemize}
\item[(i)] $E_H=|x|^{-2}\,\widetilde E_{H_{\mathrm{SW}}}$. Hence the system~\eqref{eq:KC-H} and the oscillator~\eqref{eq:KC-dual}, with $\tau$ as the time, have the same trajectories and the same first integrals.
\item[(ii)] The functions
\begin{gather*}
F_i:=\frac12\big(\rho\,y_i-\rho'\,x^i\big)^2+\frac{(x^i)^2}{2\rho^2}+\frac{k_i\,\rho^2}{(x^i)^2}\qquad(\text{no sum over }i),\\
J:=\frac12\big(x^1y_2-x^2y_1\big)^2+\Big(\frac{k_1}{(x^1)^2}+\frac{k_2}{(x^2)^2}\Big)\,|x|^2,
\end{gather*}
where $\rho$ and $\rho'$ are evaluated at $\tau=-H/2\varepsilon$, are independent first integrals of the system~\eqref{eq:KC-H}.
\item[(iii)] Let $a_i:=(2\varepsilon)^{-1}\,\partial F_i/\partial\tau$, where $F_i$ is regarded as a function of $(\tau,x^i,y_i)$, and let
\[
\tau':=\tau+\frac{F_1+F_2}{2\varepsilon},\qquad\text{so that}\qquad H=F_1+F_2-2\varepsilon\,\tau' .
\]
Where $1+a_1+a_2\neq0$, the functions $(\tau',x^i,y_i)$ are DH coordinates of a cosymplectic--Haantjes structure of class $3$, compatible with $\omega$. Its operators $\K_1$ and $\K_2$ with eigenvalues $(\lambda_R,\lambda_1,\lambda_2)$ equal to $(-a_1,1+a_2,-a_1)$ and $(-a_2,-a_2,1+a_1)$, respectively, satisfy
\[
\K_i^T\,dH=dF_i,\qquad \K_iE_H\in\ker\eta,\qquad \{F_1,F_2\}=0 .
\]
\end{itemize}
\end{proposition}

\begin{proof}
(i) We have $H=f(\tau)$, with $f(\tau):=-2\varepsilon\tau$. By Remark~\ref{rem:clock-hamiltonian}, $E_H=R(\tau)\,\widetilde E_{2\varepsilon t}$, and by eq.~\eqref{eq:KC-dual} the functions $2\varepsilon t$ and $H_{\mathrm{SW}}$ differ by a constant.

(ii) By Proposition~\ref{prop:SW-lift} and Remark~\ref{rem:SW-integrals}, applied to the oscillator~\eqref{eq:KC-dual}, the functions $F_1$, $F_2$ and $J$ are independent first integrals of $\widetilde E_{H_{\mathrm{SW}}}$. We conclude by (i).

(iii) Since $R(\tau')=R(\tau)\,(1+a_1+a_2)$, the first claim follows from Theorem~\ref{thm:clock}. Let $d_iF_i$ be the part of $dF_i$ which contains $dx^i$ and $dy_i$, so that $dF_i=2\varepsilon a_i\,d\tau+d_iF_i$. Since $2\varepsilon\,d\tau=2\varepsilon\,d\tau'-dF_1-dF_2$ and $dH=dF_1+dF_2-2\varepsilon\,d\tau'$, we find
\begin{align*}
(1+a_1+a_2)\,dF_1&=2\varepsilon a_1\,d\tau'+(1+a_2)\,d_1F_1-a_1\,d_2F_2,\\
(1+a_1+a_2)\,dF_2&=2\varepsilon a_2\,d\tau'-a_2\,d_1F_1+(1+a_1)\,d_2F_2,\\
(1+a_1+a_2)\,dH&=-2\varepsilon\,d\tau'+d_1F_1+d_2F_2,
\end{align*}
which give $\K_i^T\,dH=dF_i$. Since the functions $F_i$ are first integrals and $R(H)\neq0$, the rest follows from Proposition~\ref{prop:omega-chain}.
\end{proof}

Thus the duality of Remark~\ref{rem:clock-hamiltonian} is here a time-dependent form of the Coulomb--oscillator duality. The clock $\tau$, which is proportional to the energy of the Kepler--Coulomb system, is the time of the oscillator; the time $t$ is, up to an affine transformation, the energy of the oscillator. In the original variables
\[
J=2\,\big(q^1p_2-q^2p_1\big)^2+2r\,\Big(\frac{k_1}{r+q^1}+\frac{k_2}{r-q^1}\Big)
\]
is time-independent, whereas $F_1$ and $F_2$ depend explicitly on time, and on the momenta also through the Airy functions of $H$. The Hamiltonian generates a Haantjes chain of an algebra compatible with $\omega$, whose operators neither annihilate $R$ nor preserve $\ker\eta$.

The Hamilton--Jacobi equation is solved by the same duality. Since $p_i\,dq^i=y_i\,dx^i$ and $H=-2\varepsilon\tau$, eq.~\eqref{eq:KC-dual} gives
\begin{equation}\label{eq:KC-PC}
p_i\,dq^i-H\,dt=y_i\,dx^i-H_{\mathrm{SW}}\,d\tau+d\big(\tau\,H_{\mathrm{SW}}\big).
\end{equation}
Let $W(\tau,x;a_1,a_2)$ be the complete integral $S'$ of Proposition~\ref{prop:SW-HJ}, written for the oscillator~\eqref{eq:KC-dual}, and let $\tau=\tau(t,x;a)$ be defined by $\partial W/\partial\tau+2(\gamma_0+\varepsilon t)=0$. Since $\partial W/\partial\tau=-H_{\mathrm{SW}}$, eq.~\eqref{eq:KC-PC} and the argument of the proof of Proposition~\ref{prop:HJ-complete} show that, wherever $(t,q^i,F_j)$ are local coordinates, the function $S:=W+2(\gamma_0+\varepsilon t)\,\tau$, written in the coordinates $(t,q^i)$, is a complete integral of the Hamilton--Jacobi equation~\eqref{eq:HJ-H} for the Hamiltonian~\eqref{eq:KC-H}. Thus the separation takes place in the parabolic coordinates, which are time-independent, and is followed by a Legendre transformation which exchanges the adapted clock with the time.

\begin{remark}\label{rem:KC}
\begin{itemize}
\item[(a)] For $k_1=k_2=0$ the Hamiltonian~\eqref{eq:KC-H} describes the Kepler problem with a gravitational parameter which varies linearly in time, a case of the Gyld\'en--Meshcherskii problem \cite{Gylden1884,Meshcherskii1902}. Its exact integration by means of Airy functions is due to Gelfgat; see \cite{Berkovic1981} and the references therein. In this case $x^1,x^2$ are the coordinates of the Levi-Civita regularization, and $F_1,F_2$ are the Lewis--Ermakov invariants of two oscillators whose time is the clock $\tau$.
\item[(b)] The terms with $k_1$ and $k_2$ are homogeneous of degree $-2$. Hence the dilation~\eqref{eq:SW-uv} with $\rho(t)=at+b$, together with the new time $\int\rho^{-2}\,dt$, extends the above results to the couplings $(c_1t+c_0)/(at+b)^2$.
\item[(c)] The construction applies in $\R^3$, with the parabolic coordinates $(x^1,x^2,\varphi)$ with axis $q^3$, to the Hamiltonian obtained from eq.~\eqref{eq:KC-H} by replacing $q^1$ with $q^3$ and adding $U(\varphi)/\big((q^1)^2+(q^2)^2\big)$. Then eq.~\eqref{eq:KC-id} holds with $k_i$ replaced by $k_i+\Lambda$, where $\Lambda:=\tfrac12\,p_\varphi^2+U(\varphi)$ is a time-independent first integral.
\end{itemize}
\end{remark}

\section*{Acknowledgment}
The research of P. T. has also been supported by the Project PID2024-156610NB-I00 of Ministerio de Ciencias, Innovaci\'on y Universidades, and by  the Severo Ochoa Programme for Centres of Excellence in R\&D
(CEX-2023-001347-S), Ministerio de Ciencia, Innovaci\'{o}n y Universidades y Agencia Estatal de Investigaci\'on, Spain.  P.T. is a member of the Gruppo Nazionale di Fisica Matematica (GNFM) of the Istituto Nazionale di Alta Matematica (INdAM).

The research of R. A. was supported by the European Union and the Czech Ministry of Education under project CZ.02.01.01/00/22\_011/0008569 "Czech Technical University - International Postdoc Programme CROP".

\end{document}